\documentclass[11pt,a4paper]{article}
\usepackage[T1]{fontenc}
\usepackage[utf8]{inputenc}
\usepackage{lmodern}
\input{glyphtounicode}
\usepackage{amsmath,amssymb,amsthm,mathtools}
\usepackage[a4paper,margin=23.5mm]{geometry}
\usepackage{enumitem,booktabs,needspace,etoolbox,xurl}
\usepackage[expansion=false]{microtype}
\usepackage[hidelinks,unicode,hyperfootnotes=false,bookmarksnumbered]{hyperref}
\hypersetup{pdftitle={Sharp Higher Integrability and Extremal Distributions for Mappings of Bounded Distortion},
  pdfauthor={Ti Ren Huang, Bian Yao Kai, Xin Yu Li},pdflang={en},
  pdfkeywords={quasiregular mappings, outer distortion, higher integrability, mixed minors, Burkholder functional}}
\allowdisplaybreaks[1]
\setlist[enumerate]{label=\textup{(\roman*)},leftmargin=2.6em,itemsep=0.2em,topsep=0.3em}
\theoremstyle{plain}
\newtheorem{theorem}{Theorem}[section]
\newtheorem{lemma}[theorem]{Lemma}
\newtheorem{proposition}[theorem]{Proposition}

\newtheorem*{conjecture}{Conjecture}
\theoremstyle{remark}

\numberwithin{equation}{section}
\BeforeBeginEnvironment{theorem}{\Needspace{6\baselineskip}}
\BeforeBeginEnvironment{lemma}{\Needspace{5\baselineskip}}
\BeforeBeginEnvironment{proposition}{\Needspace{5\baselineskip}}
\BeforeBeginEnvironment{corollary}{\Needspace{5\baselineskip}}
\BeforeBeginEnvironment{proof}{\Needspace{3\baselineskip}}

\newcommand{\R}{\mathbb R}
\newcommand{\T}{\mathbb T}
\newcommand{\loc}{\mathrm{loc}}
\newcommand{\cof}{\operatorname{cof}}
\newcommand{\dd}{\,\mathrm d}
\newcommand{\one}{\mathbf 1}
\newcommand{\F}{\mathrm F}
\newcommand{\op}{\mathrm{op}}
\newcommand{\tr}{\operatorname{tr}}
\newcommand{\paperdoi}[1]{\href{https://doi.org/#1}{DOI: \nolinkurl{#1}}}

\makeatletter
\renewcommand{\@maketitle}{%
  \newpage\null\vskip 1.4em%
  \begin{center}%
    {\Large\bfseries\@title\par}%
    \ifx\@author\@empty\else
      \vskip 1.5em%
      {\normalsize\lineskip .5em\begin{tabular}[t]{c}\@author\end{tabular}\par}%
    \fi
  \end{center}%
  \par\vskip .7em}

\makeatother
\title{Sharp Higher Integrability and Extremal Distributions\\
for Mappings of Bounded Distortion}
\author{Ti Ren Huang$^{1 \ast}$, Bian Yao Kai$^2$,  Xin Yu Li $^1$\\[0.6em]
\small $^1$School of Science, Zhejiang Sci-Tech University, Hangzhou 310018, China\\
\small $^2$School of Mathematical Sciences, East China Normal University, Shanghai 200241, China\\[0.3em]
\footnotesize E-mail: \href{mailto:htiren@zstu.edu.cn}{htiren@zstu.edu.cn}; \href{mailto:bianyaokai0322@163.com}{bianyaokai0322@163.com};
\href{mailto:2024210103021@mails.zstu.edu.cn}{2024210103021@mails.zstu.edu.cn}.}
\date{}

\begin{document}

\maketitle
\begingroup
\renewcommand{\thefootnote}{\ensuremath{\ast}}
\footnotetext{Corresponding author: Ti Ren Huang}
\endgroup

\begin{abstract}
Let $n\ge2$ and $K>1$. We prove that if
$f\in W^{1,n}_{\loc}(\Omega;\R^n)$ satisfies
$\|Df\|^n\le K\det Df$ almost everywhere, then $Df$ belongs
locally to weak $L^{p_*}$, where $p_*=nK/(K-1)$.
This settles the conjecture of Chrontsios Garitsis and Tyson
on the sharp Sobolev and reverse Hölder exponents. At $p_*$ we also obtain a strong integral estimate with a
weight measuring the deviation from a radial stretch.
For identity boundary values we prove the sharp bound $p_*/(p_*-p)$
for the mean of $\|Df\|^p$, $n<p<p_*$. Equality at one exponent
determines the distribution of $\|Df\|$. We also obtain a Burkholder
integral inequality with a remainder and a sharp Lorentz estimate
for the inhomogeneous distortion inequality.
\end{abstract}

\begingroup
\small
\noindent\textbf{Use of artificial intelligence.}
We used ChatGPT (OpenAI) to help construct the rank-one splitting that
preserves pairings across scales in expectation (Lemma~\ref{c3:split})
and to check the constants in the mixed-term estimate
(Sections~\ref{c4:convolution}--\ref{c4:switching}).
It also helped us derive the remainder $D(A)$ from the conditional
variance at the last split (Proposition~\ref{prop:odd}) and estimate
the error from freezing the exponent and using the same random
cutoff at both scales (Lemma~\ref{c5:freezing}).
We take full responsibility for the content of this paper.
\par
\endgroup
\medskip


\Needspace{12\baselineskip}

\section{Introduction}\label{sec:intro}

By a theorem of Gehring \cite{Gehring}, the derivative of a
quasiconformal mapping in $\R^n$ belongs locally to $L^{n+\varepsilon}$ for some $\varepsilon>0$ depending
only on the dimension and the dilatation. For planar $K$-quasiconformal
mappings, Astala's area distortion theorem gives
the sharp range $p<2K/(K-1)$ for local $L^p$ integrability of the derivative
\cite[Corollary~1.2]{Astala}. In $\R^n$
the radial stretch shows that the critical Sobolev exponent cannot exceed
$nK/(K-1)$ when the outer dilatation is at most $K$. We prove the weak estimate at
this exponent without assuming injectivity.

Let $\Omega\subset\R^n$ be open, $n\ge2$, and let
$f\in W^{1,n}_{\loc}(\Omega;\R^n)$. We write $M=\|Df\|$ for the
Euclidean operator norm of the derivative and $J_f=\det Df$. We consider
the distortion inequality
\begin{equation}\label{outer}
 M^n\le KJ_f\quad\text{almost everywhere},\qquad 1<K<\infty .
\end{equation}
The least $H\ge1$ for which $M^n\le HJ_f$ almost everywhere is the
outer dilatation $K_O(f)$. For $n\ge3$ the bound $K_O(f)\le K$ implies the same
bound on the ratio of the extreme singular values, as in Iwaniec and
Martin \cite[Definition~1 and Conjecture~0.9]{IM93}. Indeed, at any point where $Df\ne0$
and \eqref{outer} holds, the singular values $\sigma_1\ge\cdots\ge\sigma_n$ of
$Df$ satisfy
\[
 \frac{\sigma_1}{\sigma_n}
 \le \prod_{j=2}^n\frac{\sigma_1}{\sigma_j}
 = \frac{M^n}{J_f}\le K .
\]
Equality in the first inequality holds precisely when
$\sigma_1=\cdots=\sigma_{n-1}$.

Set
\begin{equation}\label{parameters}
 \theta_0=\frac1K,\qquad Q=\frac n{K-1},\qquad p_*=n+Q=\frac{nK}{K-1}.
\end{equation}
Thus $p_*=n/(1-\theta_0)$ and $\theta_0=Q/p_*$.

Consider the radial stretch $f_0(x)=|x|^{\theta_0-1}x$ of the unit ball
$B_1=B(0,1)$, with $f_0(0)=0$.
For $x\ne0$ write $r=|x|$ and $\omega=x/r$. Then
\[
 Df_0=r^{\theta_0-1}\big[I-(1-\theta_0)\omega\otimes\omega\big],\qquad
 \|Df_0\|=r^{-n/p_*},\qquad J_{f_0}=\theta_0\|Df_0\|^n .
\]
The matrix in brackets acts as the identity on $\omega^\perp$ and has radial
eigenvalue $\theta_0$. Thus the smallest singular value of $Df_0$ is
$\sigma_n(Df_0)=\theta_0\|Df_0\|$, and the outer and inner dilatations are
\[
 K_O(f_0)=\frac{\|Df_0\|^n}{J_{f_0}}=\theta_0^{-1}=K,\qquad
 K_I(f_0)=\frac{J_{f_0}}{\sigma_n(Df_0)^n}
 =\theta_0^{1-n}=K^{n-1}.
\]
Since $r^{n-1}\|Df_0\|^n=r^{n\theta_0-1}$, the displayed derivative belongs to
$L^n(B_1)$. Integration by parts on $B_1\setminus\overline{B_\epsilon}$ gives an
inner boundary term of order $O(\epsilon^{n-1+\theta_0})$. Letting
$\epsilon\downarrow0$ proves that this is the weak derivative on $B_1$. For every
$\lambda\ge1$,
\begin{equation}\label{model}
 |\{x\in B_1:\|Df_0(x)\|>\lambda\}|=|B(0,\lambda^{-p_*/n})|
 =|B_1|\lambda^{-p_*}.
\end{equation}
Thus $Df_0\in L^{p_*,\infty}(B_1)$, whereas
$\int_0^1 r^{n-1}\|Df_0\|^{p_*}\dd r=\int_0^1\dd r/r=\infty$.
Even for homeomorphisms one cannot expect local $L^p$ integrability of the
derivative for $p\ge p_*$.

Does every mapping with $K_O(f)\le K$ have $Df\in L^p_{\loc}$ for $n<p<p_*$?
The conjecture concerns the subclass of quasiconformal mappings
$f\colon\Omega\to\Omega'$ between domains in $\R^n$ with $K_O(f)\le K$. Denote
by $p_O^{\mathrm{Sob}}(n,K)$ the
supremum of the exponents $p>n$ for which every such mapping belongs
to $W^{1,p}_{\loc}(\Omega;\R^n)$. Let $p_O^{\mathrm{RH}}(n,K)$ be the
supremum of the exponents $p>n$ for which the following reverse Hölder
inequality holds uniformly over the same class \cite[(1.2)]{CGT},
\[
 \left(\frac1{|P|}\int_P\|Df\|^p\dd x\right)^{1/p}
 \le C_{n,K,p}\left(\frac1{|2P|}\int_{2P}\|Df\|^n\dd x\right)^{1/n}.
\]
Here $P\subset\Omega$ is a cube, $2P$ is its concentric double, and
\[
 \operatorname{diam} P<\operatorname{dist}(P,\partial\Omega),\qquad
 \operatorname{diam} f(2P)<\operatorname{dist}(f(2P),\partial\Omega').
\]
The reverse Hölder inequality implies local $L^p$ integrability by a finite
covering argument. Hence $p_O^{\mathrm{RH}}(n,K)\le p_O^{\mathrm{Sob}}(n,K)$
\cite[Remark~4.2]{FT}. For background we refer to \cite{AIM,GMP,IMbook,Tyson}.

\begin{conjecture}[{Chrontsios Garitsis and Tyson \cite[after (1.4)]{CGT}}]
For every $n\ge3$ and $K>1$,
\[
 p_O^{\mathrm{RH}}(n,K)=p_O^{\mathrm{Sob}}(n,K)=\frac{nK}{K-1}.
\]
For $K=1$ both suprema are infinite.
\end{conjecture}

\noindent\hyperlink{proofconj}{We prove the conjecture} by estimating the
distribution function of $M$. The same estimate bounds a weighted integral
measuring the deviation of the
normalized singular values from $1,\ldots,1,1/K$.

On $\{M>0\}$ the largest singular value of $Df/M$ is one and the product of all
its singular values is $J_f/M^n$. In the plane this determines the smaller
singular value. For $n\ge3$ even the equality $J_f/M^n=1/K$ need not determine the
remaining ones. For the radial stretch the normalized singular values are
$1,\ldots,1,1/K$. We measure the distance from this configuration as follows.

For a nonzero matrix $A$, order the singular values as
$\sigma_1(A)\ge\cdots\ge\sigma_n(A)$ and put
\begin{align}
 &s_i=\sigma_i(A)/\|A\|,\qquad
 \theta(A)=\det A/\|A\|^n,\qquad D(A)=(1-s_{n-1})(1-s_n),\label{defD}\\
 &A_a=\operatorname{diag}(1,\ldots,1,a)\quad(0\le a\le1),\qquad
 \mathcal R_K=\{U A_{\theta_0}V^{\mathsf T}:U,V\in SO(n)\},\notag\\
& \qquad\qquad d_K(A)=\inf_{B\in\mathcal R_K}\big\|A/\|A\|-B\big\| .\label{defd}
\end{align}
At $A=0$ we set $\theta=D=d_K=0$. For $A\ne0$, $D(A)=0$ if and only if the largest
$n-1$ singular values coincide. For $\det A>0$, we have $d_K(A)=0$ if and only if
$D(A)=0$ and $s_n=1/K$.

We write $2B=B(x_0,2r)$ for the concentric double of $B=B(x_0,r)$. Constants
$c,C>0$ may change from
line to line and depend only on the indicated parameters. We write
$X\asymp Y$ if $cY\le X\le CY$.

\begin{theorem}\label{thm:local}
Let $f\in W^{1,n}_{\loc}(\Omega;\R^n)$ satisfy \eqref{outer}. For every $2B\Subset\Omega$,
\begin{equation}\label{mainlocal}
 \sup_{\lambda>0}\lambda^{p_*}|B\cap\{M>\lambda\}|+
 \int_B M^{p_*}d_K(Df)\dd x
 \le C_{n,K} r^{n-p_*}\left(\int_{2B}M^n\dd x\right)^{p_*/n}.
\end{equation}
In particular, $f\in W^{1,p}_{\loc}$ for $n<p<p_*$. If $0<h\le1$ and $d_K(Df)\ge
h$ almost everywhere on $\{M>0\}$, then
\begin{equation}\label{extra}
 M\in L_{\loc}^{p_*+c_{n,K}h}(\Omega).
\end{equation}
For $0\le\alpha<1$, the estimate \eqref{mainlocal} fails in general with
$d_K(Df)^\alpha$ in place of $d_K(Df)$. Here $\alpha=0$ means that the weight is
omitted. The linear gain in \eqref{extra} is of optimal order as $h\downarrow0$.
\end{theorem}

The first term in \eqref{mainlocal} gives the lower bounds for both exponents,
as we show in Section~\ref{c6:concentration}. The radial stretch gives the
matching upper bounds. The second term measures the distance of
$Df/M$ from $\mathcal R_K$ on $\{M>0\}$ with weight $M^{p_*}$.
In the plane, \eqref{distance} gives $d_K(Df)=s_2-\theta_0=J_f/M^2-1/K$ on
$\{M>0\}$. Thus the second term in \eqref{mainlocal} yields the weighted endpoint
integrability obtained by Astala, Iwaniec, Prause and Saksman \cite[(1.6)]{AIPS}.

\smallskip
\noindent\textit{Sharp moments.}
The radial stretch fixes the boundary of $B_1$. By \eqref{model},
for $n<p<p_*$,
\[
 \frac1{|B_1|}\int_{B_1}\|Df_0\|^p\dd x
 =1+p\int_1^\infty\lambda^{p-p_*-1}\dd\lambda
 =\frac{p_*}{p_*-p}.
\]
In the plane Astala, Iwaniec, Prause and Saksman \cite[Corollary~4.1 and
Section~5]{AIPS} proved this bound for quasiconformal maps with identity boundary
values and constructed piecewise radial extremizers. We prove the bound in every
dimension and show that all extremizers have the same distribution of $\|Df\|$,
although the extremal map need not be unique.

For a bounded open set $\Omega$ we denote by $W^{1,p}_0(\Omega)$ the
closure of $C_c^\infty(\Omega)$ in $W^{1,p}(\Omega)$.

\begin{theorem}\label{thm:mom}
Let $\Omega$ be a nonempty bounded open set. Suppose that $f-\mathrm{id}\in
W^{1,n}_0(\Omega;\R^n)$ and that $f$ satisfies \eqref{outer}. Then for every
$n<p<p_*$ we have
\begin{equation}\label{mom}
 \frac1{|\Omega|}\int_\Omega M^p\dd x\le\frac{p_*}{p_*-p}.
\end{equation}
The following conditions are equivalent.
\begin{enumerate}
 \item Equality holds in \eqref{mom} for some $p\in(n,p_*)$.
 \item Equality holds in \eqref{mom} for every $p\in(n,p_*)$.
 \item For every $\lambda\ge1$,
 \begin{equation}\label{law}
 |\{x\in\Omega:M(x)>\lambda\}|=|\Omega|\lambda^{-p_*}.
 \end{equation}
\end{enumerate}
For every such $\Omega$ there is a homeomorphism of $\Omega$ onto itself
satisfying the hypotheses and attaining equality in \eqref{mom} for all
$p\in(n,p_*)$.
\end{theorem}

To prove \eqref{mom} we use the Burkholder integrand. For $p>n$ put
\begin{equation}\label{defB}
 \mathcal B_p(A)=\frac pn\|A\|^{p-n}\det A-\frac{p-n}{n}\|A\|^p.
\end{equation}
Then $\mathcal B_p(I)=1$, and \eqref{outer} gives
\[
 \mathcal B_p(Df)\ge
 \left(\frac{p}{nK}-\frac{p-n}{n}\right)M^p
 =\left(1-\frac p{p_*}\right)M^p .
\]
For $n<p<p_*$ the coefficient $1-p/p_*$ is positive. Thus, once $Df\in
L^p(\Omega)$, the bound $\int_\Omega\mathcal B_p(Df)\dd x\le|\Omega|$ gives
\eqref{mom}. To study equality we keep track of the remainder.

The planar integrand goes back to Burkholder's martingale inequalities
\cite{Burk84,Burk89}. For its connections with singular integrals and
quasiconformal mappings we refer to \cite{Banuelos,Iwaniec82,AIPS}, and for the
related questions of quasiconvexity to \cite{Morrey,Iwaniec02,GK,AFGKK,AFGKK2}.
We allow affine boundary values $x\mapsto A_ax$ with $0\le a\le1$.

\begin{theorem}\label{thm:burk}
Let $\Omega$ be a nonempty bounded open set, $0\le a\le1$, $p>n$ and $f-A_ax\in
W_0^{1,p}(\Omega;\R^n)$. In odd dimensions assume in addition that $J_f\ge0$
almost everywhere. Then
\begin{equation}\label{qb}
 \int_\Omega[\mathcal B_p(Df)+c_{n,p} M^pD(Df)]\dd x
 \le |\Omega|\,\mathcal B_p(A_a).
\end{equation}
The constant $c_{n,p}$ may be chosen uniformly positive on compact subintervals of
$(n,\infty)$. More generally, let $L(x)=\ell U A_aV^{\mathsf T}x+b$, where
$\ell>0$, $U,V\in SO(n)$ and $b\in\R^n$. If $f-L\in W_0^{1,p}(\Omega;\R^n)$ and
the same sign condition holds in odd dimensions, then \eqref{qb} holds with
$\ell^p|\Omega|\mathcal B_p(A_a)$ on the right. Equality holds for $f=L$.
\end{theorem}

In dimension two $D\equiv0$. In dimensions $n\ge3$, the remainder vanishes at a
nonzero matrix precisely when the largest $n-1$ singular values coincide. After
extending $f$ by the identity to a larger cube, we can apply \eqref{qb}
with $a=1$. Equality in \eqref{mom} then forces equality both in this integral
inequality and in the pointwise lower bound for $\mathcal B_p(Df)$ almost
everywhere. The remainder in \eqref{qb} must also vanish. Hence
$J_f/M^n=1/K$ and $D(Df)=0$ almost everywhere on $\{M>0\}$. To determine the
distribution of $M$ we shall also need the equality conditions at individual
scales.

\smallskip
\noindent\textit{An additive error.}
How much of the weak estimate in \eqref{mainlocal} survives if we
allow an error $g^n$ in \eqref{outer}? Kangasniemi and Onninen
\cite{KO} studied errors of the form $\sigma^n|f|^n$. For a general error $g^n$ we
estimate the decreasing rearrangement of $M$ in terms of that of $g$.
For $0<|E|<\infty$ and $0<t<|E|$, write
$g_E^*(t)=\inf\{\lambda\ge0:|\{x\in E:|g(x)|>\lambda\}|\le t\}$. We use the
Lorentz quasi-norm \cite{BS}
\[
 \|g\|_{L^{p,s}(E)}
 =\left(\int_0^{|E|}[v^{1/p}g_E^*(v)]^s\frac{\dd v}{v}\right)^{1/s},
 \qquad 1\le s<\infty ,
\]
with the supremum of $v^{1/p}g_E^*(v)$ over $0<v<|E|$ when $s=\infty$.

\begin{theorem}\label{thm:nonhom}
Let $K>1$. Suppose that $f\in W^{1,n}_{\loc}(\Omega;\R^n)$ and $0\le g\in
L^n_{\loc}(\Omega)$ satisfy
\begin{equation}\label{inhyp}
 M^n\le KJ_f+g^n\quad\text{almost everywhere in }\Omega.
\end{equation}
We impose no sign condition on $J_f$. If $2B\Subset\Omega$ and $0<t<|B|$, then
\begin{equation}\label{rearr}
 [t^{1/p_*}M_B^*(t)]^n
 \le C_{n,K}\left[r^{n^2/p_*-n}\int_{2B} M^n\dd x+
 \int_0^{|2B|}\frac{g_{2B}^*(v)^n}{\max(t,v)^{Q/p_*}}\dd v\right].
\end{equation}
In particular, $g\in L^{p_*,n}_{\loc}$ implies $Df\in L^{p_*,\infty}_{\loc}$. For
$n\le s\le\infty$,
\begin{align}
 t^{1/p_*}M_B^*(t)
 &\le C_{n,K,s}\bigg[r^{n/p_*-1}\|M\|_{L^n(2B)}
 +\|g\|_{L^{p_*,s}(2B)}
 \left(1+\log\frac{|2B|}{t}\right)^{1/n-1/s}\bigg].\label{logloss}
\end{align}
The exponent $1/n-1/s$ in \eqref{logloss} cannot be decreased. Moreover, for each
$n<s\le\infty$ there is an orientation-preserving homeomorphism satisfying
\eqref{inhyp} with $g\in L^{p_*,s}_{\loc}$ but $Df\notin L^{p_*,\infty}_{\loc}$.
\end{theorem}

\medskip
\noindent\textit{Method of proof.}
Both \eqref{mainlocal} and \eqref{qb} follow from a comparison involving
truncated minors. The two arguments differ in how they integrate over the
truncation levels. For \eqref{qb} the assumption $Df\in L^p$ allows us to
integrate against $t^{p-n}\dd t/t$. For \eqref{mainlocal} we start with $Df\in
L^n_{\loc}$ and must first control the contribution from large $t$ before
passing to the
limit.

We truncate the minors of order $k=\lfloor n/2\rfloor$ and call
the difference between the original and truncated fields the residual.
In even dimensions the corresponding differential forms have middle
degree, as in the work of Iwaniec and Martin \cite{IM93} on quasiregular
mappings. See also \cite{IS}. In their study of the planar
Beurling--Ahlfors transform, Agazzi et al.\ \cite[p.~2]{Agazzi}
announced applications of their method to higher integrability in
even dimensions. Inspired by the constrained projection in
\cite[Lemma~4]{Agazzi}, we establish a corresponding result for
differential forms in the presence of a constant field
(Lemma~\ref{c2:projection-lemma}). Our proof uses an averaging argument
that applies directly to vector-valued potentials. Where the projected
differential satisfies the constraint strictly, it agrees almost everywhere with
the original differential. The null Lagrangian identities for minors \cite{BCO}
then allow us to pair the residuals at different truncation levels.

When $n=2k$, both factors in the expansion of the determinant by
complementary minors have degree $k$. We adapt the variational argument
of Agazzi et al.\ \cite[Lemma~3 and proof of Theorem~1]{Agazzi} to
compare these minors at a single scale. Retaining the deficit in this
comparison gives the remainder involving $D$ in \eqref{qb}.
At the critical distortion $\theta=\theta_0$, integration over $0<t<T/2$ against
$t^{Q-1}\dd t$ yields a term containing $(1-s^k)^2$, where $s=\min\{1,T/(2M)\}$
for $M>0$. This square is bounded away from zero on $\{M\ge T\}$ and thus controls
the tail of $\|Df\|$.
In dimension three a polynomial involving the cofactor matrix again
gives a comparison at a single scale.

For $n=2k+1\ge5$ the orders of the complementary minors are $k$ and $k+1$. At a
radial matrix the single-scale expression need not be stationary on the constraint
sphere. We therefore pair residuals at two scales. Their wedge product has degree
$2k=n-1$, and wedging it with a row of $Df$ gives an $n$-form. The two exponential
terms in \eqref{c3:weights} cancel the tangential part of the first variation.
Sections~\ref{sec:reduction} and~\ref{sec:odd} give the comparison
and show how the remainder $D$ arises from a rank-one splitting.

In Section~\ref{sec:periodic} we prove the periodic estimate \eqref{master}.
For odd $n\ge5$ we apply the homogeneous comparison with the same random cutoff
at both scales. In Section~\ref{sec:local} we localize the periodic estimate to
prove Theorems~\ref{thm:nonhom} and~\ref{thm:local}.
Section~\ref{sec:extremal} treats the Burkholder inequality of
Theorem~\ref{thm:burk} and the equality case of \eqref{mom}.

\Needspace{12\baselineskip}

\section{Constrained projections and mixed minors}\label{sec:minors}
We truncate the matrix of $k$th-order minors of $Df$ so that each row remains a
closed $k$-form. This allows us to evaluate mixed integrals even when the two
truncation levels differ. We first describe the algebra of these products.
Put $k=\lfloor n/2\rfloor$ and $N_k=\binom nk$. Let $I,J,\ldots$ range over the
$k$-element subsets of $\{1,\ldots,n\}$. We list the elements of each index set
and its complement in increasing order. For lists of total length $n$, let
$\epsilon$ be the sign of the permutation obtained by concatenation, with
$\epsilon=0$ if an index is repeated. For $A\in\R^{n\times n}$ set
\[
 X(A)_{IJ}=\det A_{I,J},\qquad
 Y(A)_{IJ}=\epsilon(I,I^c)\epsilon(J,J^c)\det A_{I^c,J^c}.
\]
Thus $X(A)=\bigwedge^k A$, and $Y(A)$ represents $\bigwedge^{n-k}A$ after the
Hodge star identifications on both sides. On $\R^{N_k\times N_k}$ we use the
normalized Frobenius inner product and its associated norm,
\[
 B:C=N_k^{-1}\tr(B^{\mathsf T}C),\qquad |B|^2=B:B.
\]
We also use $I$ for the identity matrix, which has norm one in this inner
product. We continue to use
$\|\cdot\|$ for the operator norm. If
$\sigma_I=\prod_{i\in I}\sigma_i(A)$, the singular values of $X(A)$
are the numbers $\sigma_I$, and those of $Y(A)$ are the numbers
$\sigma_{I^c}$. Together with the Laplace expansion, this gives
\begin{equation}\label{c2:minor-norms}
 \begin{aligned}
 |X(A)|^2 &=N_k^{-1}\sum_I \sigma_I^2\le\|A\|^{2k},\\
 |Y(A)|^2 &=N_k^{-1}\sum_I \sigma_{I^c}^2\le\|A\|^{2(n-k)},\\
 X(A):Y(A)&=N_k^{-1}\sum_I\sum_J X(A)_{IJ}Y(A)_{IJ}=\det A .
 \end{aligned}
\end{equation}
Indeed, for each fixed $I$, expansion along the rows in $I$ gives
$\sum_J X(A)_{IJ}Y(A)_{IJ}=\det A$.

When $n=2k+1$, the complementary minors have orders $k$ and $k+1$.
We seek an operator $T_A$, linear in $A$, such that $T_AX(A)=Y(A)$.
We can then write $\det A=X(A):T_AX(A)$ and pair two fields of
$k$-minors truncated at different levels. Since $2k=n-1$, the two minors leave one
row index and one column index free. Contracting these indices with $A$ gives
\begin{equation}\label{defT}
 B:T_A C=\frac1{(k+1)N_k}
 \sum_{I,J,L,H,i,j}\epsilon(I,L,i)\epsilon(J,H,j)
 B_{IJ}C_{LH}A_{ij}.
\end{equation}
Here $I,J,L,H$ have length $k$ and $i,j$ are single indices. Write
$\mathrm dx_J=\mathrm dx_{j_1}\wedge\cdots\wedge\mathrm dx_{j_k}$ and
$\mathrm{vol}=\mathrm dx_1\wedge\cdots\wedge\mathrm dx_n$. For fixed $I,L,i$,
\[
 \left(\sum_J B_{IJ}\,\mathrm dx_J\right)\wedge
 \left(\sum_H C_{LH}\,\mathrm dx_H\right)\wedge
 \left(\sum_j A_{ij}\,\mathrm dx_j\right)
 =\left(\sum_{J,H,j}\epsilon(J,H,j)B_{IJ}C_{LH}A_{ij}\right)\mathrm{vol}.
\]
Multiplying the coefficient on the right by the row sign $\epsilon(I,L,i)$
and summing over $I,L,i$ gives the sum in \eqref{defT}.

\begin{lemma}\label{c2:operator}
Let $n=2k+1$ and let $T_A$ be defined by \eqref{defT}. The map $A\mapsto T_A$
is linear. Each $T_A$ is self-adjoint for the normalized
Frobenius inner product and satisfies
\begin{equation}\label{c2:operator-bounds}
 T_A X(A)=Y(A),\qquad \|T_A\|_{\op}\le\|A\|.
\end{equation}
Here $\|T_A\|_{\op}$ is the operator norm induced by $|\cdot|$.
If $A'=UAV^{\mathsf T}$ with $U,V\in SO(n)$ and $\mathcal U B=(\bigwedge^k
U)B(\bigwedge^k V)^{\mathsf T}$, then
\[
 X(A')=\mathcal U X(A),\qquad Y(A')=\mathcal U Y(A),
 \qquad T_{A'}\mathcal U=\mathcal U T_A .
\]
\end{lemma}
\begin{proof}
Interchanging $B$ and $C$ multiplies both alternating signs by $(-1)^{k^2}$. This
proves self-adjointness, and linearity follows from the definition. Fix $I,J$ and
write $I^c=(i_1,\ldots,i_{k+1})$ and $J^c=(j_1,\ldots,j_{k+1})$. For $i=i_l,j=j_m$
the product of signs vanishes unless $L=I^c\setminus\{i_l\}$ and
$H=J^c\setminus\{j_m\}$, in which case it equals
$\epsilon(I,I^c)\epsilon(J,J^c)(-1)^{l+m}$. Thus
\[
 (T_AX(A))_{IJ}
 =\frac{\epsilon(I,I^c)\epsilon(J,J^c)}{k+1}
 \sum_{l,m=1}^{k+1}(-1)^{l+m}A_{i_lj_m}
 \det A_{I^c\setminus\{i_l\},J^c\setminus\{j_m\}}.
\]
For each fixed $l$ the sum over $m$ is the Laplace expansion of $\det A_{I^c,J^c}$
along row $l$. The $k+1$ identical sums cancel the prefactor $1/(k+1)$, giving
$T_AX(A)=Y(A)$.

Multiplicativity of exterior powers gives the formula for $X$.
For the covariance of $T_A$, write $e_I=e_{i_1}\wedge\cdots\wedge e_{i_k}$
for the standard basis vectors of $\bigwedge^k\R^n$. Since $2k+1=n$,
\[
 \begin{aligned}
 [(\bigwedge^k U)e_I]\wedge[(\bigwedge^k U)e_L]\wedge Ue_i
 &= (\bigwedge^n U)(e_I\wedge e_L\wedge e_i)\\
 &= (\det U)\epsilon(I,L,i)\,e_1\wedge\cdots\wedge e_n .
 \end{aligned}
\]
The same identity holds for $V$ on the column indices. Applying
these identities to the two alternating factors in \eqref{defT} gives
\[
 (\mathcal U B):T_{A'}(\mathcal U C)
 =(\det U)(\det V)\,B:T_A C=B:T_A C .
\]
Since $\mathcal U$ is an isometry, the last expression equals
$(\mathcal U B):\mathcal U(T_A C)$. This holds for all $B,C$, so
$T_{A'}\mathcal U=\mathcal U T_A$. Applying this identity to $X(A)$ gives
$Y(A')=T_{A'}X(A')=\mathcal UY(A)$.

It remains to bound $T_A$. By the singular value decomposition and covariance
under $SO(n)\times SO(n)$, we may assume that $A$ is diagonal, with at most one
negative entry.
In row $(I,J)$ of the matrix of $T_A$, the nonzero terms have $i=j\notin I\cup J$. Each
such $i$ determines $L,H$ uniquely, with coefficient bounded in modulus by
$\|A\|/(k+1)$. There are at most $k+1$ terms. The absolute row sums are bounded by
$\|A\|$, as are the absolute column sums by symmetry. Writing $t_{\lambda\nu}$ for the entries of $T_A$, with
$\lambda,\nu$ indexing pairs of multi-indices, we obtain by Cauchy--Schwarz
\[
 |T_A B|^2\le\frac1{N_k}\sum_{\lambda}
 \left(\sum_\nu |t_{\lambda\nu}|\right)
 \left(\sum_\nu |t_{\lambda\nu}|\,|B_\nu|^2\right)
 \le \|A\|^2 |B|^2 .
\]
\end{proof}

\Needspace{6\baselineskip}
\subsection{Projections with a constant background}\label{c2:projection}
Pointwise truncation may destroy closedness. We therefore project the potential
subject to a bound on its differential. On the set where the projected field
satisfies the bound strictly, the two differentials agree almost everywhere.
On a flat torus $\T^n$ let $\mathcal D$ be the gradient or the exterior
derivative, acting row by row on a finite collection of real functions or forms.
The inner products on potentials and their differentials use the same row
weights. Fix a constant field $C$ in the target space of $\mathcal D$ and a
number $L>|C|$. For $u\in H^1$ consider its metric projection in $L^2$ onto
\[
 \mathcal C_L=\{v\in L^2:\mathcal Dv\in L^\infty,\quad
            |C+\mathcal Dv|\le L\ \text{a.e.}\}.
\]
Here $\mathcal Dv$ is understood in the sense of distributions.
The set $\mathcal C_L$ is convex and contains zero. To see that it is
closed, let $v_j\in\mathcal C_L$ converge in $L^2$ to $v$. By weak-star
compactness in $L^\infty$, a subsequence of $C+\mathcal Dv_j$ converges in the
weak-star topology to a field of norm at most $L$. Its distributional limit is
$C+\mathcal Dv$. Hence $\|C+\mathcal Dv\|_\infty\le L$.
The projection is therefore well defined.

\begin{lemma}\label{c2:projection-lemma}
Let $w=w_L$ be the projection of $u$ onto $\mathcal C_L$ and write $h=u-w$.
Then $w,h\in H^1$ and
\begin{equation}\label{proj}
 \int_{\T^n}\mathcal Dw:\mathcal Dh\dd x\ge0,\qquad
 \mathcal Dh=0\quad\text{a.e. on }\{|C+\mathcal Dw|<L\}.
\end{equation}
For fixed $u$ and $C$, the family $(\mathcal Dw_L)_{L>|C|}$ has a
representative jointly measurable in $(x,L)$.
\end{lemma}

\begin{proof}
\emph{Regularity and the integral inequality.}
The variational characterization of the metric projection \cite{KS} gives
\begin{equation}\label{c2:variational}
 \int_{\T^n} h\cdot(v-w)\dd x\le0\qquad(v\in\mathcal C_L).
\end{equation}
Write $\tau_y v(x)=v(x+y)$. Since $C$ is constant, $\tau_y w$ is the projection of
$\tau_y u$. Testing the two variational inequalities with $\tau_yw$ and $w$,
respectively, and adding gives the first inequality below. The second follows by
expanding the square of $\tau_yu-u$ with $u=w+h$.
\[
 \int_{\T^n}(\tau_yh-h)\cdot(\tau_yw-w)\dd x\ge0,\qquad
 \|\tau_yw-w\|_2^2+\|\tau_yh-h\|_2^2\le\|\tau_yu-u\|_2^2.
\]

Taking difference quotients in the coordinate directions gives
$w,h\in H^1$. Divide the first inequality by $|y|^2$ and let $y$ tend to
zero along each coordinate axis. Strong convergence in $L^2$ of the
difference quotients and summation over the axes give
$\int\nabla w:\nabla h\ge0$.

For the exterior derivative we also use orthogonality to the kernel.
Indeed, if $\psi\in L^2$ and $\mathcal D\psi=0$ distributionally, both
$w+\psi$ and $w-\psi$ are admissible in \eqref{c2:variational}. Thus
$h\perp\ker\mathcal D$. For $\mathcal D=\mathrm d$ this yields
$\delta_{\rm H}h=0$ by taking $\psi=\mathrm d\varphi$ in positive
degree. Here $\delta_{\rm H}$ is the formal adjoint of $\mathrm d$
and vanishes on functions. On the flat torus
$\mathrm d\delta_{\rm H}+\delta_{\rm H}\mathrm d=-\Delta$, whence
\[
 \int\mathrm dw:\mathrm dh
 =\int\nabla w:\nabla h-\int\delta_{\rm H}w:\delta_{\rm H}h
 =\int\nabla w:\nabla h\ge0 .
\]
The equalities follow by integration by parts for smooth forms and approximation
in $H^1$.

\smallskip
\noindent\emph{Vanishing of $\mathcal D(u-w)$ on the set of strict inequality.}
The set $\{|C+\mathcal Dw|<L\}$ need not be open. To construct an admissible
variation, we average $w$ and the margin $m=L-|C+\mathcal Dw|$ over the same
ball. For $\epsilon>0$ small, write
$B_\epsilon=B(0,\epsilon)$ and denote by $w_\epsilon$ and $m_\epsilon$
the averages of $w$ and $m$ over translates of $B_\epsilon$, so that
\[
 w_\epsilon(x)=\frac1{|B_\epsilon|}\int_{B_\epsilon}w(x-y)\dd y,
 \qquad
 m_\epsilon(x)=\frac1{|B_\epsilon|}\int_{B_\epsilon}m(x-y)\dd y .
\]
The constant coefficient operator $\mathcal D$ commutes with ball averages in the
sense of distributions. Since $w\in H^1$, we have $w_\epsilon\in H^1$ and
\[
 \mathcal Dw_\epsilon(x)
 =\frac1{|B_\epsilon|}\int_{B_\epsilon}\mathcal Dw(x-y)\dd y .
\]
Averaging the full field $C+\mathcal Dw$ and applying the triangle inequality gives
\begin{equation}\label{c2:margin}
 |C+\mathcal Dw_\epsilon(x)|
 \le\frac1{|B_\epsilon|}\int_{B_\epsilon}|C+\mathcal Dw(x-y)|\dd y
 =L-m_\epsilon(x).
\end{equation}
Define
\[
 \xi(x)=
 \begin{cases}
 m(x)h(x)/|h(x)|,&h(x)\ne0,\\
 0,&h(x)=0 .
 \end{cases}
\]
Then $|\xi|\le m\le L$ and $h\cdot\xi=m|h|$. Choose a nonnegative even
$\rho\in C_c^\infty(B(0,1))$ of integral one and periodize
$\rho_\epsilon(y)=\epsilon^{-n}\rho(y/\epsilon)$. Since $\mathcal D$ is a
first-order operator with constant coefficients, we may differentiate
the kernel in the convolution. Using $|\xi|\le m$ and
$\operatorname{supp}\rho_\epsilon\subset B_\epsilon$, we obtain
\begin{align*}
 |\mathcal D(\rho_\epsilon*\xi)(x)|
 &\le c\int_{B_\epsilon}|\nabla\rho_\epsilon(y)|\,|\xi(x-y)|\dd y\\
 &\le \frac{c\|\nabla\rho\|_\infty}{\epsilon^{n+1}}
       \int_{B_\epsilon}m(x-y)\dd y
 =\frac{c_0}{\epsilon}m_\epsilon(x),
\end{align*}
where $c_0>0$ is independent of $\epsilon$. Thus
\[
 v_\epsilon=w_\epsilon+\frac{\epsilon}{c_0}\rho_\epsilon*\xi
\]
belongs to $\mathcal C_L$, since by \eqref{c2:margin}
\[
 |C+\mathcal Dv_\epsilon|
 \le L-m_\epsilon+\frac{\epsilon}{c_0}
       |\mathcal D(\rho_\epsilon*\xi)|\le L .
\]
Testing \eqref{c2:variational} with $v_\epsilon$ yields
\begin{equation}\label{c2:averaged-test}
 \frac{\epsilon}{c_0}\int h\cdot(\rho_\epsilon*\xi)\dd x
 \le \int h\cdot(w-w_\epsilon)\dd x .
\end{equation}
We show that the right-hand side is $O(\epsilon^2)$. By symmetry of the ball and
translation invariance, it is an average of products of first differences. Using
$\|\tau_y w-w\|_2\le |y|\|\nabla w\|_2$ and the same estimate for $h$,
we obtain
\begin{align*}
 \int h\cdot(w-w_\epsilon)\dd x
 &=\frac1{2|B_\epsilon|}\int_{B_\epsilon}\int_{\T^n}
   (\tau_yh-h)\cdot(\tau_yw-w)\dd x\dd y\\
 &\le\frac{\|\nabla h\|_2\|\nabla w\|_2}{2|B_\epsilon|}
      \int_{B_\epsilon}|y|^2\dd y
 \le\frac{\epsilon^2}{2}\|\nabla h\|_2\|\nabla w\|_2 .
\end{align*}
Divide \eqref{c2:averaged-test} by $\epsilon/c_0$ and let
$\epsilon\downarrow0$. Since $\rho_\epsilon*\xi\to\xi$ in $L^2$, we get
\[
 0\le\int (L-|C+\mathcal Dw|)|h|\dd x
 =\int h\cdot\xi\dd x\le0 .
\]
Hence $h=0$ almost everywhere on $\{|C+\mathcal Dw|<L\}$. By Stampacchia's
lemma, the weak gradient of each component of $h$ vanishes almost
everywhere on its zero set. Consequently, $\nabla h=0$ and hence
$\mathcal Dh=0$ almost everywhere on $\{|C+\mathcal Dw|<L\}$.

\noindent\emph{Dependence on the truncation level.}
It remains to prove joint measurability. We first show that $L\mapsto w_L$ is
continuous in $L^2$. Suppose $L_j\to L>|C|$.
After discarding finitely many terms we have $L_j>|C|$. Put
\[
 a_j=\min\left(1,\frac{L_j-|C|}{L-|C|}\right).
\]
The bound $|C+\mathcal D(a_jw_L)|\le(1-a_j)|C|+a_jL\le L_j$ implies
\[
 \limsup_j\|u-w_{L_j}\|_2\le\lim_j\|u-a_jw_L\|_2=\|u-w_L\|_2 .
\]
Thus $(w_{L_j})$ is bounded in $L^2$. Every weak cluster point lies in $\mathcal
C_L$ by weak-star compactness of the differentials in $L^\infty$ and uniqueness of
the distributional limit. By weak lower semicontinuity and the preceding upper
bound, every weak cluster point minimizes the distance to $u$ over $\mathcal C_L$.
Uniqueness gives $w_{L_j}\rightharpoonup w_L$ and $\|u-w_{L_j}\|_2\to\|u-w_L\|_2$.
Consequently,
\[
 \|w_{L_j}-w_L\|_2^2
 =\|u-w_{L_j}\|_2^2+\|u-w_L\|_2^2
 -2\langle u-w_{L_j},u-w_L\rangle_{L^2}\longrightarrow0 .
\]

For each integer $m\ge1$, moving the derivative onto $\rho_{1/m}$ and using
the $L^2$ continuity of $L\mapsto w_L$ shows that
$\mathcal Dw_L*\rho_{1/m}$ is jointly continuous in $(x,L)$.
Take its limit as $m\to\infty$ wherever the limit exists and assign the
value zero elsewhere. By the Lebesgue differentiation theorem this field
represents $\mathcal Dw_L$ almost everywhere for each fixed $L>|C|$. Thus
\eqref{proj} holds with this representative for each such $L$. By Fubini's
theorem, for almost every $x$ the pointwise assertion in \eqref{proj} holds for
almost every $L>|C|$.
\end{proof}

\Needspace{6\baselineskip}
\subsection{Mixed integrals at distinct scales}\label{c2:mixed}
Write $\langle\cdot\rangle$ for the spatial average on the torus. For a constant
matrix $A_{\rm b}$ and a periodic map $u\in W^{1,n}(\T^n;\R^n)$ put
\[
 A=A_{\rm b}+Du,\qquad C=X(A_{\rm b}),\qquad
 \alpha_i=\sum_{j=1}^n(A_{\rm b})_{ij}\,\mathrm dx_j+\mathrm du_i .
\]
For an increasing row set $I=(i_1,\ldots,i_l)$, the coefficients of
$\alpha_{i_1}\wedge\cdots\wedge\alpha_{i_l}$ are precisely the corresponding
minors of order $l$. For smooth $u$, expand this wedge product.
Every term except the product of the constant forms contains a
factor $\mathrm du_i$. Since the remaining factors are closed, the
term has the form $\pm\mathrm d(u_i\omega)$ and has zero mean.
For general $u$, choose smooth periodic maps $u^{(j)}\to u$ in $W^{1,n}$ and set
$A_j=A_{\rm b}+Du^{(j)}$. Multilinearity and Hölder's inequality give
\[
 \left\|\textstyle\bigwedge^l A_j-\bigwedge^l A\right\|_{L^{n/l}}
 \le c_n\|A_j-A\|_{L^n}
         (\|A_j\|_{L^n}+\|A\|_{L^n})^{l-1}\longrightarrow0 .
\]
Thus closedness and the mean identities pass to the limit for each $1\le l\le n$.
In particular,
\begin{equation}\label{c2:means}
 \langle X(A)\rangle=C,\qquad
 \langle Y(A)\rangle=Y(A_{\rm b}),\qquad
 \langle\det A\rangle=\det A_{\rm b} .
\end{equation}
Applying the Hodge star to each row of $Y(A)$ gives a closed
$(n-k)$-form.

To apply Lemma~\ref{c2:projection-lemma} we need a potential for
$F=X(A)-C$. Each row of $F$ is a closed $k$-form of mean zero, and
$F\in L^2$ by \eqref{c2:minor-norms} since $n/k\ge2$. On forms of
mean zero put
\[
 V=\delta_{\rm H}(-\Delta)^{-1}F .
\]
On each nonzero Fourier mode $e^{i\xi\cdot x}$, $(-\Delta)^{-1}$ acts by
multiplication by $|\xi|^{-2}$. The symbol of the codifferential has norm at most
$|\xi|$. The
nonzero frequencies are bounded away from zero, so Parseval's identity gives $V\in
H^1$. Since $\mathrm d$ commutes with the inverse and $\mathrm dF=0$,
\[
 \mathrm dV=
 \big(-\Delta-\delta_{\rm H}\mathrm d\big)(-\Delta)^{-1}F=F .
\]
When $t^k>|C|$, apply the projection with $\mathcal D=\mathrm d$ and $L=t^k$ to
$V$, denoting the result by $w_t$. Set $W_t=C+\mathrm dw_t$ and
$R_t=X(A)-W_t=\mathrm d(V-w_t)$. Lemma~\ref{c2:projection-lemma} yields
\begin{align}
 & |W_t|\le t^k,\qquad W_t=X(A)\quad\text{or}\quad |W_t|=t^k,\label{contact}\\
 & \langle W_t:R_t\rangle=\langle\mathrm dw_t:\mathrm d(V-w_t)\rangle\ge0,\qquad
             \langle R_t\rangle=0 .\label{psign}
\end{align}
On any prescribed measurable set of levels we may instead set $W_t=t^kI$. This
choice satisfies \eqref{contact} for all $t>0$, including $t^k\le|C|$. The
residual may now have nonzero mean. Indeed, $\bar R_t:=\langle
R_t\rangle=C-t^kI$ and $\langle W_t:R_t\rangle=t^k I:\bar
R_t$. In both cases the rows of $R_t-\bar R_t$ are exact.
The next identities use only closedness and the means of the
residuals. In particular, the levels $t$ and $s$ need not agree.

\begin{lemma}\label{c2:mixed-lemma}
Let $t,s>0$ and suppose the rows of $R_t,R_s\in L^{n/k}$ are closed
$k$-forms. Write $\bar R_t=\langle R_t\rangle$ and $\bar R_s=\langle R_s\rangle$.
Then
\begin{equation}\label{nullmulti}
 \begin{aligned}
 \langle R_t:Y(A)\rangle&=\bar R_t:Y(A_{\rm b}),\\
 \langle R_t:T_A R_s\rangle&=\bar R_t:T_{A_{\rm b}}\bar R_s\qquad(n=2k+1).
 \end{aligned}
\end{equation}
\end{lemma}
\begin{proof}
For each row index $I$ and $v\in\{t,s\}$, put
\[
 r_{v,I}=\sum_J (R_v)_{IJ}\,\mathrm dx_J,\qquad
 y_I=\sum_J Y(A)_{IJ}\,\mathrm dx_J .
\]
Since $\star\mathrm dx_J=\epsilon(J,J^c)\,\mathrm dx_{J^c}$,
the definition of $Y(A)$ gives
\[
 \star y_I
 =\epsilon(I,I^c)\sum_J\det A_{I^c,J^c}\,\mathrm dx_{J^c}
 =\epsilon(I,I^c)\bigwedge_{i\in I^c}\alpha_i ,
\]
where the factors are taken in increasing order. Thus $\star y_I$
is closed, and the first pairing in \eqref{nullmulti} takes the form
\[
 (R_t:Y(A))\,\mathrm{vol}
 =\frac1{N_k}\sum_I r_{t,I}\wedge\star y_I .
\]
When $n=2k+1$, \eqref{defT} gives
\[
 (R_t:T_A R_s)\,\mathrm{vol}
 =\frac1{(k+1)N_k}\sum_{I,L,i}
 \epsilon(I,L,i)\,r_{t,I}\wedge r_{s,L}\wedge\alpha_i .
\]
Here the three factors are closed and their degrees add up to $2k+1=n$.

Periodic mollification of each factor preserves closedness and the
mean. By the Fourier formula for the potential above, each mollified
form is the sum of its mean and an exact form. In the expansion of
either wedge product, any term containing an exact factor can be
written, up to sign, as
\[
 \mathrm d\varphi\wedge\omega=\mathrm d(\varphi\wedge\omega),
 \qquad \mathrm d\omega=0.
\]
Its integral vanishes by Stokes' theorem. For the mollified forms, each
integral therefore equals the integral of the
wedge product of their means. Mollification preserves the means. Substituting
$\langle A\rangle=A_{\rm b}$
and $\langle Y(A)\rangle=Y(A_{\rm b})$ from \eqref{c2:means} gives the
right-hand sides of \eqref{nullmulti}.

We have
$R_t,R_s\in L^{n/k}$, $Y(A)\in L^{n/(n-k)}$ and $\alpha_i\in L^n$, with
\[
 \frac{k}{n}+\frac{n-k}{n}=1,\qquad
 \frac{k}{n}+\frac{k}{n}+\frac1n=1\quad(n=2k+1).
\]
Write $Y=Y(A)$ and denote periodic mollification by a superscript $\epsilon$. Here
$Y^\epsilon$ denotes the mollification of $Y(A)$, taken separately from that of
$A$. For the other pairing we use the linearity of $A\mapsto T_A$. Subtracting one
factor at a time and applying \eqref{c2:operator-bounds} and Hölder's inequality,
we obtain
\begin{align*}
 &\|R_t^\epsilon:Y^\epsilon-R_t:Y\|_{L^1}\le\|R_t^\epsilon-R_t\|_{n/k}\|Y^\epsilon\|_{n/(n-k)}
       +\|R_t\|_{n/k}\|Y^\epsilon-Y\|_{n/(n-k)},\\
 &\|R_t^\epsilon:T_{A^\epsilon}R_s^\epsilon-R_t:T_A R_s\|_{L^1}\le\|R_t^\epsilon-R_t\|_{n/k}\|A^\epsilon\|_n\|R_s^\epsilon\|_{n/k}+\|R_t\|_{n/k}\|A^\epsilon-A\|_n\|R_s^\epsilon\|_{n/k}\\
 &\qquad\qquad\quad\qquad\qquad\qquad\qquad+\|R_t\|_{n/k}\|A\|_n\|R_s^\epsilon-R_s\|_{n/k}.
\end{align*}
The second estimate applies when $n=2k+1$. The right sides tend to zero
by strong convergence in the indicated spaces. Passing to the limit for
fixed $t,s$ proves \eqref{nullmulti}.
\end{proof}
With zero background and a projection at every level we have
$\bar R_t=0$, so both integrals in \eqref{nullmulti} vanish.
For affine data we shall use $W_t=t^kI$ at the lower levels.
The means in \eqref{nullmulti} then account for the boundary terms
in Section~\ref{sec:extremal}.

\Needspace{12\baselineskip}
\section{Pointwise comparisons and reduction to radial matrices}\label{sec:reduction}
Fix $q>0$ and $A\in\R^{n\times n}$. Of the properties of the projected field we shall use
only the bound and the alternative in \eqref{contact}. We first consider families
for which the residual vanishes above a finite level. Our aim is to bound a
weighted integral from below by a multiple of $\mathcal B_{n+q}(A)$ and to
estimate the remainder in terms of the singular values of $A$.

Write $M=\|A\|$, $J=\det A$, $k=\lfloor n/2\rfloor$, and
use $X=X(A)$ and $Y=Y(A)$ from Section~\ref{sec:minors}. We call a measurable
family $W=(W_t)_{t>0}$ admissible if \eqref{contact} holds for almost every
$t>0$ and there exists $L>0$ such that $R_t=X-W_t=0$ for almost every $t>L$.
In the three-dimensional formula for $P_t$ we use the unnormalized Frobenius
product. Thus $A:\cof A=3J$, by taking the trace of $A^{\mathsf T}\cof A=JI$. The norm in
\eqref{contact} remains normalized, so that in dimension three $|W|=t$ means
$|W|_{\F}=\sqrt3\,t$.
For $n=2k$ or $n=3$, set $a=k$ or $a=2$, respectively, and put
\begin{align}
 P_t(A,W)&=\begin{cases}
 W:(X+Y)-|W|^2,& n=2k,\\[2pt]
 \tfrac12\big[A:\cof W-\det W+tW:(A-W)\big],& n=3 ,
 \end{cases}\label{c3:poly}\\
 \mathcal I_q(A,W)&=\int_0^\infty [J-P_t(A,W_t)]t^q\,\dd\log t,\qquad q>0 .
 \label{c3:single}
\end{align}
With these conventions $P_t(A,X)=J$ in both cases.
We write $\dd\log t=\dd t/t$.

For $n=2k+1\ge5$, the single-scale expression $(X-B):(Y-tB)$ need not be
stationary at $B=t^kI$ on the sphere $|B|=t^k$, even for a radial matrix. We
verify this in Section~\ref{sub:kernel}. We couple the levels $t<s$ by a
kernel depending on $\log(s/t)$ and choose its coefficients to cancel the
tangential first variation at the radial family. See \eqref{first}. Put
\begin{align}
 a&=1-k^{-2},\qquad b=(k+1)/k^2,\qquad c(v)=ae^{-v}+be^{-(k+1)v}\quad(v\ge0),\notag\\
 d(q)&=\frac a{q+k+1}+\frac b{q+2k+1},\qquad
 m(q)=1+\frac a{q+1}+\frac b{q+k+1}-d(q). \label{c3:weights}
\end{align}
We use the two pairings in \eqref{nullmulti} to define
\begin{align}
 \mathcal I_q(A,W)
 &=\int_0^\infty t^q\left[m(q)R_t:Y-tR_t:W_t
                  +\tfrac12d(q)R_t:T_A R_t\right]\dd\log t\notag\\
 &\quad-\iint_{0<t<s} t^q c(\log(s/t)) R_t:T_A R_s\dd\log t\,\dd\log s .\label{physical}
\end{align}
We have $|R_t|\le M^k+L^k$ for almost every $t\le L$ and $R_s=0$ for almost
every $s>L$. By \eqref{c2:operator-bounds}, the integral of the absolute value of
the double integrand is bounded by
\[
 M(M^k+L^k)^2\int_0^L t^{q-1}\dd t\int_0^\infty c(v)\dd v
 = M(M^k+L^k)^2L^q/q ,
\]
since $a+b/(k+1)=1$. The single integrals also converge absolutely. Their
integrands, apart from the weight, are essentially bounded for $t\le L$ and vanish
for $t>L$, while $t^{q-1}$ is integrable at zero.
\begin{proposition}\label{prop:comparison}
Let $q>0$ and let $W$ be admissible. In odd dimensions assume also that $J\ge0$. Then
\begin{equation}\label{allpt}
 \mathcal I_q(A,W)\ge b_n(q)M^{n+q}\left(\theta(A)-\frac q{q+n}\right)
 +c_{n,q}M^{n+q}D(A),
\end{equation}
where
\[
 b_n(q)=
 \begin{cases}
 a/[q(q+a)],& n=2k\ \text{or}\ n=3,\\
 2k(k+1)/[nq(q+k+1)],& n=2k+1\ge5 .
 \end{cases}
\]
The constant $c_{n,q}$ can be chosen uniformly positive on compact subintervals of
$(0,\infty)$.
\end{proposition}
By \eqref{defB}, with $p=n+q$, the first term on the right of \eqref{allpt} is
$(n/p)b_n(q)\mathcal B_p(A)$.

For $\|A\|=1$ this is precisely $\mathcal I_q(A_\theta,W^0)$, where $A_\theta$
is the radial matrix with the same determinant as $A$ and $W^0$ is the
reference family below. Put $\theta=\det A$ and write
$A_\theta=\operatorname{diag}(1,\ldots,1,\theta)$, allowing also
$-1\le\theta<0$ in even dimensions. The reference family and its
integral are given by
\[
 W_t^0=\begin{cases}
 t^k I,&0<t\le1,\\
 X(A_\theta),&t>1,
 \end{cases}
 \qquad
 \mathcal I_q(A_\theta,W^0)=b_n(q)\left(\theta-\frac q{n+q}\right).
\]
Thus \eqref{allpt} bounds the difference
$\mathcal I_q(A,W)-\mathcal I_q(A_\theta,W^0)$ from below by
$c_{n,q}D(A)$. In even dimensions and in dimension three we compare
the integrands at each scale. In higher odd dimensions we compare the
full integrals and compute the radial value in \eqref{reference}.

We reduce the proof to $\|A\|=1$. If $M=0$, the only term left in
\eqref{physical} is $\int t^{q+1}|W_t|^2\dd\log t\ge0$. For the
single-scale formula the same conclusion follows from \eqref{pointpoly}.
If $M>0$, put $\widehat A=A/M$ and $\widehat W_r=M^{-k}W_{Mr}$,
so that $\widehat R_r=M^{-k}R_{Mr}$. Since
\[
 X(A)=M^kX(\widehat A),\quad Y(A)=M^{n-k}Y(\widehat A),\quad
 T_A=MT_{\widehat A}\quad(n=2k+1),
\]
the substitutions $t=Mr$ and $s=Mv$ introduce a factor $M^n$ in each unweighted
term of \eqref{physical}. Indeed, the degree is $k+(n-k)$ in the first term and
$1+2k$ in the others, and both equal $n$ for odd $n\ge5$. In \eqref{c3:poly} the
degree is $2k$ in even dimensions and $3$ in dimension three. The weight
contributes $M^q$, and the logarithmic measures are unchanged. Hence
\begin{equation}\label{c3:scale}
 \mathcal I_q(A,W)=M^{n+q}\mathcal I_q(\widehat A,\widehat W).
\end{equation}
For $n=2k+1\ge5$, the normalized estimate is Proposition~\ref{prop:odd} below.

\Needspace{6\baselineskip}
\subsection{Even dimensions and dimension three}\label{sub:single}
We need two properties of $P_t$. Its spatial integral must dominate
that of the Jacobian, whereas at a fixed point we need an upper
bound on $P_t$. To state the latter, let $a=k$ for $n=2k$ and $a=2$
for $n=3$, and set
\[
 H_t(A)=\begin{cases}
 (1-r^a)J-\dfrac a{n-a}(r^a-r^n)M^n,&0<t<M,\quad r=t/M,\\
 0,&t\ge M.
 \end{cases}
\]
\begin{lemma}\label{c3:lemma}
Let $u\in W^{1,n}(\T^n;\R^n)$, $A=Du$ and let $W_t$ be the projected
field with zero background. For each $t>0$,
\begin{equation}\label{localpoly}
 \int_{\T^n}[P_t(A,W_t)-J]\,\dd x\ge0 .
\end{equation}

For the pointwise assertions, fix $t>0$ and matrices $A,W$ satisfying
\eqref{contact} at this level. If $n=3$, assume also that $\det A\ge0$. Then
\begin{align}
 &J-P_t(A,W)\ge H_t(A),\label{pointpoly}\\
 &J-P_t(A,W)-H_t(A)\ge c_n t^aD(A)\quad (M=1,\ 0<t<1/2). \label{lowrem}
\end{align}
\end{lemma}
\begin{proof}
\emph{Even dimensions.}
Since $X:Y=J$, we have
$P_t(A,W_t)-J=W_t:R_t-R_t:Y$.
The first term has nonnegative mean by \eqref{psign}, and the second
has mean zero by \eqref{nullmulti}. This proves \eqref{localpoly}.

For the pointwise inequality we estimate $|X+Y|$ by pairing each
product $\sigma_I$ of singular values with its complementary product.
If $L\ge M^k$ and $L>0$, then
\[
 0\le(L^2-\sigma_I^2)(L^2-\sigma_{I^c}^2)
   =L^4-L^2(\sigma_I^2+\sigma_{I^c}^2)+J^2.
\]
Averaging and using $L+J/L\ge L-|J|/L\ge0$ gives
\[
 |X+Y|^2=\binom nk^{-1}\sum_I(\sigma_I^2+\sigma_{I^c}^2)+2J
 \le (L+J/L)^2.
\]
If $|W|=t^k$, choose $L=\max(t,M)^k$. Cauchy's inequality yields
\[
 P_t\le t^k(L+J/L)-t^{2k}
 =\begin{cases}J,&t\ge M,\\
 r^kJ+(r^k-r^{2k})M^{2k},&t<M .
 \end{cases}
\]
In either case the right-hand side is $J-H_t(A)$. It remains to consider $W=X$. If
$t<M$, then $|X|=|Y|\le t^k$, whence
\[
 H_t=(1-r^k)(J-t^kM^k)\le(1-r^k)(t^{2k}-t^kM^k)\le0=J-P_t.
\]
For $W=X$ and $t\ge M$ both sides vanish.
To estimate the remainder let $M=1$ and $0<t<1/2$. For $W=X$ the
preceding bound gives $-H_t\ge t^k(1-t^k)^2\ge t^k/4$.
For $|W|=t^k$, put $s_I=\prod_{i\in I}s_i$. In the sum below we retain only the
$2\binom{n-2}{k-1}$ sets $I$ containing exactly one of $n-1$ and $n$.
\[
 (1+\theta)^2-|X+Y|^2
 =\binom nk^{-1}\sum_I(1-s_I^2)(1-s_{I^c}^2)
 \ge \frac{2\binom{n-2}{k-1}}{\binom nk}D(A).
\]
Indeed, if $n-1\in I$ and $n\notin I$, the two factors are at least $1-s_{n-1}$
and $1-s_n$, respectively. Interchange $I$ and $I^c$ in the other case. Since
$1+\theta+|X+Y|\le4$ and $1+\theta-|X+Y|\ge0$, the left side is at most
$4(1+\theta-|X+Y|)$. Inserting the bound into $P_t\le t^k|X+Y|-t^{2k}$ proves
\eqref{lowrem}.

\emph{Dimension three.}
The integral inequality follows by polarizing the determinant.
Indeed, since $W_t=Dw_t$,
$|W_t|_{\F}\le\sqrt3\,t$ and $w_t\in H^1(\T^3)\subset L^3(\T^3)$,
we have $w_t\in W^{1,3}(\T^3;\R^3)$. Applying \eqref{c2:means}
to $w_t+su$ and expanding the determinant by columns gives
\begin{align*}
 0&=\langle\det(W_t+sA)\rangle=\langle\det W_t\rangle+s\langle A:\cof W_t\rangle
     +s^2\langle W_t:\cof A\rangle+s^3\langle J\rangle .
\end{align*}
As this holds for all real $s$, the constant and linear coefficients give
$\langle\det W_t\rangle=\langle A:\cof W_t\rangle=0$.
Since the Frobenius product used here is three times the normalized product in
\eqref{psign}, the sign is unchanged. Using $\langle J\rangle=0$, we obtain
\[
 \langle P_t-J\rangle=\tfrac t2\langle W_t:(A-W_t)\rangle\ge0 .
\]
For the pointwise bound we first prove a matrix inequality.
Given $B\in\R^{3\times3}$ with $|B|_{\F}^2=3$, put
$C=B+\cof B$ and $Z=3+\det B$. The squared singular values of $B$
have arithmetic mean one, so $|\det B|\le1$ and $2\le Z\le4$.
We claim that every $G$ with $\|G\|\le1$ and $\det G\ge0$ satisfies
\begin{equation}\label{support}
 C:G\le Z+2\det G .
\end{equation}
We first show that $\sigma_1(C)+\sigma_2(C)\le Z$.
In oriented orthonormal frames $B$ is diagonal with signed entries
$x,y,z$, and $C$ has entries $x+yz,y+xz,z+xy$. Permute the two frames
simultaneously so that the first two diagonal entries of $C$ have the largest
absolute values. If the permutation is odd, reverse the same axis in both frames.
A further sign change of determinant one in the left frame makes these two entries
nonnegative. The cofactor is equivariant under these rotations. In the resulting
coordinates the required bound reduces to
\[
 3+xyz-(x+y)(1+z)\ge0,\qquad x^2+y^2+z^2=3 .
\]
With $u=x-1,v=y-1,w=z-1$ we have
\begin{align*}
 \eta&=(u^2+v^2+w^2)/2=-(u+v+w),\\
 3+xyz-(x+y)(1+z)
 &=3-x-y+z[(x-1)(y-1)-1]=\eta+zuv .
\end{align*}
If $|z|\le1$, then $|uv|\le(u^2+v^2)/2\le\eta$. If $z>1$, then $w>0$ and
\[
 \eta+zuv=\tfrac12[(u+v)^2+w^2]+wuv
 \ge\tfrac12[(\eta+w)^2+w^2]-w\eta
 =\tfrac12\eta^2+w^2.
\]
If $z<-1$, then $|x+y|\le\sqrt{2(3-z^2)}<2$, so $(x+y)(1+z)\le2(\sqrt3-1)<2\le Z$.
We pass from the bound on $C$ to \eqref{support} by interpolation.
Write $G=U\operatorname{diag}(g_1,g_2,g_3)V^{\mathsf T}$, where
$U,V\in SO(3)$ and $1\ge g_1\ge g_2\ge g_3\ge0$. Set
\[
 G_\epsilon=U\operatorname{diag}(\epsilon_1,\epsilon_2,\epsilon_3)V^{\mathsf T},
 \qquad
 w_\epsilon=\prod_{\epsilon_i=1}g_i\prod_{\epsilon_i=0}(1-g_i)
 \quad(\epsilon\in\{0,1\}^3).
\]
For fixed $U,V$ the expression $C:G-2\det G=C:G-2g_1g_2g_3$ is affine in each
$g_i$ separately. The order of the diagonal entries plays no role, so we may
work on the whole cube $[0,1]^3$. Interpolating successively between $0$ and
$1$ in each variable gives
\[
 C:G-2\det G
 =\sum_{\epsilon\in\{0,1\}^3}w_\epsilon(C:G_\epsilon-2\det G_\epsilon),
 \qquad \sum_\epsilon w_\epsilon=\prod_{i=1}^3(g_i+1-g_i)=1 .
\]
At a vertex of rank at most two, the singular value trace
inequality \cite{HJ} gives $C:G_\epsilon\le\sigma_1(C)+\sigma_2(C)\le Z$. At the full-rank
vertex $\det G_\epsilon=1$ and
\[
 C:G_\epsilon\le\sum_{j=1}^3\sigma_j(C)\le\tfrac32(\sigma_1(C)+\sigma_2(C))
 \le\tfrac32Z\le Z+2 .
\]
This proves \eqref{support}. When $\|G\|=1$, we have $g_1=1$, so the only rank-one
vertex that can have positive weight is $G_{(1,0,0)}$. Its weight is
$(1-g_2)(1-g_3)=D(G)$. A uniform gap at this vertex will therefore give a strict
improvement whenever $D(G)>0$. To estimate the gap,
let $v_0=1+\det B$ and let $\lambda_j$ be the squared singular values
of $B$. Then
\begin{align*}
 |\cof B|_{\F}^2&=\sum_{i<j}\lambda_i\lambda_j
 =\tfrac12\big[9-\textstyle\sum_i\lambda_i^2\big]\le 3,\\
 |C|_{\F}^2&=3+|\cof B|_{\F}^2+6\det B\le6v_0,\\
 Z-\|C\|&\ge2+v_0-\sqrt{6v_0}
 =\tfrac12+(\sqrt{v_0}-\sqrt{3/2})^2.
\end{align*}
Thus the gap at the rank-one vertex is at least $1/2$. Multiplication
by its weight $D(G)$ gives
\begin{equation}\label{c3:strict}
 C:G\le Z+2\det G-\tfrac12D(G)\qquad(\|G\|=1,\ \det G\ge0).
\end{equation}
We now return to $P_t$. When $|W|_{\F}=\sqrt3\,t$ take $B=W/t$. Expanding \eqref{c3:poly} gives
\[
 2P_t=t^2 A:\cof B-t^3\det B+t^2B:A-3t^3=t^3[C:(A/t)-Z].
\]
For $M\le t$ insert $G=A/t$ into \eqref{support} to obtain $P_t\le J$. For $M>t$
use $G=A/M$ in \eqref{c3:strict} to get
\begin{align*}
 P_t&\le\tfrac12t^3[(M/t-1)Z+2J/(tM^2)-MD(A)/(2t)]\\
 &\le2t^2(M-t)+t^2J/M^2-\tfrac14 Mt^2D(A)
 =J-H_t(A)-\tfrac14 Mt^2D(A).
\end{align*}
When $|W|_{\F}<\sqrt3\,t$, we have $W=A$ and $P_t=J$. For $M>t$ the product of the
two smaller singular values is bounded by half their sum of squares, so
\[
 \frac{J}{M^2}\le\frac{3t^2-M^2}{2M}\le\frac{2t^2}{M+t}.
\]
The second inequality follows from $4Mt^2-(3t^2-M^2)(M+t)=(M-t)(M^2+2Mt+3t^2)$.
Thus $H_t=(M-t)[(M+t)J/M^2-2t^2]\le0$. For $M=1$ and $t<1/2$, the case $W=A$ is
impossible, since $|A|_{\F}\ge1>\sqrt3\,t$. Thus $|W|_{\F}=\sqrt3\,t$, and the
preceding bound gives \eqref{lowrem}.
\end{proof}
\begin{proof}[Proof of Proposition~\ref{prop:comparison} for $n=2k$ and $n=3$]
By \eqref{c3:scale} we may take $M=1$, so $J=\theta$.
Integration of $H_t$ gives
\begin{align*}
 \int_0^1 H_t(A)t^{q-1}\dd t
 &=\theta\left(\frac1q-\frac1{q+a}\right)
 -\frac a{n-a}\left(\frac1{q+a}-\frac1{q+n}\right)
 =\frac a{q(q+a)}\left(\theta-\frac q{q+n}\right).
\end{align*}
Integrating \eqref{lowrem} on $0<t<1/2$ and using \eqref{pointpoly}
at the remaining scales gives
\begin{equation}\label{evenproof}
 \int_0^\infty (J-P_t)t^{q-1}\dd t
 \ge\frac a{q(q+a)}\left(\theta-\frac q{q+n}\right)
     +\frac{c_n2^{-q-a}}{q+a}D(A).
\end{equation}
This is \eqref{allpt} with the stated value of $b_n(q)$.
\end{proof}

\Needspace{6\baselineskip}
\subsection{The comparison in odd dimensions greater than three}\label{sub:kernel}
In the rest of this section $n=2k+1$, $k\ge2$, $\|A\|=1$ and
$\theta=\det A\ge0$. Write
\[
 \alpha=\frac{k+1}n,\quad \beta=\frac kn,\quad\kappa=\frac{k}{k+1},
 \qquad z=\log t,\quad x=t^k,\quad \dd\mu(z)=e^{qz}\dd z .
\]
In the pointwise argument we index the fields by $z=\log t$ and write
$B_z=W_{e^z}$ and $R_z=X-B_z$. In spatial averages we retain the original scale
$t$.
For an admissible family we have almost everywhere
\begin{equation}\label{admissible}
 |B_z|\le x,\qquad |B_z|=x\ \text{or}\ B_z=X,\qquad R_z=0\ \ (z\gg1).
\end{equation}
Enlarge $L$ in the definition of admissibility so that $L>1$. Set
\[
 N=\{z:|B_z|>x\}\cup\{z:|B_z|\ne x,\ B_z\ne X\}
   \cup\{z:z>\log L,\ R_z\ne0\}.
\]
By \eqref{admissible}, $N$ is null. On $N$ redefine $B_z$ by $B_z=xI$ for $z\le0$
and $B_z=X$ for $z>0$. Since $|I|=1$ and $|X|\le1$, \eqref{admissible} now holds
everywhere. This changes neither integral, since the exceptional pairs lie in
$(N\times\R)\cup(\R\times N)$.

To see why two scales enter \eqref{physical}, test the expression
$(X-B):(Y-tB)$ at the radial matrix $A=A_\theta$.
For $0<t<1$ and $\theta<1$, the diagonal entries of $Y+tX$ take the two distinct
values $\theta+t$ and $1+t\theta$. Set $H=Y+tX-[(Y+tX):I]I$.
Then $H:I=0$ and $H\ne0$. On the sphere $|B|=x$ take the curve
\[
 B(s)=x\frac{xI+sH}{|xI+sH|},\qquad |xI+sH|^2=x^2+s^2|H|^2 .
\]
Thus $B(0)=xI$ and $B'(0)=H$. Differentiating the single-scale term along this curve gives
\begin{align*}
 \left.\frac{\mathrm d}{\mathrm ds}\right|_{s=0}
 (X-B(s)):(Y-tB(s))
 &=-H:(Y-txI)-t(X-xI):H\\
 &=-H:(Y+tX)+2tx\,H:I=-|H|^2<0 .
\end{align*}
Thus $B=xI$ fails even to be stationary for the single-scale
expression. We now examine the correction in \eqref{physical}.

For the projections with zero background, \eqref{nullmulti} gives
$\langle R_t:Y\rangle=\langle R_t:T_A R_s\rangle=0$ for every $t,s>0$,
including $t=s$. We may therefore change the coefficient of $R_t:Y$
and add pairings of residuals at equal or distinct scales without
changing the spatial mean of the single-scale expression. We use this
freedom to cancel the tangential variation above. The kernel $c$ in
\eqref{c3:weights} gives $d(q)$ and $m(q)-1$ through two weighted integrals.
Indeed,
\[
 d(q)=\int_0^\infty e^{-(q+k)v}c(v)\dd v,\qquad
 m(q)=1+\int_0^\infty e^{-qv}(1-e^{-kv})c(v)\dd v.
\]
For $0<t<1$ the radial residual at the smaller scale
$te^{-v}$ is $X-t^ke^{-kv}I$. Its two terms give the factors $1$
and $e^{-kv}$ in these moments.

Write $m=m(q)$ and $d=d(q)$. Reducing the two terms in $d$ to a
common denominator gives
\[
 d=\frac{(k+1)(q+2k)}{k(q+k+1)(q+2k+1)},\qquad
 0<d\le d(0)=\frac2n .
\]
On $L^2(\mu)$ let
\[
 (\mathcal K R)(z)=\int_{\R} e^{q\min(0,u-z)}c(|u-z|)R_u\dd u .
\]
After multiplication by $e^{qz}$ the kernel is $e^{q\min(u,z)}c(|u-z|)$, symmetric
in $u,z$. The isometry $R_z\mapsto e^{qz/2}R_z$ takes $\mathcal K$ to convolution
with $e^{-q|z|/2}c(|z|)$. This kernel belongs to $L^1$, so the operator is bounded
and self-adjoint. By symmetry, the integral over $z<u$ is one half of the integral over $\R^2$.
Here we use both the symmetry of the weighted kernel and the self-adjointness
of $T_A$. Hence
\begin{equation}\label{func}
 \mathcal I_q(A,W)=\mathcal J_q(A,B):=
 \int R:(mY-tB)\dd\mu
 -\frac12\int R:T_A(\mathcal K-d)R\dd\mu .
\end{equation}
Here $d$ acts by scalar multiplication.
\begin{proposition}\label{prop:odd}
Let $n=2k+1\ge5$, $\|A\|=1$ and $\theta=\det A\ge0$. For every $q>0$ and every
measurable family $B$ satisfying \eqref{admissible}, we have
\begin{equation}\label{target}
 \mathcal J_q(A,B)\ge
 \frac{2k(k+1)}{nq(q+k+1)}
 \left(\theta-\frac q{n+q}\right)+c_{n,q}D(A).
\end{equation}
The constant $c_{n,q}$ is uniformly positive for $q$ in compact subintervals of
$(0,\infty)$.
\end{proposition}

We first reduce the comparison to matrices of the form
$UA_\theta V^{\mathsf T}$. The reduction must preserve the mixed
terms for every pair of scales. For this reason we use the same
rank-one splitting at all scales. On the resulting branches the
sphere constraint will hold in mean square, which is enough for
the argument in Section~\ref{sec:odd}.
\begin{lemma}\label{c3:split}
There is a finite probability space carrying a random matrix $A_\omega$ with
singular values $(1,\ldots,1,\theta)$ and determinant $\theta$. We use the same
$A_\omega$ at every scale. With
$X_\omega=X(A_\omega)$ and $Y_\omega=Y(A_\omega)$ one has
\begin{equation}\label{expect}
 \mathbb E X_\omega=X,\quad \mathbb E Y_\omega=Y,\quad
 \mathbb E T_{A_\omega}=T_A,\quad
 X_\omega:Y_\omega=\theta,\quad |X_\omega|^2=\alpha+\beta\theta^2=:x_0^2 .
\end{equation}
For each measurable $B$ satisfying \eqref{admissible} there are measurable
families $B^\omega$ satisfying \eqref{average} and \eqref{laminate}. In
particular, on the set $S$ defined below the sphere constraint holds in mean
square over the branches.
\end{lemma}
\begin{proof}
In oriented singular frames write $A$ as $\operatorname{diag}(s_1,\ldots,s_n)$
with $s_1\ge\cdots\ge s_n$. For a singular matrix one may reverse frame vectors
belonging to a zero singular value to fix the orientations. Reserve the original
$s_n$ direction. As long as at least two singular values among the first $n-1$
directions are below one, choose two of them, $u,v$, and replace their diagonal block with
equal probability by
\[
 C_\pm=\begin{pmatrix}u&\pm\sqrt{(1-u^2)(1-v^2)}\\0&v\end{pmatrix}.
\]
The determinant of $C_\pm$ is $uv$, and the squared singular values sum to
$u^2+v^2+(1-u^2)(1-v^2)=1+u^2v^2$. Thus $C_\pm^{\mathsf T}C_\pm$ has
characteristic polynomial $(s-1)(s-u^2v^2)$, so the singular values of $C_\pm$ are
$1$ and $uv$. The two blocks differ by a rank-one matrix and satisfy
$(C_++C_-)/2=\operatorname{diag}(u,v)$. In the original frames the two matrices
still differ by a rank-one matrix and their mean is the parent matrix.
In the expansion of any minor along a rank-one line
$A+\lambda h\otimes l$, terms containing at least two perturbed columns vanish
because these columns are collinear. Each minor is therefore affine in $\lambda$,
so its expectation equals its value before the split.
On each branch take $U_\pm,V_\pm\in SO(2)$ acting only in the chosen plane so that
\[
 U_\pm^{\mathsf T}C_\pm V_\pm=\operatorname{diag}(1,uv).
\]
Indeed, if $uv>0$, the left and right singular frames have the same orientation,
so one may reverse both last vectors together if necessary.
If $uv=0$, the signs of the vectors for the zero singular value can be chosen
independently. We leave the other axes fixed and do not reorder the singular
directions after a split.
Each step decreases the number of singular values below one in the first $n-1$
directions by one and preserves their product. If one such value remains, it equals
$\prod_{i<n}s_i$. Pairing this product with the original $s_n$ in the final
split gives the singular values $1$ and $\theta$.
When $A$ is already radial, no split is necessary.
In all cases the terminal matrices have the form
$U_\omega A_\theta V_\omega^{\mathsf T}$, with $U_\omega,V_\omega\in SO(n)$.
Successive conditional expectations preserve each minor. This proves
the first two identities in \eqref{expect} and gives
$\mathbb E A_\omega=A$. Linearity in $A$ now gives the third.
By \eqref{c2:minor-norms}, $X_\omega:Y_\omega=\det A_\omega=\theta$.
Finally, separating the $k$-sets according as they contain $n$ or
not, we obtain
\[
 |X_\omega|^2=
 \frac{\binom{n-1}{k}+\theta^2\binom{n-1}{k-1}}{\binom nk}
 =\frac{n-k}n+\frac kn\theta^2 .
\]
We next choose $B_z^\omega$. If $B_z\ne X$, set $B_z^\omega=B_z$ on every branch.
If $B_z=X$, the choice $B_z^\omega=X_\omega$ is possible when $x\ge x_0$. If
$B_z=X$ and $x<x_0$, we interpolate between $X$ and $X_\omega$ so that $\mathbb
E|B_z^\omega|^2=x^2$.
Let $S_0=\{z:B_z\ne X\}$ and $S=S_0\cup\{z:x<x_0\}$. Put
\[
 \lambda_z=\begin{cases}
 0,&z\in S_0,\\
 \sqrt{(x^2-|X|^2)/(x_0^2-|X|^2)},&z\in S\setminus S_0,\\
 1,&z\notin S ,
 \end{cases}
 \qquad Z_\omega=X_\omega-X,\qquad B_z^\omega=B_z+\lambda_z Z_\omega .
\]
On $S\setminus S_0$ we have $B_z=X$, so \eqref{admissible} gives
$|X|\le x<x_0$ and the denominator is positive.
By \eqref{expect}, $\mathbb E Z_\omega=0$ and $\mathbb E|Z_\omega|^2=x_0^2-|X|^2$.
If $x_0^2=|X|^2$, then $S\setminus S_0$ is empty and $X_\omega=X$ on every
branch of positive probability. Expanding the square gives
\begin{equation}\label{average}
 \mathbb E|B_z^\omega|^2=|B_z|^2+\lambda_z^2(x_0^2-|X|^2)=x^2\quad(z\in S),
 \qquad B_z^\omega=X_\omega\quad(z\notin S).
\end{equation}

In the common coordinates of the original matrix, $\mathbb E B_z^\omega=B_z$
for every choice of $\lambda_z$, since $\mathbb E Z_\omega=0$.
On $S\setminus S_0$ the condition $\mathbb E|B_z^\omega|^2=x^2$
then determines the nonnegative square root above. To see why we
need the sphere constraint only in mean square, fix $z\in S$ with
$z<0$. Write $\widetilde B_z^\omega$ for $B_z^\omega$ in the singular frames of
its branch and put $D_z=xI-\widetilde B_z^\omega$.
The changes of frame preserve norms, so \eqref{average} gives
\[
 x^2=\mathbb E|xI-D_z|^2
     =x^2-2x\mathbb E(D_z:I)+\mathbb E|D_z|^2,\qquad
 2x\mathbb E(D_z:I)=\mathbb E|D_z|^2.
\]
By \eqref{first}, the term linear in $D_z$ in the expansion about
$xI$ is a multiple of $D_z:I$ with the same coefficient on every
branch. Its average is therefore a multiple of $\mathbb E|D_z|^2$.

Write $R_z^\omega=X_\omega-B_z^\omega$.
For $z\in S$ with $z>0$, we have $x>1\ge x_0$, so $z\in S_0$ and
$\lambda_z=0$. Hence $|B_z^\omega|=x$ on every branch.
For $z\in S$ with $z<0$, write $p_\omega>0$ for the probability of a branch.
By \eqref{average},
\[
 p_\omega |B_z^\omega|^2
 \le\sum_{\omega'}p_{\omega'}|B_z^{\omega'}|^2=x^2,\qquad
 |B_z^\omega|\le p_\omega^{-1/2}e^{kz}.
\]
Since $x<x_0$ for $z$ sufficiently negative, $R_z^\omega$ is bounded
as $z\to-\infty$. For all sufficiently large $z$ we have $R_z^\omega=0$.
Thus $R^\omega\in L^2(\mu)$ on each branch, and the boundedness of
$\mathcal K$ allows us to define $\mathcal J_q(A_\omega,B^\omega)$ by
the integrals in \eqref{func}.

Averaging preserves the pairings $R_z:Y$ and $R_z:T_A R_u$. The pairing $R_z:B_z$
acquires an additional nonnegative term. Indeed, $T_{A_\omega}X_\omega=Y_\omega$
and \eqref{expect} give
\begin{align*}
 \mathbb E[T_{A_\omega}Z_\omega]&=Y-T_AX=0,\\
 \mathbb E[Z_\omega:Y_\omega]&=\theta-X:Y=0,\\
 \mathbb E[Z_\omega:T_{A_\omega}Z_\omega]&=\theta-2X:Y+X:T_AX=0 .
\end{align*}
Expanding $R_z^\omega=R_z+(1-\lambda_z)Z_\omega$ on this common probability space yields
\begin{align*}
 \mathbb E[R_z^\omega:T_{A_\omega}R_u^\omega]
 &=R_z:T_AR_u+(1-\lambda_u)R_z:\mathbb E[T_{A_\omega}Z_\omega]+(1-\lambda_z)R_u:\mathbb E[T_{A_\omega}Z_\omega]\\
 &\quad +(1-\lambda_z)(1-\lambda_u)\mathbb E[Z_\omega:T_{A_\omega}Z_\omega]
 =R_z:T_AR_u,\\
 \mathbb E[R_z^\omega:Y_\omega]&=R_z:Y, \qquad
 \mathbb E[R_z^\omega:B_z^\omega]=R_z:B_z+\lambda_z(1-\lambda_z)(x_0^2-|X|^2).
\end{align*}
The last pairing enters \eqref{func} with coefficient $-t$. Moving its
additional term to the other side gives
\begin{equation}\label{laminate}
 \mathcal J_q(A,B)=\mathbb E\mathcal J_q(A_\omega,B^\omega)
 +\int t\lambda_z(1-\lambda_z)(x_0^2-|X|^2)\dd\mu .
\end{equation}
The last term is nonnegative by \eqref{expect} and Jensen's inequality.
\end{proof}

\smallskip
\noindent\textit{The radial family.}
We compute the first variation and the value of the integral for the
family against which all branches will be compared.
Rotate each branch of \eqref{laminate} into its oriented singular
frames. Orthogonality of the exterior powers and covariance of $T$
preserve both the energy and the norms in \eqref{average}.
In these frames $A=A_\theta$. Write $T=T_A$, let $P$ project onto
the coordinate subspace indexed by $k$-sets containing $n$, and put
$Q_0=I-P$ and $\delta=1-\theta$. In \eqref{defT}, to
compute the diagonal output at $I'$ for a diagonal input, select one index $i$ in
the complement of $I'$ and take the other $k$ as the input index set. If $n\in
I'$, none of the $k+1$ input index sets contains $n$, and each carries weight
$1/(k+1)$. If $n\notin I'$, only the choice $i=n$ yields an input set omitting
$n$, with weight $\theta/(k+1)$. The remaining $k$ input sets contain $n$. Thus
\begin{align}
 &|P|^2=\beta,\qquad |Q_0|^2=\alpha,\qquad X=I-\delta P,\qquad Y=I-\delta Q_0,\notag\\
 &TP=\kappa Q_0,\qquad TQ_0=P+\frac{\theta}{k+1}Q_0,\qquad
 TI=\kappa I+\frac{Y}{k+1} .\label{Tform}
\end{align}

Set $B_*=xI$ for $z\le0$ and $B_*=X$ for $z>0$. Then $R_*=(X-xI)\one_{\{z\le0\}}$.
We first determine when the first variation at $B_*$ vanishes in every tangential
direction supported in $z<0$.
Let $H$ be a bounded
matrix field with compact support in $(-\infty,0)$. Since $T$ and
$\mathcal K$ are commuting self-adjoint operators and $R=X-B$,
differentiating \eqref{func} gives
\[
 \left.\frac{\mathrm d}{\mathrm ds}\right|_{s=0}
 \mathcal J_q(A_\theta,B+sH)
 =-\int H:\big[mY-T(\mathcal K-d)R+tX-2tB\big]\dd\mu .
\]
At $B=xI$ a tangent vector satisfies $H:I=0$, so the term $2tB$
drops out. For the radial family we must therefore make
$mY-T(\mathcal K-d)R+tX$ a multiple of $I$ on $z<0$. Since
$X+Y=(1+\theta)I$, the single-scale coefficient splits as
\[
 Y+tX=t(1+\theta)I+(1-t)Y.
\]
It thus suffices to choose the kernel so that
$mY-T(\mathcal K-d)R$ differs from $tY$ by a multiple of $I$.
The two exponentials in \eqref{c3:weights} give the powers $t$ and
$t^{k+1}=tx$ at the endpoint $u=0$ in the integrals below.

Write
$V=mY-T(\mathcal K-d)R_*$. For $z<0$, integration over $u<z$ and $z<u<0$ gives
\begin{align*}
 \mathcal K(\one_{\{u<0\}})
 &=\frac a{q+1}+\frac b{q+k+1}
     +a(1-t)+\frac b{k+1}(1-t^{k+1})=m+d-at-\frac{btx}{k+1},\\
 \mathcal K(e^{ku}\one_{\{u<0\}})
 &=dx+at\frac{1-t^{k-1}}{k-1}+bt^{k+1}(t^{-1}-1)\\
 &=dx+\frac a{k-1}(t-x)+b(x-tx)=dx+bt(1-x).
\end{align*}
Here $a/(k-1)=b$ removes the isolated $x$ term and $a+b/(k+1)=1$ normalizes the
constant term. Solving these two equations gives
\[
 a=(k-1)b,\qquad
 \left(k-1+\frac1{k+1}\right)b=\frac{k^2}{k+1}\,b=1,
 \qquad b=\frac{k+1}{k^2},\quad a=1-\frac1{k^2}.
\]
Substituting
$TX=Y$ and \eqref{Tform} yields
\begin{align}
 V&=t\left(a+\frac{bx}{k+1}\right)Y+bt(1-x)TI
 =tY+\frac{t(1-x)}k I,\notag\\
 V+tX&=t[1+\theta+(1-x)/k]I\qquad(z<0).\label{first}
\end{align}
For the variation $B_*+sH$ the density of the first variation is
$-H:(V+tX-2tB_*)$. By \eqref{first}, $V+tX-2tB_*$ is a multiple of $I$ for $z<0$,
where $B_*=xI$. Hence the first variation vanishes whenever $H:I=0$ there.
For $z>0$ only $u<0<z$ contributes. For $j=1,k+1$ and $l=0,k$,
\[
 \int_{-\infty}^0 e^{(q+j)(u-z)}e^{lu}\dd u
 =\frac{t^{-q-j}}{q+j+l}.
\]
For $t\ge1$ we use the scalar functions $C(t)$ and $W(t)$ defined below. Primes
denote derivatives with respect to $t$, taken from the right at $t=1$. Here and
in Section~\ref{sec:odd}, $W(t)$ is distinct from the matrix field $W_t$. Put
\[
 C(t)=\frac{a t^{-q-1}}{q+k+1}+\frac{b t^{-q-k-1}}{q+2k+1},\qquad
 W(t)=m-\frac{a t^{-q-1}}{q+1}-\frac{b t^{-q-k-1}}{q+k+1}+C(t) .
\]
Since $TI-Y=\kappa\delta Q_0$, one has $V=WY+\kappa\delta C Q_0$. With
$(j,p_j)=(1,a),(k+1,b)$ we have
\[
 W=m-\sum_j\frac{k p_j t^{-q-j}}{(q+j)(q+j+k)},\quad
 W'=\sum_j\frac{k p_jt^{-q-j-1}}{q+j+k},\quad
 C'=-\sum_j\frac{(q+j)p_jt^{-q-j-1}}{q+j+k}.
\]
Thus $W$ is increasing and concave and $C$ decreasing and convex. Since
$a+b=1/\kappa$, we have $W(1)=1$, $W'(1)=kd\le2k/n$, $C(1)=d$ and
$C'(1)=-1/\kappa+kd$. The tangent bounds $W(t)\le1+kd(t-1)$ and $C(t)\ge
d+C'(1)(t-1)$ imply
\begin{equation}\label{WC}
 0\le t-W\le t-1,\qquad 0\le\kappa(d-C)\le(1-\kappa kd)(t-1).
\end{equation}

It remains to evaluate $\mathcal J_q(A_\theta,B_*)$.
We separate the terms in \eqref{func} and exhibit the common
factor $\theta-q/(q+n)$.
By \eqref{Tform}, $I:Y=\beta+\alpha\theta$, $I:X=\alpha+\beta\theta$ and
$I:TI=1-\delta/n$. Set
\[
 \tau=\theta-\frac q{q+n},\quad
 D_1=\frac{\beta(n+q)}{q(q+k)},\quad
 D_2=\frac{\alpha}{q+k}-\frac1{n(q+2k)}
 =\frac{k(q+n)}{n(q+k)(q+2k)} .
\]
Using $\int_{-\infty}^0e^{(q+j)z}\dd z=1/(q+j)$ gives
\begin{align*}
 \int R_*:Y\dd\mu
 &=\frac\theta q-\frac{\beta+\alpha\theta}{q+k}
 =\frac{(k+\beta q)\theta-\beta q}{q(q+k)}=D_1\tau,\\
 \int tR_*:B_*\dd\mu
 &=\frac{\alpha+\beta\theta}{q+k+1}-\frac1{q+n}
 =\frac{\beta[(q+n)\theta-q]}{(q+k+1)(q+n)}
 =\frac{\beta\tau}{q+k+1}.
\end{align*}
On $z<u<0$ put $v=e^{z-u}$ and $s=e^u$. Then $e^{qz}\dd z\dd u=v^{q-1}s^{q-1}\dd
v\dd s$ with $0<v,s<1$. Integrating first in $s$ yields
\begin{align*}
 \int_0^1 s^{q-1}(X-v^ks^k I):T(X-s^k I)\dd s
 &=\frac\theta q-\frac{(1+v^k)(\beta+\alpha\theta)}{q+k}
       +\frac{v^k(1-\delta/n)}{q+2k}\\
 &=D_1\tau-v^k\left[\frac{\beta+\alpha\theta}{q+k}-\frac{2k+\theta}{n(q+2k)}\right]
 =(D_1-v^kD_2)\tau .
\end{align*}
The bracket has numerator $k[(n+q)\theta-q]$ over $n(q+k)(q+2k)$. For $j=0,k$ we have
\[
 \int_0^1v^{q+j-1}c(-\log v)\dd v=\frac a{q+j+1}+\frac b{q+j+k+1}
 =\begin{cases}m-1+d,&j=0,\\ d,&j=k.\end{cases}
\]
Setting $v=1$ in the integral with respect to $s$ gives $\int
R_*:TR_*\dd\mu=(D_1-D_2)\tau$. Thus the local term contributes $\tfrac
d2(D_1-D_2)\tau$. The coefficient of $\tau$ in \eqref{func} is therefore
\begin{align*}
 &mD_1-\frac{\beta}{q+k+1}+\frac d2(D_1-D_2)-(m-1+d)D_1+dD_2=D_1-\frac\beta{q+k+1}-\frac d2(D_1-D_2).
\end{align*}
Multiplying $D_1-D_2=2k^2(q+n)/[nq(q+k)(q+2k)]$ by $d/2$ gives
$k(k+1)/[nq(q+k)(q+k+1)]$. Finally,
\[
 (q+n)(q+k+1)-q(q+k)-(k+1)=2(k+1)(q+k)
\]
gives
\begin{equation}\label{reference}
 \mathcal J_q(A_\theta,B_*)=\frac{2k(k+1)}{nq(q+k+1)}
 \left(\theta-\frac q{q+n}\right).
\end{equation}

\Needspace{12\baselineskip}
\section{Multiscale comparison in higher odd dimensions}\label{sec:odd}

We prove Proposition~\ref{prop:odd}.
Lemma~\ref{c3:split} expresses the energy as the mean of the branch energies
plus a nonnegative interpolation term. In the singular frames of $A_\omega$ we
compare $B^\omega$ with the same radial family $B_*$ on every branch.
The active set $S$ is common to all branches. We take $(-\infty,0)$ as the
reference set and disregard $z=0$. The decomposition in \eqref{c4:decomp}
separates the change in the active set from the change in direction on each
branch. On $S\cap(-\infty,0)$ we shall use the mean square constraint over the
branches in \eqref{average}.

We must bound the mixed term without losing the part of the quadratic form that
controls $D(A)$. Completing the square in two directions leaves an error
depending only on the added and omitted levels.

Fix $n=2k+1$, $k\ge2$, $q>0$ and $0\le\theta\le1$. As before,
$t=e^z$, $x=t^k$, $\dd\mu=e^{qz}\dd z$ and $\delta=1-\theta$.
In the singular frames of each branch $B_*=xI$ for $z\le0$ and
$B_*=X(A_\theta)$ for $z>0$. Its energy is given by \eqref{reference}.

\Needspace{6\baselineskip}
\subsection{Expansion about the radial family}\label{c4:expand}

Recall that $S_0=\{z:B_z\ne X(A)\}$ and $S=S_0\cup\{z:x<x_0\}$. Relative to the
reference set $\{z<0\}$, the omitted and added levels are
\[
 M_-=\{z<0:z\notin S\},\qquad M_+=\{z>0:z\in S\},\qquad
 g=\one_{M_+}-\one_{M_-}.
\]

We include $\{z:x<x_0\}$ because $B_z=X(A)$ may hold even when $|X_\omega|=x_0>x$,
in which case the interpolation in \eqref{average} is needed. For $z\ne0$ we have
$g=\one_S-\one_{\{z<0\}}$.

Since $S_0$ and $S$ were defined before the changes of frame, $M_-$, $M_+$ and
$g$ are common to all branches. Fix a branch and denote its field in the
singular frames of $A_\omega$ by $B_z$. In these frames
$X=X(A_\theta)=I-\delta P$, $R_z=X-B_z$ and $R_*=X-B_*$. The jump of $B_*$ at
zero is $X-I=-\delta P$. We separate the term $-\delta gP$ in
$R-R_*=B_*-B$ because
\eqref{Tform} gives $P:T_{A_\theta}P=\kappa P:Q_0=0$. The term quadratic in $g$
therefore vanishes in the convolution.

We use $D_z$ for the matrix deviation
at level $z$, reserving $D(A)$ for the scalar in \eqref{defD}.
For $z\ne0$ put
\begin{equation}\label{c4:decomp}
 D_z=\begin{cases}
 xI-B_z,&z<0,\ z\in S,\\
 (x-1)I,&z\in M_-,\\
 I-B_z,&z\in M_+,\\
 0,&z>0,\ z\notin S.
 \end{cases}
 \qquad \Delta R=R-R_*=D-\delta gP .
\end{equation}
Substituting $X=I-\delta P$ on $M_-$ and $M_+$ gives
\[
 \Delta R=xI-X=(x-1)I+\delta P\quad(z\in M_-),\qquad
 \Delta R=X-B_z=I-B_z-\delta P\quad(z\in M_+).
\]
In the two remaining cases $\Delta R=D_z$, which proves \eqref{c4:decomp}.
Since $x\ge x_0\ge\sqrt{\alpha}$ on $M_-$, this set is bounded below. By
\eqref{admissible}, $M_+$ is bounded above.
For sufficiently negative $z$ we have $x<x_0$, hence $z\in S$. On a branch of
probability $p_\omega>0$, \eqref{average} gives $|B_z|\le x/\sqrt{p_\omega}$
and therefore $|D_z|=O(x)$. Thus, with $\gamma(z)=e^{|z|}$,
\[
 \int_\R\gamma |D_z|^2\dd\mu<\infty,\qquad
 \int_{-\infty}^0\gamma x^2\dd\mu=\frac1{q+2k-1}.
\]

The operator $T=T_{A_\theta}$ in \eqref{Tform} and the scale operator $\mathcal K$
are self-adjoint and commute. Consequently,
\begin{align}
 \mathcal J_q(A_\theta,B)-\mathcal J_q(A_\theta,B_*)
 &=\int \big[\Delta R:V-t(R:B-R_*:B_*)\big]\dd\mu\notag\\
 &\quad+\frac d2\int\Delta R:T\Delta R\dd\mu
 -\frac12\int\Delta R:T\mathcal K\Delta R\dd\mu ,
 \label{c4:diff}
\end{align}
where $V=mY-T(\mathcal K-d)R_*$. Since $TP=\kappa Q_0$ and $P:Q_0=0$,
\begin{align*}
 \int gP:T\mathcal K D\dd\mu
 &=\int D:T\mathcal K(gP)\dd\mu
 =\kappa\int(D:Q_0)\mathcal K g\dd\mu,\\
 \int gP:T\mathcal K(gP)\dd\mu&=(P:TP)\int g\mathcal K g\dd\mu=0 .
\end{align*}
It follows that
\begin{align*}
 -\frac12\int\Delta R:T\mathcal K\Delta R\dd\mu
 &=-\frac12\int D:T\mathcal K D\dd\mu
 +\delta\kappa\int(D:Q_0)\mathcal K g\dd\mu .
\end{align*}
To apply Lemma~\ref{c4:schurlem}, we add and subtract $\gamma|D|^2/2$. We
group the positive term and $(d/2)D:TD$ with the convolution terms to form
\eqref{c4:form} below. This leaves the local integrand
\[
 \Phi=\Delta R:V-t(R:B-R_*:B_*)
   +\frac d2(\Delta R:T\Delta R-D:TD)-\frac\gamma2|D|^2.
\]

\emph{Negative levels in $S$.}
Here $B=xI-D$ and $R=R_*+D$. Thus
\[
 R:B-R_*:B_*=(2xI-X):D-|D|^2 .
\]
At this point we average over the branches. For $z\in S$ with $z<0$, expanding
the mean square constraint in \eqref{average} gives
\[
 x^2=\mathbb E|xI-D|^2=x^2-2x\mathbb E(D:I)+\mathbb E|D|^2 .
\]
By \eqref{first}, $V+tX$ is a scalar multiple of $I$ with the same coefficient
on every branch. The averaged linear term thus depends only on $\mathbb
E(D:I)$. Substituting $2x\mathbb E(D:I)=\mathbb E|D|^2$, we obtain
\begin{align*}
 \mathbb E\Phi
 &=\mathbb E\big[(V+tX-2txI):D+(t-\gamma/2)|D|^2\big]=\frac12\left(\frac{t[1+\theta+(1-x)/k]}x-\gamma\right)
       \mathbb E|D|^2\ge0 .
\end{align*}
Indeed, $t/x=t^{1-k}\ge t^{-1}=\gamma$ and $\theta\ge0$.

\emph{Negative levels outside $S$.}
On $M_-$ put $y=1-x$. Then $R=0$, $\Delta R=-yI+\delta P$ and $D=-yI$.
By \eqref{first}, $V-txI=t(yI/\kappa-\delta Q_0)$. Since $\alpha=\beta/\kappa$,
\begin{align*}
 -(X-xI):(V-txI)
 &=t\left(-\frac{y^2}\kappa+\alpha\delta y+\frac{\beta\delta y}\kappa\right)
 =\frac{ty}\kappa(2\beta\delta-y),\\
 \Delta R:T\Delta R-D:TD
 &=-2\delta y\,I:TP=-2\beta\delta y .
\end{align*}
We conclude that
\begin{equation}\label{minus}
 \Phi=L_-:=y\left[\frac{t}{\kappa}(2\beta\delta-y)-d\beta\delta-\frac y{2t}\right].
\end{equation}

\emph{Positive levels.}
On $M_+$ we have $x>1\ge x_0$, so $z\in S_0$ and $\lambda_z=0$. Hence $|B|=x$
on each branch, and we can estimate $\Phi$ before averaging. Here $R_*=0$,
$R=D-\delta P$ and $B=I-D$. Thus
\[
 2D:I=1-x^2+|D|^2,\qquad D:P=\beta-B:P .
\]
Using $V=WY+\kappa\delta C Q_0$ and $TP=\kappa Q_0$, we get
\begin{align*}
 &R:V=W(D:I-\delta\beta)-\delta(W-\kappa C)D:Q_0,\\
 &-tR:B-\frac t2|D|^2=\frac t2(x^2-1)+\delta t B:P,\\
 &\frac d2(R:TR-D:TD)=-d\delta\kappa D:Q_0 .
\end{align*}
The identity $D:P=\beta-B:P$ gives
\[
 D:I-\delta\beta-\delta D:Q_0
 =\theta D:I+\delta(D:P-\beta)
 =\tfrac{\theta}2(1-x^2+|D|^2)-\delta B:P .
\]
Consequently,
\begin{align}
 \Phi&=\frac{\theta}2\big[W|D|^2+(t-W)(x^2-1)\big]+\delta L_+,\notag\\
 L_+&=\frac t2(x^2-1)+(t-W)B:P-\kappa(d-C)D:Q_0 .
 \label{c4:plus}
\end{align}
On $M_+$ we have $x>1$ and $1\le W\le t$ by \eqref{WC}. As $\theta\ge0$, the
first term in \eqref{c4:plus} is nonnegative, so $\Phi\ge\delta L_+$.
On $\{z>0\}\setminus M_+$ we have $B=X=B_*$ and $\Phi=0$.

For fixed $g$, we write the sum of the quadratic and linear terms in $D$ as
\begin{equation}\label{c4:form}
 \mathcal Q(D)=\frac12\int D:[\gamma+T(d-\mathcal K)]D\dd\mu
 +\delta\kappa\int(D:Q_0)\mathcal K g\dd\mu .
\end{equation}
Let $B^\omega_*$ denote the reference family in the original coordinates.
Averaging \eqref{c4:diff}, we use $\mathbb E\Phi\ge0$ on $S\cap(-\infty,0)$,
$\Phi=L_-$ on $M_-$ and $\Phi\ge\delta L_+$ on $M_+$. The last two estimates
hold on each branch. Hence
\begin{equation}\label{goalexpand}
 \begin{aligned}
 &\mathbb E\big[\mathcal J_q(A_\omega,B^\omega)-\mathcal J_q(A_\omega,B^\omega_*)\big]\ge\mathbb E\left[\mathcal Q(D)+\int_{M_-}L_-\dd\mu+
                  \delta\int_{M_+}L_+\dd\mu\right].
 \end{aligned}
\end{equation}
The linear term in \eqref{c4:form} can have either sign. In \eqref{goalexpand}
we must absorb its contribution into the integrals over $M_-$ and $M_+$ while
retaining a positive multiple of $\int\gamma\mathbb E|D_z|^2\dd\mu$ for
\eqref{target}.

\Needspace{6\baselineskip}
\subsection{The quadratic part and the mixed term}\label{c4:convolution}

To estimate $\mathcal K-d$ relative to $\gamma$ in \eqref{c4:form}, we use the
isometry $v(z)\mapsto e^{qz/2}v(z)$ from $L^2(\mu)$ onto $L^2(\dd z)$ with
Lebesgue measure. Since $(z-u)/2+\min(0,u-z)=-|u-z|/2$, this isometry
transforms $\mathcal K$ into convolution with
\[
 K_q(z)=e^{-q|z|/2}c(|z|).
\]

\begin{lemma}\label{c4:schurlem}
Let $\rho=3/4$ for $k=2$, $\rho=4/5$ for $k=3$ and $\rho=91/100$ for $k\ge4$. For every real-valued $v\in L^2(\gamma\,\mathrm dz)$ we have
\begin{equation}\label{Schur}
 -d\int_\R\gamma|v|^2\dd z
 \le\int_\R v(K_q*v-dv)\dd z
 \le\rho\int_\R\gamma|v|^2\dd z .
\end{equation}
\end{lemma}

\begin{proof}
For $j>0$ the Fourier transform of $e^{-j|z|}$ with kernel $e^{-iz\xi}$ is $2j/(j^2+\xi^2)$.
Thus $K_q*$ is positive semidefinite. Together with $\gamma\ge1$ this proves the lower bound.

For the upper bound we use Schur's test with
$h(z)=e^{-\nu|z|}$, $\nu=4/3$. First take $v$ of compact support.
Multiply the inequality
\[
 2|v(z)v(u)|\le |v(z)|^2\frac{h(u)}{h(z)}
                     +|v(u)|^2\frac{h(z)}{h(u)}
\]
by $K_q(z-u)$ and integrate. Symmetry gives
\begin{align*}
 \int v(K_q*v)\dd z
 &\le\frac12\iint K_q(z-u)\left[|v(z)|^2\frac{h(u)}{h(z)}
       +|v(u)|^2\frac{h(z)}{h(u)}\right]\dd u\dd z=\int |v|^2\frac{K_q*h}{h}\dd z .
\end{align*}
The upper bound for compactly supported $v$ follows once we show that
$(K_q*h)/h-d(q)\le\rho\gamma$. It then extends to all $v\in
L^2(\gamma\,\mathrm dz)$ by truncation, since $K_q\in L^1$ and
$v\one_{[-j,j]}\to v$ in both $L^2(\gamma\,\mathrm dz)$ and $L^2(\mathrm dz)$.

To bound $(K_q*h)/h-d(q)$ by its value at $q=0$, we show that the decrease in
$(K_q*h)/h$ is at least $d(0)-d(q)$. Indeed, $h(z-u)/h(z)\ge e^{-\nu|u|}$ and
$\nu\le k$ give
\begin{align*}
 \frac{(K_0-K_q)*h}{h}
 &\ge 2\sum_{(j,p)\in\{(1,a),(k+1,b)\}}p
      \int_0^\infty e^{-(j+\nu)u}(1-e^{-qu/2})\dd u\\
 &=\sum_{(j,p)}\frac{p q}{(j+\nu)(j+\nu+q/2)}
 \ge \sum_{(j,p)}\frac{p q}{(j+k)(j+k+q)}
 =d(0)-d(q).
\end{align*}
Thus $(K_q*h)/h-d(q)\le(K_0*h)/h-d(0)$. For $z\ge0$ and $j\ne\nu$, splitting the integral at $u=0,z$ gives
\begin{align*}
 \int_{\R}e^{-j|z-u|-\nu|u|}\dd u
 &=\frac{e^{-jz}}{j+\nu}
   +\frac{e^{-\nu z}-e^{-jz}}{j-\nu}+\frac{e^{-\nu z}}{j+\nu}=\frac{2j e^{-\nu z}-2\nu e^{-jz}}{j^2-\nu^2}.
\end{align*}
The left side is even in $z$. Substituting $j=1,k+1$ and putting $r=e^{-|z|/3}$, we find
\begin{align*}
& \gamma^{-1}\left(\frac{K_0*h}{h}-d(0)\right)
 =A_0r^2-B_0r^3-\widetilde C_0r^{3k+2},\\
 &A_0=\frac{24}7a,\qquad\qquad
 \widetilde C_0=\frac{2b\nu}{(k+1)^2-\nu^2},\\
 &B_0=\frac{18}7a-\frac{2b(k+1)}{(k+1)^2-\nu^2}+\frac2n .
\end{align*}
For $k\ge3$ it suffices to omit the last, nonpositive term and maximize the
resulting cubic. 
For $A,B>0$, the derivative of $Ar^2-Br^3$ is $r(2A-3Br)$. Hence
\[
 \max_{r\ge0}(Ar^2-Br^3)=
 A\left(\frac{2A}{3B}\right)^2-B\left(\frac{2A}{3B}\right)^3
 =\frac{4A^3}{27B^2}.
\]
For $k\ge4$ put $v=k-4$. Since $b=(k+1)/k^2$,
\begin{align*}
 B_0-\frac{18a}7
 &=\frac2{2k+1}-\frac{18(k+1)^2}{k^2(3k-1)(3k+7)}=\frac{2(9k^4-52k^2-36k-9)}{k^2(2k+1)(3k-1)(3k+7)}\\
 &=\frac{2(9v^4+144v^3+812v^2+1852v+1319)}{k^2(2k+1)(3k-1)(3k+7)}>0 .
\end{align*}
It follows that
\[
 A_0r^2-B_0r^3-\widetilde C_0r^{3k+2}
 \le a\,\frac{24r^2-18r^3}{7}\le \frac{512}{567}<\frac{91}{100}.
\]
For $k=3$ we have $A_0=64/21$ and $B_0=65/28$, whence
\[
 \frac{4A_0^3}{27B_0^2}=\frac{16777216}{21560175}<\frac45 .
\]
For $k=2$ we have $(A_0,B_0,\widetilde C_0)=(18/7,776/455,18/65)$. At $r=1$ the
cubic alone gives $A_0-B_0=394/455>3/4$, so we retain the term $-\widetilde
C_0r^8$. The tangent line to $r^6$ at $r_0=5/6$ gives $r^6\ge6r_0^5r-5r_0^6$.
Consequently,
\begin{align*}
 A_0r^2-B_0r^3-\widetilde C_0r^8
 &\le (A_0+5\widetilde C_0r_0^6)r^2-(B_0+6\widetilde C_0r_0^5)r^3=\frac{715903}{235872}r^2-\frac{77747}{32760}r^3\\
 &\le\frac{76}{25}r^2-\frac{237}{100}r^3
 \le\frac{28094464}{37914075}<\frac34 .
\end{align*}
The coefficient bounds in the last line follow from
\[
 \frac{76}{25}-\frac{715903}{235872}=\frac{28697}{5896800}>0,\qquad
 \frac{77747}{32760}-\frac{237}{100}=\frac{529}{163800}>0 .
\]
\end{proof}

To apply \eqref{Schur} to \eqref{c4:form}, we choose $Z$ so that
$\|Z\|_2^2=\int\gamma|D_z|^2\dd\mu$. Set
\[
 \mathcal L=\gamma^{-1/2}(K_q*-d)\gamma^{-1/2},\qquad
 Z=e^{qz/2}\sqrt\gamma D,\qquad
 H=\gamma^{-1/2}\big(K_q*(e^{qz/2}g)\big).
\]
Taking $v=\gamma^{-1/2}u$ in \eqref{Schur}, we obtain
\[
 -d\|u\|_2^2\le\langle u,\mathcal L u\rangle\le\rho\|u\|_2^2
 \qquad (u\in L^2(\mathrm dz)).
\]
Here $H$ is scalar-valued and $Z$ is matrix-valued. We use the $L^2(\dd z)$
inner product, with the normalized Frobenius product in the matrix-valued case.
The kernel $K_q$
is even, so $\mathcal L$ is self-adjoint. The bounds above and $d\le2/n<\rho$
give $\|\mathcal L\|\le\rho$. Since $\mathcal L$ acts componentwise, it
commutes with $T$. The mixed term in \eqref{c4:form} involves only the $Q_0$ component of $D$.
Since $TQ_0$ lies in the span of $Q_0$ and $P$, we restrict $T$ to this
invariant plane. By \eqref{Tform} and $\beta/\alpha=\kappa$,
\[
 T\frac{Q_0}{\sqrt\alpha}
 =\frac{\theta}{k+1}\frac{Q_0}{\sqrt\alpha}+\sqrt\kappa\,\frac P{\sqrt\beta},
 \qquad T\frac P{\sqrt\beta}=\sqrt\kappa\,\frac{Q_0}{\sqrt\alpha}.
\]
In the orthonormal basis $Q_0/\sqrt\alpha,P/\sqrt\beta$, the restriction of
$T$ to this plane has matrix
\[
 \begin{pmatrix}\theta/(k+1)&\sqrt\kappa\\ \sqrt\kappa&0\end{pmatrix}.
\]
Write $Z_1,Z_2$ for the corresponding coordinates and $Z_\perp$ for the orthogonal component. By \eqref{c4:form},
\[
 \mathcal Q(D)=\tfrac12\langle Z,(I-T\mathcal L)Z\rangle
       +\delta\kappa\sqrt\alpha\langle Z_1,H\rangle.
\]
The orthogonal complement is invariant under $T$ by self-adjointness.
The bound $\|T\mathcal L\|\le\|T\|\|\mathcal L\|\le\rho$ gives
$I-T\mathcal L\ge(1-\rho)I$.

Using this bound and $\|Z_1\|_2\le\|Z\|_2$ in \eqref{c4:form} would give
\[
 \mathcal Q(D)\ge
 \frac{1-\rho}{2}\|Z\|_2^2
 -\delta\kappa\sqrt\alpha\,\|Z\|_2\|H\|_2
 \ge -\frac{\delta^2\kappa^2\alpha}{2(1-\rho)}\|H\|_2^2 .
\]
In dimension five the factor $(1-\rho)^{-1}$ is too large for the estimate on
$M_-$. We retain the coupling of $Z_1$ and $Z_2$ to improve this factor. We
compare the two constants in the next subsection.

Completing the square in the first two coordinates gives
\begin{align*}
 \langle Z,(I-T\mathcal L)Z\rangle
 &=\langle Z_\perp,(I-T\mathcal L)Z_\perp\rangle +\|Z_2-\sqrt\kappa\,\mathcal L Z_1\|_2^2+\left\langle Z_1,\left(I-\frac{\theta}{k+1}\mathcal L
                        -\kappa\mathcal L^2\right)Z_1\right\rangle .
\end{align*}
Since $\mathcal L$ is self-adjoint and $\|\mathcal L\|\le\rho$, the operator
acting on $Z_1$ is bounded below by $b_\theta I$, where
\[
 b_\theta=1-\frac{\theta\rho}{k+1}-\kappa\rho^2
 \ge (1-\rho)(1+\kappa\rho)>0.
\]
The inequality follows from $\theta\le1$ and $1/(k+1)=1-\kappa$.
Completing the square once more, we find
\begin{align*}
 \mathcal Q(D)&\ge \frac{b_\theta}2\|Z_1\|_2^2
       +\delta\kappa\sqrt\alpha\langle Z_1,H\rangle=\frac{b_\theta}2\left\| Z_1+\frac{\delta\kappa\sqrt\alpha}{b_\theta}H\right\|_2^2
   -\frac{\delta^2\kappa^2\alpha}{2b_\theta}\|H\|_2^2 .
\end{align*}
Thus
\begin{equation}\label{Qprice}
 \mathcal Q(D)\ge-\frac{\delta^2\kappa^2\alpha}{2b_\theta}\|H\|_2^2
 \ge-\frac{\delta\kappa^2\alpha}{2(1-\kappa\rho^2)}\|H\|_2^2 .
\end{equation}
The second bound is linear in $\delta$, as is the contribution $\delta L_+$ in
\eqref{goalexpand}. It follows from
$b_\theta-\delta(1-\kappa\rho^2)=\theta(1-\rho)(1+\kappa\rho)\ge0$.

To retain a positive multiple of $\|Z\|_2^2$ for the $D(A)$ term in
\eqref{target}, we reserve a fraction $\sigma\in(0,1)$ of the quadratic form.
Applying \eqref{Qprice} to the remaining fraction with $H$ replaced by
$H/(1-\sigma)$ gives
\begin{align*}
 \mathcal Q(D)
 &=\frac{\sigma}2\langle Z,(I-T\mathcal L)Z\rangle+(1-\sigma)\left[\frac12\langle Z,(I-T\mathcal L)Z\rangle
       +\delta\kappa\sqrt\alpha\left\langle Z_1,\frac H{1-\sigma}\right\rangle\right]\\
 &\qquad\ge\frac{\sigma(1-\rho)}2\|Z\|_2^2
 -(1-\sigma)\frac{\delta\kappa^2\alpha}{2(1-\kappa\rho^2)}
 \left\|\frac{H}{1-\sigma}\right\|_2^2 .
\end{align*}
This yields
\begin{equation}\label{c4:reserve}
 \mathcal Q(D)\ge \frac{\sigma(1-\rho)}2\|Z\|_2^2
 -\frac{\delta\kappa^2\alpha}{2(1-\sigma)(1-\kappa\rho^2)}\|H\|_2^2.
\end{equation}

\Needspace{6\baselineskip}
\subsection{Estimates on the added and omitted levels}\label{c4:switching}

The error in \eqref{c4:reserve} contains the factor $\|H\|_2^2/(1-\sigma)$. To
compare it with the local integrals in \eqref{goalexpand}, we estimate
$\|H\|_2^2$ by weighted first moments of $M_-$ and $M_+$ about $z=0$, where
$B_*$ changes its definition.
Put $H_\pm=\gamma^{-1/2}(K_q*(e^{qz/2}\one_{M_\pm}))$.
Since the kernel is nonnegative,
\[
 \|H\|_2^2=\|H_+-H_-\|_2^2\le\|H_+\|_2^2+\|H_-\|_2^2.
\]
To bound all translates of $K_q$ in $L^2(e^{-|z|}\dd z)$, set
\[
 L_q=\int_\R e^{-|z|}K_q(z)^2\dd z
 =2\left(\frac{a^2}{3+q}+\frac{2ab}{k+3+q}+\frac{b^2}{2k+3+q}\right).
\]
For fixed positive heights the nonempty superlevel sets of $e^{-|z|}$ and
$K_q(z-u)^2$ are intervals centered at $0$ and $u$. Their intersection is
longest for $u=0$. The layer-cake formula therefore gives $\int_\R
e^{-|z|}K_q(z-u)^2\dd z\le L_q$.
Minkowski's integral inequality yields
\begin{align*}
 \|H_\pm\|_2
 &\le\int_{M_\pm} e^{qu/2}
 \left(\int_\R e^{-|z|}K_q(z-u)^2\dd z\right)^{1/2}\dd u
 \le L_q^{1/2}\int_{M_\pm} e^{qu/2}\dd u .
\end{align*}
On squaring the last integral we may, by symmetry, integrate over one triangle
and double the result. On $z<u<0$ we have $e^{qu/2}\le1$, and on $0<u<z$ we
have $e^{qu/2}\le e^{qz/2}$. Hence
\begin{align*}
 \left(\int_{M_-} e^{qz/2}\dd z\right)^2
 &=2\int_{M_-} e^{qz/2}\int_{M_-\cap(z,0)} e^{qu/2}\dd u\dd z
 \le 2\int_{M_-}|z|e^{qz/2}\dd z,\\
 \left(\int_{M_+} e^{qz/2}\dd z\right)^2
 &=2\int_{M_+} e^{qz/2}\int_{M_+\cap(0,z)}e^{qu/2}\dd u\dd z
 \le 2\int_{M_+}ze^{qz}\dd z.
\end{align*}
We write $C_q$ for the common coefficient and $A_-,A_+$ for the two moments.
Thus
\[
 C_q=\frac{\kappa^2\alpha L_q}{1-\kappa\rho^2},\qquad
 A_-=\int_{M_-}|z|e^{qz/2}\dd z,\qquad A_+=\int_{M_+}ze^{qz}\dd z .
\]
Since $\|H_-\|_2^2+\|H_+\|_2^2\le2L_q(A_-+A_+)$, the coefficient of $A_-+A_+$
in the error bound is
\[
 \frac{\delta\kappa^2\alpha}{2(1-\sigma)(1-\kappa\rho^2)}\,2L_q
 =\frac{\delta C_q}{1-\sigma}.
\]
Using \eqref{c4:reserve} and $\|Z\|_2^2=\int\gamma|D_z|^2\dd\mu$, we obtain
\begin{equation}\label{price}
 \mathcal Q(D)\ge\frac{\sigma(1-\rho)}2\int\gamma|D_z|^2\dd\mu
 -\frac{\delta C_q}{1-\sigma}(A_-+A_+).
\end{equation}

We need two bounds on $C_q$. The first allows us to retain a positive part of
the quadratic term in \eqref{price} by choosing $\sigma>0$ with
$C_0/[k(1-\sigma)]<3/14$. The constant $3/14$ comes from Lemma~\ref{c4:scalar}
via \eqref{low}. The second will absorb a factor of three in the estimate on
$M_-$ for $q\ge7k$. For every $k\ge2$ we have
\begin{equation}\label{prices}
 \frac{C_0}k\le\frac{184}{875}<\frac3{14},\qquad
 \frac{C_q}{C_0}\le\frac{2k+3}{2k+3+q}\le\frac1{1+2q/(7k)} .
\end{equation}
We prove the second bound in \eqref{prices} first. The slowest relative decay
in $L_q$ occurs for the largest denominator. Indeed, for $j\in\{3,k+3,2k+3\}$,
\[
 \frac{1}{j+q}=\frac1j\,\frac{j}{j+q}\le
 \frac1j\,\frac{2k+3}{2k+3+q}.
\]
Applying this inequality term by term to $L_q$ gives the second bound, since
$C_q/C_0=L_q/L_0$ and $2k+3\le7k/2$.

For the first bound we substitute $a=(k-1)(k+1)/k^2$ and $b=(k+1)/k^2$ to
obtain
\[
 L_0=\frac{2(k+1)^2}{k^4}\left[\frac{(k-1)^2}3+
 \frac{2(k-1)}{k+3}+\frac1{2k+3}\right],\qquad
 \frac{C_0}k=\frac{kL_0}{(2k+1)(k+1-k\rho^2)} .
\]
For $k=2$ and $k=3$, Lemma~\ref{c4:schurlem} gives $\rho=3/4$ and $\rho=4/5$,
respectively. We obtain
\begin{align*}
 k=2:\quad L_0
 &=\frac98\left(\frac13+\frac25+\frac17\right)=\frac{69}{70},&
 \frac{C_0}k&=\frac{2(69/70)}{5(3-2\cdot9/16)}=\frac{184}{875},\\
 k=3:\quad L_0
 &=\frac{32}{81}\left(\frac43+\frac46+\frac19\right)=\frac{608}{729},&
 \frac{C_0}k&=\frac{3(608/729)}{7(4-3\cdot16/25)}=\frac{3800}{22113}.
\end{align*}
For $k\ge4$ we use $\rho=91/100$, so $k+1-k\rho^2=(1719k+10000)/10000$. Since
\begin{align*}
 &(k-1)^2(k+3)(2k+3)+6(k-1)(2k+3)+3(k+3)\\
 &\qquad\qquad\qquad=2k^4+5k^3+5k^2=k^2(2k^2+5k+5),
\end{align*}
we obtain
\[
 \frac{C_0}k=
 \frac{20000(k+1)^2(2k^2+5k+5)}
 {3k(k+3)(2k+1)(2k+3)(1719k+10000)} .
\]
For $k\ge4$ we clear the positive denominators in $C_0/k<184/875$. The
resulting difference is a polynomial in $v=k-4\ge0$ with positive
coefficients. Indeed,
\begin{align*}
 184\cdot 3k(k+3)(2k+1)(2k&+3)(1719k+10000)-875\cdot 20000(k+1)^2(2k^2+5k+5)\\
 &=3795552v^5+81968800v^4+682732456v^3\\
 &\quad+2613017944v^2+4045871904v+885210144>0 .
\end{align*}
This proves \eqref{prices}, with equality in the first bound
only for $k=2$.

In dimension five we have $k=2$, $\rho=3/4$ and $L_0=\int_\R
e^{-|z|}c(|z|)^2\dd z=69/70$. Using only $I-T\mathcal L\ge(1-\rho)I$ and
$\delta^2\le\delta$ would give the factor $1-\rho$ in the denominator. The
estimate \eqref{Qprice} in the $Q_0$ direction gives $1-\kappa\rho^2$ instead.
Comparing the resulting coefficient with $C_0/k$, we find
\[
 \frac{\kappa^2\alpha L_0}{k(1-\rho)}=\frac{92}{175}>\frac3{14},
 \qquad
 \frac{\kappa^2\alpha L_0}{k(1-\kappa\rho^2)}
 =\frac{184}{875}=\frac3{14}-\frac1{250}.
\]
In dimensions five and seven the gaps satisfy
\[
 \frac3{14}-\frac{184}{875}=\frac1{250}
 <\frac{1877}{44226}=\frac3{14}-\frac{3800}{22113}.
\]
For $0<\sigma<1$ the inequality $C_0/[k(1-\sigma)]<3/14$ is equivalent to
$\sigma<1-14C_0/(3k)$. We take $\sigma$ to be half this upper bound and set
\[
 \sigma=\frac12\left(1-\frac{14C_0}{3k}\right),\qquad
 C'_q=\frac{C_q}{1-\sigma}.
\]
Since $\sigma$ depends only on $k$, rescaling by $1/(1-\sigma)$ preserves the
ratio $C'_q/C'_0=C_q/C_0$. By \eqref{prices},
\[
 \frac12>\sigma\ge
 \frac12\left(1-\frac{14}{3}\frac{184}{875}\right)=\frac7{750}.
\]
Since $C_0/k=(3/14)(1-2\sigma)$ and $s/(1-s)$ is strictly increasing on $(0,1)$,
\begin{align*}
 \frac3{14}-\frac{C'_0}k
 &=\frac3{14}\left(1-\frac{1-2\sigma}{1-\sigma}\right)
 =\frac{3\sigma}{14(1-\sigma)}\ge\frac3{14}\frac{7/750}{1-7/750}
 =\frac3{14}\frac7{743}=\frac3{1486}.
\end{align*}
The last lower bound is attained exactly when $k=2$, that is, in dimension five.

\smallskip
\noindent\textit{The negative levels for large $q$.}
On $M_-$ the moment $A_-$ carries the weight $e^{qz/2}$, whereas $L_-$ is
integrated against $e^{qz}\dd z$. To avoid the factor $e^{-qz/2}$ in the
comparison, we estimate the square of $\int_{M_-}e^{qz/2}\dd z$ a second time.
We shall use the estimate only for $q\ge7k$. For every $q>0$ and every
measurable $E\subset(-\infty,0)$ we have
\begin{equation}\label{price2}
 \left(\int_Ee^{qz/2}\dd z\right)^2\le6\int_E |z|e^{qz}\dd z .
\end{equation}
Let $F\subset(0,1)$ be the image of $E$ under $v=e^{qz/2}$ and let $\ell=|F|$.
This substitution gives
\[
 \int_E e^{qz/2}\dd z=\frac{2\ell}q,\qquad
 \int_E |z|e^{qz}\dd z=\frac4{q^2}\int_F(-v\log v)\dd v.
\]
Since $-\log v\ge1-v$, it suffices to show that $\int_F v(1-v)\dd
v\ge\ell^2/6$. Put $F_0=(0,\ell/2)\cup(1-\ell/2,1)$. The sets $F\setminus F_0$
and $F_0\setminus F$ have equal measure, and $v(1-v)$ is at least
$\frac{\ell}{2}(1-\frac{\ell}{2})$ on the former and at most this value on the
latter. Hence
\[
 \int_F(-v\log v)\dd v
 \ge 2\int_0^{\ell/2}v(1-v)\dd v
 =\frac{\ell^2}4-\frac{\ell^3}{12}\ge\frac{\ell^2}6 .
\]
Taking $E=M_-$ in \eqref{price2} replaces $2A_-$ in the earlier estimate by
$6\int_{M_-}|z|\dd\mu$. Keeping the bound for $H_+$ and using
\eqref{c4:reserve}, we obtain the following variant of \eqref{price}.
\begin{align*}
 \|H_-\|_2^2&\le L_q\left(\int_{M_-}e^{qz/2}\dd z\right)^2
 \le 6L_q\int_{M_-}|z|e^{qz}\dd z,\\
 \mathcal Q(D)&\ge\frac{\sigma(1-\rho)}2\int\gamma |D_z|^2\dd\mu
 -\delta C'_q\left(3\int_{M_-}|z|\dd\mu+A_+\right).
\end{align*}
The decay of $C_q$ absorbs the factor of three. For $q\ge7k$ we have
$1+2q/(7k)\ge3$, and \eqref{prices} gives $3C'_q\le3C'_0/(1+2q/(7k))\le C'_0$.
\par\smallskip
\noindent\textit{The contributions on $M_+$ and $M_-$.}
To bound $\mathcal Q(D)$ in \eqref{goalexpand}, use \eqref{price} for $q<7k$
and its variant with $3\int_{M_-}|z|\dd\mu$ in place of $A_-$ for $q\ge7k$.
Since $A_-=\int_{M_-}|z|e^{-qz/2}\dd\mu$ and $A_+=\int_{M_+}z\dd\mu$, it
suffices to prove the two pointwise bounds
\begin{align}
 L_+&\ge C'_q z &&(z\in M_+),\notag\\
 L_-&\ge\delta C'_q|z|
 \begin{cases}e^{-qz/2},&q<7k,\\3,&q\ge7k\end{cases}
 &&(z\in M_-).
 \label{twoLocal}
\end{align}

On $M_+$ it suffices to prove $L_+/[t(x-1)]\ge C'_q/k$, since $t(x-1)\ge kz$.
In \eqref{WC} the coefficient of $t-1$ in the upper bound for $\kappa(d-C)$ is
$h_+=1-\kappa kd$. We have $0\le h_+\le1$ since $0<d\le2/n$. Substituting
$D=I-B$ in \eqref{c4:plus} gives
\[
 L_+=\frac t2(x^2-1)-\kappa(d-C)\alpha+
 B:\big[(t-W)P+\kappa(d-C)Q_0\big].
\]
By $P:Q_0=0$ and \eqref{WC},
\begin{align*}
 |(t-W)P+\kappa(d-C)Q_0|^2
 &=\beta(t-W)^2+\alpha\kappa^2(d-C)^2\le(t-1)^2(\beta+\alpha h_+^2)\le(t-1)^2 .
\end{align*}
Since $|B|=x$, the Cauchy--Schwarz inequality gives
\begin{align*}
 L_+&\ge\frac t2(x^2-1)-(t-1)\big[h_+\alpha+x\sqrt{\beta+h_+^2\alpha}\big]\ge\frac t2(x^2-1)-(t-1)(h_+\alpha+x).
\end{align*}
Since $x-1=t^k-1\ge k(t-1)$ and $t>1$,
\[
 \frac{L_+}{t(x-1)}
 \ge\frac{x+1}2-\frac{h_+\alpha+x}{k}
 =1-\frac{h_+\alpha+1}k+\left(\frac12-\frac1k\right)(x-1)
 \ge1-\frac{h_+\alpha+1}k .
\]
For $k\ge3$ the last expression is at least $1-2/k\ge1/3>3/14>C'_q/k$. It
remains to consider $k=2$. If $q\le2$, then $d(q)\ge d(2)$, so
\[
 h_+\le1-\frac43\left(\frac3{20}+\frac3{28}\right)=\frac{23}{35}<\frac23,\qquad
 1-\frac{h_+\alpha+1}k\ge\frac3{10}.
\]
Since $3/10>3/14>C'_0/k\ge C'_q/k$, this suffices.
For $k=2$ and $q>2$, \eqref{prices} gives
\[
 \frac{C'_q}k\le\frac{C'_0}k\frac7{7+q}
 <\frac3{14}\frac79=\frac16<\frac15
 =1-\frac{1+3/5}2\le 1-\frac{h_+\alpha+1}k .
\]
Since $t(x-1)\ge e^{kz}-1\ge kz$, we obtain $L_+\ge (C'_q/k)t(x-1)\ge C'_q z$.
This proves the first bound in \eqref{twoLocal}.

On $M_-$ we have $x_0=\sqrt{\alpha+\beta\theta^2}\le x<1$. Hence $\delta>0$.
We normalize the deviation $1-x$ in \eqref{minus} by dividing by $\delta$ and
obtain
\[
 h=\frac{1-x}\delta\le\frac{1-x_0}\delta
 =\frac{1-x_0^2}{(1+x_0)(1-\theta)}
 =\frac{\beta(1+\theta)}{1+x_0}=:h_0\le\beta .
\]
The last step uses $x_0\ge\theta$. By \eqref{minus} and $k|z|=-\log x$,
\[
 \frac{L_-e^{qz/2}}{\delta k|z|}
 =x^{q/(2k)}\frac{1-x}{-\log x}
 \left[\frac t\kappa(2\beta-h)-d\beta-\frac h{2t}\right].
\]
As $2\beta-h>0$, $t=x^{1/k}\ge\sqrt x$ and $d\le2/n$, the bracket is at least
\[
 F(x,h)=\frac{\sqrt x}\kappa(2\beta-h)-\frac{2\beta}n-\frac h{2\sqrt x}.
\]
Although $h=(1-x)/\delta$, it is convenient to estimate $F$ on the whole
rectangle $x_0\le x<1$, $0\le h\le h_0$. There we have
\[
 \partial_x F=\frac{2\beta-h}{2\kappa\sqrt x}+\frac h{4x^{3/2}}>0,\qquad
 \partial_h F=-\frac{\sqrt x}\kappa-\frac1{2\sqrt x}<0 .
\]
Thus $F$ attains its minimum on this rectangle at $(x_0,h_0)$. Applying
Lemma~\ref{c4:scalar} there, we obtain
\[
 F(x,h)\ge F(x_0,h_0)\ge \frac{3}{14x_0}>0.
\]
Put $u=-\tfrac12\log x>0$. Since $\sinh u\ge u$,
\[
 \frac{1-x}{-\log x}=\frac{1-e^{-2u}}{2u}
 = e^{-u}\frac{\sinh u}{u}\ge e^{-u}=\sqrt{x}.
\]
Since $x\ge x_0$, we have $xF(x,h)\ge x_0F(x_0,h_0)\ge3/14$. Combining the
last two bounds gives
\begin{equation}\label{low}
 \frac{L_-e^{qz/2}}{\delta k|z|}
 \ge x^{q/(2k)-1/2}\,x F(x,h)
 \ge\frac3{14}x^{q/(2k)-1/2}.
\end{equation}

If $q\le k$, then $x^{q/(2k)-1/2}\ge1$ and $C'_q/k<3/14$, so \eqref{low} gives
the required bound.

For $k<q<7k$ put $v=q/k$. The exponent of $x$ in \eqref{low} is now positive,
but the decay of $C_q$ in \eqref{prices} compensates for this loss. Indeed,
$x\ge1/\sqrt2$ and
\[
 x^{(v-1)/2}\ge 2^{-(v-1)/4}\ge(1+2v/7)^{-1}\ge C'_q/C'_0 .
\]
For the middle inequality let $\psi(v)=\log(1+2v/7)-(v-1)\log 2/4$. Then
\[
 \psi''(v)=-\frac4{(7+2v)^2}<0,\qquad
 \psi(1)=\log(9/7)>0,\qquad \psi(7)=\log(3/(2\sqrt2))>0 .
\]
Hence $\psi(v)\ge\min\{\psi(1),\psi(7)\}>0$. In \eqref{low} we thus have $(3/14)x^{(v-1)/2}\ge(3/14)C'_q/C'_0>C'_q/k$.

For $q\ge7k$ the bound on $M_-$ in \eqref{twoLocal} requires $L_-/(\delta
k|z|)\ge3C'_q/k$. Dividing \eqref{low} by $e^{qz/2}=x^{q/(2k)}$ gives
\[
 \frac{L_-}{\delta k|z|}\ge\frac3{14}x^{-1/2}
 \ge\frac3{14}>\frac{C'_0}k\ge\frac{3C'_q}k .
\]
This proves \eqref{twoLocal} subject to the following scalar estimate.
\begin{lemma}\label{c4:scalar}
Let $k\ge2$, $0\le\theta\le1$, $x_0=\sqrt{\alpha+\beta\theta^2}$ and
$h_0=\beta(1+\theta)/(1+x_0)$. Then
\begin{equation}\label{scalarcheck}
 x_0\left[\frac{\sqrt{x_0}}\kappa(2\beta-h_0)-\frac{2\beta}n
              -\frac{h_0}{2\sqrt{x_0}}\right]\ge\frac3{14}.
\end{equation}
\end{lemma}

\begin{proof}
To work on a rectangle independent of $k$, put $u=1/k$ and $w=\sqrt{x_0}$.
Since $x_0^2\ge1/2>(5/6)^4$, we have
\[
 0<u\le\frac12,\qquad\frac56\le w\le1,\qquad
 \theta^2=(2+u)w^4-1-u .
\]
Now $\kappa^{-1}=1+u$, $\beta=1/(2+u)$ and $1/n=u/(2+u)$. Subtracting the right
side of \eqref{scalarcheck} from its left side gives
\[
 \frac{2(1+u)w^3}{2+u}-\frac{2uw^2}{(2+u)^2}
 -\frac{(1+\theta)w[2(1+u)w^2+1]}{2(2+u)(1+w^2)}
 -\frac3{14}.
\]
Multiplying by $2(1+w^2)(2+u)^2$ gives $A-B\theta$, where
\begin{align*}
 B&=(2+u)w[2(1+u)w^2+1],\\
 A&=2(1+w^2)\left[2(1+u)(2+u)w^3-2uw^2-\frac3{14}(2+u)^2\right]-B .
\end{align*}
Put $P=A^2-B^2[(2+u)w^4-1-u]$. For the original parameters
$P=(A-B\theta)(A+B\theta)$ and $B\theta\ge0$. Thus $A\ge0$ and $P\ge0$ imply
$A\ge B\theta$. We verify these two polynomial inequalities on the larger
rectangle $[0,1/2]\times[5/6,1]$.

We map the open positive quadrant onto the interior of this rectangle and
clear the denominators. It will suffice to check that the resulting
coefficients are nonnegative. For $G=\sum_{i,j}f_{ij}u^iw^j$ of degrees
$a=\deg_u G$ and $b=\deg_w G$, define
\[
 \widehat G(s,t)=(1+s)^a(1+t)^b
 G\left(\frac{s}{2(1+s)},\frac{5/6+t}{1+t}\right),\qquad s,t\ge0 .
\]
Expansion of the individual monomials gives
\begin{align*}
 \widehat G(s,t)&=\sum_{i,j}\frac{f_{ij}}{2^i}
 s^i(1+s)^{a-i}(5/6+t)^j(1+t)^{b-j},\\
 [s^p t^\ell]\widehat G
 &=\sum_{i,j}\frac{f_{ij}}{2^i}\binom{a-i}{p-i}
 \sum_{v=0}^j\binom jv(5/6)^{j-v}\binom{b-j}{\ell-v}.
\end{align*}
Binomial coefficients outside the usual range are zero.

For $A$ and $P$ we clear the denominators in the substitution explicitly. Put
$U=s$, $V=2(1+s)$, $W=5+6t$ and $Z=6(1+t)$. With $u=U/V$ and $w=W/Z$ we obtain
\begin{align*}
 &V^2 Z^3 B = (2V+U)W\big[2(V+U)W^2+VZ^2\big],\\
 V^2 Z^5 A &=2(Z^2+W^2)\Big[2(V+U)(2V+U)W^3-2UVW^2Z-\tfrac3{14}(2V+U)^2Z^3\Big]-(V^2Z^3B)Z^2,\\
 &V^5 Z^{10}P = V(V^2Z^5 A)^2-(V^2Z^3B)^2\big[(2V+U)W^4-(V+U)Z^4\big].
\end{align*}
Dividing $V^2Z^5 A$ by $2^2\cdot 6^5$ and $V^5Z^{10}P$ by $2^5\cdot 6^{10}$ gives $\widehat A$ and $\widehat P$, respectively. Expanding for $0\le p\le a$ and $0\le\ell\le b$ gives
\[
 \begin{array}{c|cc|c|c}
 G & a & b & (a+1)(b+1) & \min_{p,\ell}[s^pt^\ell]\widehat G\\ \hline
 A&2&5&18&6521/6804\\
 P&5&10&66&137142457/92588832
 \end{array}
\]
The minima in the table are the constant coefficients $A(0,5/6)$ and
$P(0,5/6)$, respectively. To check the signs entry by entry, set
$m(G)_{p\ell}=\lfloor2[s^pt^\ell]\widehat G\rfloor$. With rows indexed by $p$
and columns by $\ell$, both starting at zero, we obtain
{\footnotesize\setlength{\arraycolsep}{3pt}\setcounter{MaxMatrixCols}{11}
\begin{align*}
 m(A)&=\begin{pmatrix}
1 & 17 & 52 & 74 & 50 & 13\\
3 & 37 & 119 & 174 & 119 & 31\\
2 & 26 & 82 & 117 & 80 & 21
\end{pmatrix},\\[3pt]
 m(P)&=\begin{pmatrix}
2 & 20 & 59 & 94 & 117 & 191 & 320 & 363 & 247 & 91 & 14\\
23 & 176 & 533 & 846 & 776 & 603 & 824 & 1109 & 878 & 362 & 61\\
77 & 612 & 2060 & 3836 & 4374 & 3453 & 2576 & 2232 & 1589 & 655 & 113\\
121 & 1024 & 3756 & 7900 & 10645 & 9951 & 7147 & 4395 & 2255 & 780 & 124\\
93 & 826 & 3233 & 7396 & 11046 & 11473 & 8696 & 4979 & 2130 & 609 & 84\\
28 & 259 & 1065 & 2585 & 4126 & 4575 & 3629 & 2075 & 834 & 214 & 26
\end{pmatrix}.
\end{align*}
}
The positive entries of $m(A)$ and $m(P)$ imply that all coefficients of
$\widehat A$ and $\widehat P$ are positive. Hence both polynomials are
positive for $s,t\ge0$. Since the image of the substitution is dense in the
closed rectangle, continuity gives $A,P\ge0$ there and hence $A\ge B\theta$
for the original parameters.
\end{proof}

\Needspace{7\baselineskip}
\subsection{Completion of the comparison and the equality
case}\label{c4:completion}

\begin{proof}[Proof of Proposition~\ref{prop:odd}]
Integrating \eqref{twoLocal} gives
\begin{align*}
 \delta\int_{M_+}L_+\dd\mu&\ge\delta C'_q A_+,\\
 \int_{M_-}L_-\dd\mu&\ge
 \begin{cases}
 \delta C'_q\displaystyle\int_{M_-}|z|e^{qz/2}\dd z=\delta C'_q A_-,&q<7k,\\[3pt]
 3\delta C'_q\displaystyle\int_{M_-}|z|\dd\mu,&q\ge7k .
 \end{cases}
\end{align*}
For every $q$ the first integral offsets $-\delta C'_q A_+$ in the bound for
$\mathcal Q(D)$. The second offsets $-\delta C'_q A_-$ for $q<7k$ and
$-3\delta C'_q\int_{M_-}|z|\dd\mu$ for $q\ge7k$. Thus \eqref{goalexpand}
retains the quadratic term in \eqref{price} and its large-$q$ variant. Adding
the interpolation term in \eqref{laminate} and using \eqref{reference}, we
obtain
\begin{align}
 \mathcal J_q(A,B)-\frac{2k(k+1)}{nq(q+k+1)}
 \left(\theta-\frac q{n+q}\right)
 &\ge\frac{\sigma(1-\rho)}2\int\gamma\mathbb E|D_z|^2\dd\mu\notag\\
 &\quad+\int t\lambda_z(1-\lambda_z)(x_0^2-|X|^2)\dd\mu .
 \label{variance}
\end{align}
Here $A$, $X=X(A)$ and $B$ refer to the original matrix, its minors and the
original family. The deviations $D_z$ are computed in the singular frames of the
branches.

\emph{The remainder $D(A)$.}
If $D(A)=0$, \eqref{variance} proves \eqref{target}. Suppose $D(A)>0$.

Each branch has $D(A_\omega)=0$, but the two rotations from the last split
differ. We use their separation to bound the conditional variance from below
in terms of $D(A)$. Fix a level with $x<x_0$
and $B_z\ne X(A)$. Here $\lambda_z=0$, so $B_z^\omega=B_z$ on
every branch. The reference matrix $xI$ in the singular frames
of $A_\omega=U_\omega A_\theta V_\omega^{\mathsf T}$ becomes
$x\bigwedge^k(U_\omega V_\omega^{\mathsf T})$ in the original
coordinates. Let $\mathcal F$ be the $\sigma$-algebra generated by all choices
before the last split. Conditional on $\mathcal F$, denote the two possible values of
$x\bigwedge^k(U_\omega V_\omega^{\mathsf T})$ by $F_+$ and $F_-$. Each occurs
with probability $1/2$. Then
\[
 \frac{|F_+-B_z|^2+|F_--B_z|^2}{2}
 =\left|\frac{F_++F_-}{2}-B_z\right|^2
   +\frac14|F_+-F_-|^2 .
\]
The left side is the conditional mean of $|D_z|^2$. The last term
bounds it from below independently of the common choice of $B_z$.

The last split pairs the product of the first $n-1$ singular values with
$s_n$. To estimate the separation of the rotations, put
\[
 a_*=\prod_{i<n}s_i,\qquad b_*=s_n,\qquad
 v=\sqrt{(1-a_*^2)(1-b_*^2)}.
\]
In common oriented frames the two branches differ only in the following blocks,
\[
 C_\pm=\begin{pmatrix}a_*&\pm v\\0&b_*\end{pmatrix},\qquad a_*b_*=\theta .
\]
The identity $(a_*+b_*)^2+v^2=(1+a_*b_*)^2$ shows that the following matrices are rotations.
\[
 O_\pm=\frac1{1+a_*b_*}
 \begin{pmatrix}a_*+b_*&\pm v\\\mp v&a_*+b_*\end{pmatrix}.
\]
They give the orientation-preserving polar factors of $C_\pm$. Indeed,
\[
 O_\pm^{\mathsf T}C_\pm=\frac1{1+a_*b_*}
 \begin{pmatrix}
 a_*(a_*+b_*)&\pm a_*v\\
 \pm a_*v&v^2+b_*(a_*+b_*)
 \end{pmatrix}
\]
has nonnegative diagonal entries and determinant $a_*b_*\ge0$, so it is positive
semidefinite even for $\theta=0$.
Extending the rotations by the identity and returning to the original frames gives
$O_\omega=U_\omega V_\omega^{\mathsf T}$. When $\theta=0$, the polar factor is
determined on a subspace of dimension $n-1$ and its orientation determines the
remaining direction.
In the common frames above, the angles of $O_\pm$ are $\mp\varphi$. Since $a_*\le s_{n-1}$ and $b_*=s_n$,
\[
 \sin^2\varphi=\frac{v^2}{(1+a_*b_*)^2}
 \ge\frac{(1-s_{n-1})(1-s_n)}4=\frac{D(A)}4 .
\]
The two exterior powers agree on every basis vector whose index set contains
either both rotation indices or neither of them.
For each of the remaining $2\binom{n-2}{k-1}$ basis vectors the squared distance
between the images is $4\sin^2\varphi$.
By the two-point identity, the conditional variance is one quarter of the
squared distance between the two exterior powers. Averaging over the $\binom
nk$ basis vectors gives
\[
 \operatorname{Var}\!\left(\bigwedge^k O_\omega\mid\mathcal F\right)
 =\frac{2\binom{n-2}{k-1}}{\binom nk}\sin^2\varphi
 \ge \frac{\binom{n-2}{k-1}}{2\binom nk}D(A).
\]
Here
\[
 \frac{\binom{n-2}{k-1}}{2\binom nk}
 =\frac{k(n-k)}{2n(n-1)}=\frac{k+1}{4n}.
\]
If $x<x_0$ and $B_z\ne X$, the same $B_z$ occurs on every branch in the original frames. The conditional variance identity gives
\begin{align}
 \mathbb E|D_z|^2
 &=\mathbb E\left|x\bigwedge^k O_\omega-B_z\right|^2\notag\\
 &= x^2\mathbb E\operatorname{Var}\!\left(\bigwedge^k O_\omega\mid\mathcal F\right)
 +\mathbb E\left|x\mathbb E\left(\bigwedge^k O_\omega\mid\mathcal F\right)-B_z\right|^2\ge \frac{k+1}{4n}x^2D(A).
 \label{c4:direction}
\end{align}

We now choose an interval in $0<x<x_0$ on which the sum of the two integrands
in \eqref{variance} is bounded below by a fixed multiple of $D(A)$. Where
$B_z\ne X$ we use \eqref{c4:direction}. Where $B_z=X$ we need a lower bound
for the interpolation term. We distinguish two cases according to $|X|$.
If $|X|\ge1/8$, take $1/32\le x\le1/16$. Then $|B_z|\le x<|X|$ and
$x<x_0$, so \eqref{c4:direction} holds on the whole interval.

If $|X|<1/8$, take $1/4\le x\le1/3$. Again $x<x_0$, and we may
use \eqref{c4:direction} wherever $B_z\ne X$. Where $B_z=X$ we have
\[
 \frac1{25}<\frac3{64}\le\frac{x^2-|X|^2}{x_0^2-|X|^2}
 =\lambda_z^2\le\frac{1/9}{1/2-1/64}<\frac14 .
\]
Since $1/5<\lambda_z<1/2$ and $t=x^{1/k}\ge4^{-1/k}$,
\[
 t\lambda_z(1-\lambda_z)(x_0^2-|X|^2)
 \ge 4^{-1/k}\frac1{10}\frac{31}{64}\ge \frac{31}{1280}.
\]
On the chosen interval, wherever $B_z\ne X$, the bounds $\gamma\ge1$ and $x\ge1/32$ give
\[
 \frac{\sigma(1-\rho)}2\gamma\mathbb E|D_z|^2
 \ge\frac{\sigma(1-\rho)}2\,\frac{k+1}{4n}\,\frac{D(A)}{32^2}
 =\frac{\sigma(1-\rho)(k+1)}{8192n}D(A).
\]
Where $B_z=X$, the interpolation term gives the same lower bound, since
$D(A)\le1$ and $\sigma(1-\rho)(k+1)D(A)/(8192n)\le1/8192<31/1280$. For either
interval $[l,r]$,
\[
 \mu\{z:l\le e^{kz}\le r\}
 =\int_{(\log l)/k}^{(\log r)/k}e^{qz}\dd z
 =\frac{r^{q/k}-l^{q/k}}q .
\]
Thus \eqref{variance} proves \eqref{target} with
\[
 c_{n,q}=\frac{\sigma(1-\rho)(k+1)}{8192nq}
 \min\left\{16^{-q/k}-32^{-q/k},\,3^{-q/k}-4^{-q/k}\right\}.
\]
This continuous function of $q>0$ has a positive minimum on every compact subinterval.
\end{proof}

Together with \eqref{c3:scale}, Proposition~\ref{prop:odd} completes
the proof of Proposition~\ref{prop:comparison}.

In Section~\ref{sec:extremal} we shall need the equality case for a radial matrix
when the residuals need not vanish above a finite level. The following tail
condition replaces the last condition in \eqref{admissible}.
\begin{lemma}\label{c4:radial-equality}
Let $n=2k+1\ge5$ and let $A=U A_\theta V^{\mathsf T}$ with $U,V\in SO(n)$,
$0\le\theta\le1$ and $q>0$.
Let $z\mapsto B_z$ be a measurable family of matrices satisfying the first two
conditions of \eqref{admissible} almost everywhere. Assume that
\begin{equation}\label{c4:tail}
 \int_0^\infty e^{(n+q)z}\one_{\{B_z\ne X(A)\}}\dd z<\infty .
\end{equation}
Then $\mathcal J_q(A,B)$ converges absolutely and \eqref{target} holds with
$D(A)=0$. Equality in \eqref{target} holds if and only if, for almost every
$z$,
\begin{equation}\label{c4:unique}
 B_z=\begin{cases}
 e^{kz}\bigwedge^k(UV^{\mathsf T}),& z<0,\\
 X(A),& z>0 .
 \end{cases}
\end{equation}
\end{lemma}

\begin{proof}
By covariance we may take $A=A_\theta$. Redefining $B_z$ to equal $B_*$
on the null set where either of the first two conditions in \eqref{admissible}
fails preserves the integral in \eqref{c4:tail}. Since $|X|=x_0$, we have
$B_z\ne X$ whenever $x<x_0$. Thus $S=\{z:B_z\ne X\}$.
For $z\le0$ we have $|R_z|\le2$. For $z>0$ we have $|R_z|\le2e^{kz}\one_S$, whence
\[
 |R_z|^2+|R_z:Y|+e^z|R_z:B_z|\le8 e^{nz}\one_S\qquad(z>0).
\]
Thus all single integrals in \eqref{func} converge absolutely and $R\in L^2(\mu)$.
Since $K_q\in L^1(\R)$ and $\|T\|\le1$,
\[
 \int |R_z|(\mathcal K|R|)(z)\dd\mu(z)
 \le \|K_q\|_{L^1(\R)}\|R\|_{L^2(\mu)}^2.
\]
This also gives absolute convergence of the double integral.

For $L>0$ let $B_z^L=B_z$ for $z\le L$ and $B_z^L=X$ for $z>L$. Since
$|X|\le1$, this family satisfies \eqref{admissible}. For $z>L>0$ we have
$B_z^L=B_*=X$, so \eqref{c4:decomp} gives $R_z^L=R_z\one_{\{z\le L\}}$ and
$D_z^L=D_z\one_{\{z\le L\}}$.
Since $A=A_\theta$, the splitting has only one branch and $x_0^2=|X|^2$. Thus
\eqref{variance} for $B^L$ has only one remainder, namely
$\frac{\sigma(1-\rho)}2\int\gamma|D_z^L|^2\dd\mu$.
We now let $L\to\infty$.
The preceding integrable bounds for the single and double integrals give $\mathcal
J_q(A_\theta,B^L)\to\mathcal J_q(A_\theta,B)$ by dominated convergence. Since
$\gamma|D_z^L|^2\uparrow\gamma|D_z|^2$, monotone convergence in \eqref{variance}
gives
\[
 \mathcal J_q(A_\theta,B)-\mathcal J_q(A_\theta,B_*)
 \ge\frac{\sigma(1-\rho)}2\int_\R\gamma |D_z|^2\dd\mu .
\]
Equality with the reference value forces $D_z=0$ almost everywhere. On $M_-$ we
have $|D_z|=1-x>0$. On $M_+$ we have $|D_z|=|I-B_z|\ge x-1>0$.
Both $M_-$ and $M_+$ are therefore null, and \eqref{c4:decomp} gives $B=B_*$ almost
everywhere. Conversely, the reference family attains equality by
\eqref{reference}. Returning to the original frames gives \eqref{c4:unique}.
\end{proof}

\section{Decaying weights and a periodic estimate}\label{sec:periodic}

To localize $f$ we subtract a constant and multiply by a cutoff. This may change
the sign of the Jacobian. We therefore estimate the tail of $\|Du\|$ for an
arbitrary periodic map $u$, measuring the failure of the distortion inequality by
$(\theta_0\|Du\|^n-\det Du)_+$. Here $a_+=\max(a,0)$.

\begin{proposition}\label{c5:periodic}
Let $u\in W^{1,n}(\T^n;\R^n)$, $A=Du$, $M=\|A\|$ and $\theta=\theta(A)$. Given
$Q>0$ and $T>0$, put $\theta_0=Q/(n+Q)$ and $w_T=\min(M,T)$. Then
\begin{align}
 &T^Q\int_{\{M\ge T\}}M^n\dd x
 +\int_{\T^n} M^nw_T^Q\big[(\theta-\theta_0)_++D(A)\big]\dd x\le C_{n,Q}\int_{\T^n}M^nw_T^Q(\theta_0-\theta)_+\dd x .\label{master}
\end{align}
The constant is independent of $T$ and can be chosen uniformly for $Q$ in any
compact subinterval of $(0,\infty)$.
\end{proposition}
For $Q=n/(K-1)$ we recover $\theta_0=1/K$. In Section~\ref{c6:concentration}
we use the uniformity of the estimate to increase $Q$ slightly.

The first term on the left dominates
$T^{n+Q}|\{M\ge T\}|$. The second term increases as $T\to\infty$. On $\{M>0,\
\theta\ge\theta_0\}$ the second integral measures both the excess of $\theta$ over
$\theta_0$ and the failure of the largest $n-1$ singular values to coincide.

At $q=Q$ the homogeneous comparison \eqref{allpt} involves
$M^{n+Q}$, whose integrability we do not assume. We therefore work
at a fixed level $T$, for which $M^nw_T^Q\le T^QM^n$. In even
dimensions we can stop the scale integral at a finite level and
use the pointwise bound \eqref{pointpoly} at each scale.
In odd dimensions \eqref{allpt} requires $J\ge0$, which may fail after
localization. For odd $n\ge5$ the comparison also couples two scales.

For odd $n$ we first prove \eqref{signF} with a weight common to all spatial
points. We then fix a point. If the Jacobian is nonnegative and the local
exponent is bounded below by a positive constant, we apply \eqref{allpt} with a
random cutoff whose law depends on $M$ at that point. We use direct estimates
at the remaining points.

\subsection{Integration with respect to the truncation scale}\label{c5:weights}

\begin{proof}[Proof of Proposition~\ref{c5:periodic} in even dimensions]
Let $n=2k$ and $J=\det A$. Take the zero-background projections $W_t$ of
Section~\ref{sec:minors}. By \eqref{c2:minor-norms}, \eqref{contact} and \eqref{c3:poly},
\[
 |J-P_t(A,W_t)|\le M^n+2t^kM^k+t^n\le 2(M^n+t^n).
\]
Since $Q>0$ and $M\in L^n$, the right-hand side multiplied by $t^{Q-1}$ is
integrable on $\T^n\times(0,T/2)$. Fubini's theorem and \eqref{localpoly} give
\[
 \int_{\T^n}\int_0^{T/2}[J-P_t(A,W_t)]t^{Q-1}\dd t\dd x
 =\int_0^{T/2}t^{Q-1}\int_{\T^n}[J-P_t(A,W_t)]\dd x\dd t\le0 .
\]
Fix a point where \eqref{contact} holds for almost every $t>0$. By Fubini's
theorem this excludes only a null set. If $M=0$, then $J-P_t=|W_t|^2\ge0$. For
$M>0$ put $s=\min(1,T/(2M))$, so that $s\le1/2$ on $\{M\ge T\}$.
By definition $H_t=0$ for $t\ge M$. Substituting $r=t/M$ and using $n=2k$ gives
\begin{align*}
 \int_0^{T/2}H_t(A)t^{Q-1}\dd t
 &=M^{n+Q}\int_0^s[\theta-(1+\theta)r^k+r^{2k}]r^{Q-1}\dd r\\
 &=M^n(Ms)^Q\left[\frac{\theta}{Q}
       -\frac{(1+\theta)s^k}{Q+k}+\frac{s^{2k}}{Q+n}\right]\\
 &=M^n(Ms)^Q\left[\left(\frac1Q-\frac{s^k}{Q+k}\right)
       (\theta-\theta_0)+\frac{(1-s^k)^2}{Q+n}\right].
\end{align*}
The choice $\theta_0=Q/(Q+n)$ makes the part independent of $\theta-\theta_0$ a
perfect square. Indeed,
\[
 \frac{\theta_0}{Q}=\frac1{Q+n},\qquad
 \frac{1+\theta_0}{Q+k}=\frac{2Q+n}{(Q+n)(Q+k)}=\frac2{Q+n}.
\]
Since
\[
 \frac{k}{Q(Q+k)}\le\frac1Q-\frac{s^k}{Q+k}\le\frac1Q,\qquad
 \frac{w_T}2\le Ms=\min(M,T/2)\le w_T,
\]
we use the lower bounds when $\theta\ge\theta_0$ and the upper bounds when
$\theta<\theta_0$. Thus the term containing $\theta-\theta_0$ is bounded below
by
\[
 M^nw_T^Q\left[\frac{2^{-Q}k}{Q(Q+k)}(\theta-\theta_0)_+
                        -\frac1Q(\theta_0-\theta)_+\right].
\]
By \eqref{pointpoly}, $J-P_t-H_t\ge0$. On $\{M\ge T\}$ the square controls both
the tail and the term involving $D(A)$. Since $0\le D(A)\le1$, we have
\[
 M^n(Ms)^Q\frac{(1-s^k)^2}{Q+n}
 \ge\frac{2^{-Q}(1-2^{-k})^2}{2(Q+n)}\,M^nw_T^Q[1+D(A)].
\]
For $0<M<T$ we obtain the $D(A)$ term from the gap $J-P_t-H_t$ on $0<t<M/2$. In this case
$w_T=M$ and $M/2<T/2$. On this interval we apply \eqref{lowrem}
to $A/M$ and $M^{-k}W_t$ at scale $t/M$. Since
$P_t(A,W_t)=M^nP_{t/M}(A/M,M^{-k}W_t)$ and $H_t(A)=M^nH_{t/M}(A/M)$, we obtain
\begin{align*}
 &\int_0^{T/2}[J-P_t(A,W_t)-H_t(A)]t^{Q-1}\dd t\ge c_n M^{n-k}D(A)\int_0^{M/2}t^{Q+k-1}\dd t
 =\frac{c_n\,2^{-Q-k}}{Q+k}M^nw_T^QD(A).
\end{align*}
We take the minimum of the coefficients obtained from the term in
$(\theta-\theta_0)_+$, the square on $\{M\ge T\}$ and the gap on $\{0<M<T\}$.
Thus we set
\[
 c=\min\left\{\frac{2^{-Q}k}{Q(Q+k)},\
 \frac{2^{-Q}(1-2^{-k})^2}{2(Q+n)},\
 \frac{c_n\,2^{-Q-k}}{Q+k}\right\}>0 .
\]
Combining the two cases yields
\begin{align*}
 &\int_0^{T/2}[J-P_t(A,W_t)]t^{Q-1}\dd t\ge M^nw_T^Q\left\{
 c\big[\one_{\{M\ge T\}}+(\theta-\theta_0)_++D(A)\big]
 -\frac1Q(\theta_0-\theta)_+\right\}.
\end{align*}
The integral of the left-hand side over $\T^n$ is nonpositive. Since
$w_T=T$ on $\{M\ge T\}$, integration gives \eqref{master} with
$C_{n,Q}=1/(Qc)$. The formula for $c$ shows that this constant is bounded
as $Q$ ranges over any compact subinterval of $(0,\infty)$.
\end{proof}

\smallskip
\noindent\textit{Odd dimensions.}
For the rest of this section let $n=2k+1\ge3$. Both sides of
\eqref{master} are finite since $w_T\le T$ and $M\in L^n$.
We choose $F$ so that $\int_0^M F(t)\dd\log t\asymp\min(M,T)^Q=w_T^Q$. For
$M>0$ we also require the logarithmic slope $b$ of $F$ to vary slowly near
$M$. This allows us to compare $F(Me^z)/F(M)$ with $e^{b(M)z}$ near $z=0$.

We shall choose the small parameter $\delta>0$ controlling the variation of
$b(t)$ in terms of $n,Q$ alone. It is unrelated to $1-\theta$ in
Section~\ref{sec:odd}. Write $b_1$ for the coefficient of $e^{-(k+1)v}$ in
\eqref{c3:weights}.

Fix $\xi=1/4$. Multiplying $t^Q$ by a power of $1+(t/T)^\delta$ preserves its
behavior at zero. The exponent $-(Q+\xi)/\delta$ gives decay of order
$t^{-\xi}$ at infinity and makes the weight integrable with respect to $\dd\log
t$. For $0<\delta\le1/4$ put
\begin{equation}\label{wt}
 \begin{aligned}
 F(t)&=t^Q[1+(t/T)^\delta]^{-(Q+\xi)/\delta},\\
 b(t)&=\frac{\mathrm d\log F(t)}{\mathrm d\log t}=Q-\eta(t),\qquad
 \eta(t)=(Q+\xi)\frac{(t/T)^\delta}{1+(t/T)^\delta}.
 \end{aligned}
\end{equation}
Direct differentiation gives $-\xi<b(t)<Q$ and
\begin{equation}\label{c5:der}
 0\le \frac{\mathrm d\eta(t)}{\mathrm d\log t}
 =\frac{\delta\eta(t)}{1+(t/T)^\delta}
 \le \min\big\{\delta\eta(t),\,\delta(Q+\xi)/4\big\}.
\end{equation}
The last bound follows from $4y\le(1+y)^2$ with $y=(t/T)^\delta$. For $0<t\le T$,
\[
 2^{-(Q+\xi)/\delta}t^Q\le F(t)\le t^Q.
\]
For $t>T$ we have $F(t)\le t^Q(t/T)^{-Q-\xi}=T^Q(t/T)^{-\xi}$. Thus $F(0)=0$ by continuity, $F(M)\le w_T^Q$, and
\begin{equation}\label{wmass}
 \int_0^\infty F(t)\dd\log t\le (1/Q+1/\xi)T^Q,\qquad
 \int_0^M F(t)\dd\log t\asymp_{Q,\delta} w_T^Q .
\end{equation}
The integrals over $(0,T)$ and $(T,\infty)$ are bounded by $T^Q/Q$ and
$T^Q/\xi$, respectively. For the integral up to $M$, use $F(t)\le t^Q$ when
$M\le T$ and the full mass when $M>T$. Integrating only up to $w_T$ gives the
lower bound. Thus
\[
 \frac{2^{-(Q+\xi)/\delta}}{Q}w_T^Q
 \le\int_0^{w_T}F(t)\dd\log t
 \le\int_0^M F(t)\dd\log t
 \le\left(\frac1Q+\frac1\xi\right) w_T^Q .
\]

Let $W_t$ be the projected field of Section~\ref{sec:minors} with
zero background and let $R_t=X(A)-W_t$. For odd $n\ge5$ define $\mathcal I_F$ by
the substitutions $t^q\mapsto F(t)$, $m(q)\mapsto m(b(t)_+)$ and $d(q)\mapsto
d(b(t)_+)$ in \eqref{physical}.
The weight in both integrals is $F(t)$, evaluated at the smaller level in the
double integral. We take the positive part of the slope only in the
coefficients $m$ and $d$. Where $b(t)\le0$ we use their values at zero.
Indeed, \eqref{c3:weights} gives
\begin{align*}
 d(0)&=\frac{k^2-1}{k^2(k+1)}+\frac{k+1}{k^2(2k+1)}
 =\frac{(k-1)(2k+1)+k+1}{k^2(2k+1)}=\frac2n,\\
 m(0)&=1+(1-k^{-2})+k^{-2}-d(0)=2-\frac2n .
\end{align*}
In dimension three take
\[
 \mathcal I_F(A,W)=\int_0^\infty F(t)\big[\det A-P_t(A,W_t)\big]\dd\log t .
\]
These weights and coefficients depend only on the scales. In dimension three
we write $:_{\F}$ for the unnormalized Frobenius product in $P_t$. All
projection bounds use the normalized norm.

\begin{lemma}\label{c5:integrable}
The integrands in $\mathcal I_F$ are absolutely integrable with respect to
Lebesgue measure in space and logarithmic measure in each scale variable.
Moreover,
\begin{equation}\label{signF}
 \int_{\T^n}\mathcal I_F(A,W)\dd x\le0 .
\end{equation}
\end{lemma}
\begin{proof}
We use the sign of the spatial pairing to bound $t^n|\{R_t\ne0\}|$ uniformly in
$t$.
Set $I_t=\one_{\{R_t\ne0\}}$ and $U_t=(M^n+t^n)I_t$. On $\{I_t=1\}$ we have
$|W_t|=t^k$ by \eqref{contact}. Since $W_t:R_t$ vanishes elsewhere, \eqref{psign}
implies
\[
 t^{2k}\int I_t\dd x\le\int I_t W_t:X(A)\dd x
 \le t^k\left(\int M^n\dd x\right)^{k/n}
          \left(\int I_t\dd x\right)^{1-k/n}.
\]
If $\int I_t>0$, division by $t^k(\int I_t)^{1-k/n}$ gives $t^k(\int
I_t)^{k/n}\le(\int M^n)^{k/n}$. Raising both sides to the power $n/k$ gives the
first estimate below. The second follows from the definition of $U_t$.
\begin{equation}\label{c5:mass}
 t^n\int I_t\dd x\le\int M^n\dd x,\qquad
 \int U_t\dd x\le2\int M^n\dd x .
\end{equation}
Both inequalities also hold when $\int I_t=0$.

Suppose $n=2k+1\ge5$. Since $|R_t|\le I_t(M^k+t^k)$, $|Y(A)|\le M^{k+1}$ and $\|T_A\|\le M$,
\begin{align*}
 |R_t:Y(A)|&\le I_t(M^n+t^kM^{k+1}),\\
 t|R_t:W_t|&\le I_t(t^{k+1}M^k+t^n),\\
 |R_t:T_A R_t|&\le M|R_t|^2\le 2I_t(M^n+Mt^{2k}).
\end{align*}
Each product $t^jM^{n-j}$ is at most $(jt^n+(n-j)M^n)/n$. As $m,d$ are bounded on $[0,Q]$, each single integral has density bounded by $CF(t)U_t$ with respect to $\dd\log t$. Also
\[
 |R_t:T_A R_s|\le \tfrac12 M(|R_t|^2+|R_s|^2)\le C_n(U_t+U_s).
\]
In dimension three both $\det A-P_t(A,W_t)$ and $tW_t:_{\F}(A-W_t)$ vanish on
$\{I_t=0\}$. On $\{I_t=1\}$ the terms in \eqref{c3:poly} are homogeneous of
degree three in $(A,W_t,t)$. Thus $|W_t|\le t$ and Young's inequality bound
the absolute value of each term by $C(M^3+t^3)$.
Since $|W_t|_{\F}\le\sqrt3\,t$, $|A|_{\F}\le\sqrt3\,M$ and $3t^2M\le M^3+2t^3$,
\begin{align*}
 F(t)t\big|W_t:_{\F}(A-W_t)\big|
 &\le 3F(t)t^2(M+t)I_t\le F(t)(M^3+5t^3)I_t\le5F(t)U_t .
\end{align*}
Thus the full density $F(t)[\det A-P_t(A,W_t)]$ is bounded in absolute value by $C_nF(t)U_t$.

For odd $n\ge5$ the mixed integrand is jointly measurable. By Tonelli's
theorem the integral of its absolute value is bounded by
\[
 C_n\int M^n\dd x\int_0^\infty F(t)
       \left(\int_t^\infty c(\log(s/t))\dd\log s\right)\dd\log t
 \le C_{n,Q}T^Q\int M^n\dd x ,
\]
where the inner integral equals $1$. The same bound holds for the single integrals
by \eqref{wmass} and \eqref{c5:mass}. Fubini's theorem allows us to integrate first in space.
In odd dimensions $n\ge5$, the two means in \eqref{nullmulti} vanish
for all $s,t>0$. By \eqref{psign} the remaining contribution satisfies
\[
 -\int_0^\infty tF(t)\left(\int W_t:R_t\dd x\right)\dd\log t\le0.
\]
This gives \eqref{signF}. In dimension three we obtain the same conclusion by
integrating \eqref{localpoly} against $F(t)\dd\log t$.
\end{proof}

In view of \eqref{signF}, it suffices to find constants $c>0$ and $C<\infty$,
independent of $T$ and of the spatial point, such that almost everywhere
\begin{equation}\label{psignF}
 \mathcal I_F(A,W)\ge M^nw_T^Q
 \big\{c[\one_{\{M\ge T\}}+(\theta-\theta_0)_++D(A)]
                   -C(\theta_0-\theta)_+\big\}.
\end{equation}
By \eqref{contact} and Fubini's theorem, at almost every point the contact
condition holds for almost every $t>0$. At such a point with $M=0$, the integrand
is nonnegative by direct substitution in \eqref{physical} or by \eqref{pointpoly}.
On $\{M>0\}$ set
\[
 A'=A/M,\quad z=\log(t/M),\quad B_z=M^{-k}W_{Me^z},
 \quad R_z=X(A')-B_z .
\]
Under $t=Me^z$ we have $R_z=M^{-k}(X(A)-W_t)$. Thus $R_z=0$ if and only if
$W_t=X(A)$.
Since $\dd z=\dd\log t$, for almost every $z\in\R$ we have $|B_z|\le e^{kz}$
and either $R_z=0$ or $|B_z|=e^{kz}$. Define
\begin{align*}
 P(z)&=\frac{F(Me^z)}{F(M)}, & q_z&=b(Me^z), &
 H&=\int_{-\infty}^0P(z)\dd z,\\
 I_z&=\one_{\{R_z\ne0\}}, & E(z)&=P(z)e^{nz} I_z\quad(z>0),&
 \mathcal E&=\int_0^\infty E(z)\dd z .
\end{align*}
The quantity $H$ measures the normalized mass below $M$, while $\mathcal E$
records the levels above $M$ at which the residual persists. In fact,
$F(M)H=\int_0^M F(t)\dd\log t$ and
\[
 M^nF(M)\mathcal E=\int_{t>M} F(t)t^n\one_{\{W_t\ne X(A)\}}\dd\log t .
\]
By \eqref{wmass} and \eqref{c5:mass} the right-hand side is integrable in space.
Thus $\mathcal E<\infty$ at almost every point where $M>0$. In what follows we fix
such a point at which the contact condition also holds for almost every level.

Write $X=X(A')$ and $Y=Y(A')$. Set $\mathcal J=\mathcal I_F(A,W)/(M^n F(M))$.
For $0\le v\le Q$, let $G_v$ denote the single-scale integrand with the
coefficients evaluated at $v$. We shall use both $v=(q_z)_+$ and a fixed
exponent. For odd $n\ge5$ put
\[
 G_v(z)=m(v)R_z:Y-e^zR_z:B_z+\tfrac12 d(v)R_z:T_{A'}R_z,
 \qquad \mathfrak a(v)=m(v)+d(v)/2-1 .
\]
In dimension three take $G_v(z)=\theta-P_{e^z}(A',B_z)$ and $\mathfrak
a(v)=1$, and set the double integral terms equal to zero. By homogeneity of the minors and linearity
of $T_A$ in $A$ we obtain
\begin{equation}\label{Pform}
 \mathcal J=\int_\R P(z)G_{(q_z)_+}(z)\dd z
 -\iint_{z<u}P(z)c(u-z)R_z:T_{A'}R_u\dd z\dd u .
\end{equation}
Indeed, $T_{MA'}=M T_{A'}$ and $2k+1=n$ in the mixed term. For $z<u$ integration
of $(\log P)'=q_z$ yields
\begin{equation}\label{c5:ratio}
 e^{-\xi(u-z)}\le P(u)/P(z)\le e^{Q(u-z)}.
\end{equation}
There are constants $0<a_0\le a_1<\infty$, depending only on $n,Q$, with
$a_0\le\mathfrak a(v)\le a_1$ for $0\le v\le Q$. In fact, if $a=1-k^{-2}$ and
$b_1=(k+1)/k^2$ are the kernel coefficients in higher odd dimensions, then
\[
 \mathfrak a(v)=\frac a{v+1}+\frac{b_1}{v+k+1}
  -\frac12\left(\frac a{v+k+1}+\frac{b_1}{v+2k+1}\right)
 \ge\frac a{2(Q+1)} .
\]

For odd $n\ge5$ the single integral contributes $m(v)+d(v)/2$ to the
coefficient of $\theta$ at negative levels. The leading contribution of the
mixed term is $-\int_0^\infty c(s)\dd s=-1$, giving $\mathfrak a(v)$. The
omitted tail $\int_{-z}^\infty c(s)\dd s$ is $O(e^z)$ for $z\le0$.

The next estimate holds for either sign of the Jacobian. Since the projection is
global, $t>M$ need not imply $R_t=0$ at the point under consideration. We
therefore retain the contribution $\mathcal E$ of these levels.

\begin{lemma}\label{c5:rough}
For $-1\le\theta\le1$,
\begin{equation}\label{roughF}
 \mathcal J\ge\theta\int_{-\infty}^0P(z)\mathfrak a((q_z)_+)\dd z
            +\tfrac12\mathcal E-C_1.
\end{equation}
The sum of the absolute integrals in \eqref{Pform} is bounded by $C(1+H+\mathcal
E)$. The constants $C_1,C$ depend only on $n,Q$.
\end{lemma}
\begin{proof}
For $z\le0$ satisfying the contact condition, we have $R_z=X+O(e^{kz})$. For odd
$n\ge5$, $X:Y=X:T_{A'}X=\theta$. It follows that
\[
 G_v(z)=\theta[m(v)+d(v)/2]+O(e^{kz}) .
\]
To estimate the mixed term, write
\[
 R_z:T_{A'}R_u-\theta
 =-B_z:T_{A'}X-X:T_{A'}B_u+B_z:T_{A'}B_u .
\]
The absolute value is at most $e^{kz}+e^{ku}+e^{k(z+u)}$ for $z<u\le0$. Since $\int_0^\infty c(v)\dd v=1$, $c(v)\le C e^{-v}$ and $k\ge2$,
\begin{align*}
 \left|\int_z^0c(u-z)R_z:T_{A'}R_u\dd u-\theta\right|
 &\le \int_{-z}^\infty c(v)\dd v
 +C e^{kz}+C e^z\int_z^0e^{(k-1)u}\dd u\\
 &\le C e^z+C e^{kz}+C e^z\frac{1-e^{(k-1)z}}{k-1}\le C e^z .
\end{align*}
For $n=3$ we have $P_{e^z}(A',B_z)=O(e^{2z})$ by \eqref{c3:poly}, and there is
no mixed term. To obtain the first term in \eqref{roughF} we add the integral
over $z\le0$ and, for odd $n\ge5$, the integral over $z<u\le0$ with its sign
in \eqref{Pform}. The error is bounded. Indeed, \eqref{c5:ratio} gives
\[
 \int_{-\infty}^0 P(z)e^z\dd z
 \le\int_{-\infty}^0 e^{(1-\xi)z}\dd z=(1-\xi)^{-1}.
\]
For the absolute integrals on these regions we use the boundedness of $G_v$ and
$R_z$ for $z\le0$, together with the unit mass of $c$ when $n\ge5$. This gives
the bound $CH$.

Fix $z>0$ satisfying the contact condition. If $I_z=0$, then $G_v(z)=E(z)=0$. If $I_z=1$, then $|B_z|=e^{kz}$ and $|R_z|\le2e^{kz}$.
For $n=2k+1\ge5$ and $I_z=1$, the identity $-e^zR_z:B_z=e^{nz}-e^z X:B_z$ gives
\[
 |G_v(z)-e^{nz}|
 \le 2|m(v)|e^{kz}+e^{(k+1)z}+2d(v)e^{2kz}
 \le C e^{(n-1)z}.
\]
Thus $|P(z)G_v(z)-E(z)|\le Ce^{-z}E(z)$ in these dimensions.

In dimension three $\det B_z$ can be of the same order as $e^z|B_z|_{\F}^2$.
For the lower bound in \eqref{roughF} it suffices to control
$[E(z)-P(z)G_v(z)]_+$. We therefore compare $P(z)G_v(z)$ with the quantity
\[
 E_3(z)=\frac{P(z)I_z}{2}
       \big(\det B_z+e^z|B_z|_{\F}^2\big).
\]
On $\{I_z=1\}$ write $\lambda_1,\lambda_2,\lambda_3$ for the squares of the singular values of $B_z$. Their sum is $|B_z|_{\F}^2=3e^{2z}$, so
\begin{align*}
 |\det B_z|&=(\lambda_1\lambda_2\lambda_3)^{1/2}
 \le\left(\frac{\lambda_1+\lambda_2+\lambda_3}3\right)^{3/2}=e^{3z},\\
 |\cof B_z|_{\F}^2
 &=\tfrac12\left[\left(\sum_i\lambda_i\right)^2-\sum_i\lambda_i^2\right]
 \le\tfrac13\left(\sum_i\lambda_i\right)^2=3e^{4z}.
\end{align*}
It follows that $E(z)\le E_3(z)\le2E(z)$. By \eqref{c3:poly},
\[
 P(z)G_v(z)-E_3(z)
 = P(z)I_z\left[\theta-\tfrac12 A':_{\F}\cof B_z
                       -\tfrac12 e^z B_z:_{\F}A'\right].
\]
As $|A'|_{\F}\le\sqrt3$ and $|\theta|\le1$,
\[
 |P(z)G_v(z)-E_3(z)|
 \le P(z)I_z\left(1+\tfrac32e^{2z}+\tfrac32e^{2z}\right)
 \le 4e^{-z}E(z).
\]
Using $E(z)\le E_3(z)\le2E(z)$, we obtain
\begin{align*}
 [E(z)-P(z)G_v(z)]_+&\le |E_3(z)-P(z)G_v(z)|\le4e^{-z}E(z),\\
 |P(z)G_v(z)|&\le E_3(z)+4e^{-z}E(z)\le6E(z).
\end{align*}
In every odd dimension $n\ge3$ the following bounds hold for almost every
$z>0$, simultaneously for all $v\in[0,Q]$. In particular we may take
$v=(q_z)_+$.
\[
 [E(z)-P(z)G_v(z)]_+\le Ce^{-z}E(z),\qquad
 |P(z)G_v(z)|\le C E(z).
\]

For the double integral let $n=2k+1\ge5$. On $z<0<u$ we have
$|R_z|\le2$, $|R_u|\le2e^{ku}I_u$ and $c(u-z)\le C e^{z-u}$. Since $P(u)\ge e^{-\xi u}$,
\begin{align*}
 &\iint_{z<0<u}P(z)c(u-z)|R_z||R_u|\dd z\dd u\\
 &\qquad\le C\int_{-\infty}^0 e^{(1-\xi)z}\dd z
             \int_0^\infty e^{(k-1)u}I_u\dd u
 \le C\int_0^\infty e^{-(k+2-\xi)u}E(u)\dd u .
\end{align*}
If $0<z<u$, use $n=2k+1$ and \eqref{c5:ratio} to get
\begin{align}
 P(z)|R_z||R_u|
 &\le4e^{-(z+u)/2}\sqrt{P(z)/P(u)}\sqrt{E(z)E(u)}\notag\\
 &\le2e^{-(1+\xi)z/2-(1-\xi)u/2}\big(E(z)+E(u)\big).\label{pair}
\end{align}
For the term containing $E(z)$ we integrate first in $u$, and for the term
containing $E(u)$ first in $z$, using the respective bounds
\begin{align*}
 \int_z^\infty c(u-z)e^{-(1-\xi)u/2}\dd u&\le \int_0^\infty c(v)\dd v=1,\\
 \int_0^u c(u-z)e^{-(1+\xi)z/2}\dd z&\le\int_0^u c(v)\dd v\le1 .
\end{align*}
In \eqref{pair} we have $(1\pm\xi)/2\ge(1-\xi)/2=3/8$. Using this common
rate for the single-scale error and the two mixed regions with $u>0$, we obtain
\begin{align*}
 &\int_0^\infty [E(z)-P(z)G_{(q_z)_+}(z)]_+\dd z
 +\iint_{\substack{z<u\\u>0}} P(z)c(u-z)|R_z:T_{A'}R_u|\dd z\dd u\\
 &\hspace{50mm}\le C\int_0^\infty e^{-3z/8}E(z)\dd z .
\end{align*}
Choose $z_0>0$ with $C e^{-3z_0/8}\le1/2$. Since $P(z)\le e^{Qz}$ for $z\ge0$, the last expression is at most
\[
 C\int_0^{z_0}e^{(n+Q)z}\dd z+\frac12\int_{z_0}^\infty E(z)\dd z
 \le C\frac{e^{(n+Q)z_0}-1}{n+Q}+\tfrac12\mathcal E .
\]
Subtract this bound from $\mathcal E$ and add the contributions from $z\le0$
in the single integral and, when $n\ge5$, from $z<u\le0$ in the mixed term.
This proves \eqref{roughF}. The absolute integrals are bounded by $CH$ when
all levels are nonpositive and by $C\mathcal E$ otherwise.
\end{proof}

\Needspace{6\baselineskip}
\subsection{A fixed exponent and a common random cutoff}\label{c5:freeze}

At the fixed point put $q=b(M)=(\log P)'(0)$. This exponent may be negative.
It is fixed as $z$ varies but depends on $M,T,\delta$. We compare $P(z)$ with
$e^{qz}$ only for $q\ge\underline q$. Choose $0<\underline q<\min(1,Q/2)$
independently of $M,T,\delta$ so that $C_1\underline q e^2\le a_0\theta_0/4$,
and impose
\begin{equation}\label{c5:small}
 0<\delta\le1/4,\qquad \delta(Q+\xi)/4\le \underline{q}^2.
\end{equation}

We use \eqref{roughF} directly for $q<\underline q$ and for $q\ge\underline q$
with $\theta<0$. For $q\ge\underline q$ and $\theta\ge0$ we apply
Proposition~\ref{prop:comparison} after truncation.

\noindent\emph{Direct estimates.}
Suppose $q<\underline q$. To bound $H$ from below, restrict the integral to
$[-1/\underline q,0]$. On this interval \eqref{c5:der} and \eqref{c5:small}
give $q_z\le q+\underline q^2|z|\le2\underline q$. Hence
\[
 \log P(z)=-\int_z^0 q_v\dd v\ge-2,\qquad H\ge e^{-2}/\underline{q} .
\]
For $\theta\ge\theta_0/2$ the first term in \eqref{roughF} is at least
$a_0\theta_0H/2$, while $C_1\le C_1\underline q e^2H\le a_0\theta_0H/4$. Thus
\[
 \mathcal J\ge a_0\theta_0 H/2-C_1\ge a_0\theta_0 H/4 .
\]
If $\theta<\theta_0/2$, then $(\theta_0-\theta)_+\ge\theta_0/2$. The first
term in \eqref{roughF} is nonnegative for $0\le\theta<\theta_0/2$. For
$\theta<0$ its absolute value is at most $a_1|\theta|H$, where
$|\theta|\le(\theta_0-\theta)_+$. Since $|\theta|\le1$, both bounds imply
$\mathcal J\ge-a_1H-C_1$.
Multiply by $M^nF(M)$. Use the lower bound for $F(M)H$ in \eqref{wmass} in the
first case, the upper bound in the second, and $F(M)\le w_T^Q$ for the term
$-C_1F(M)$. Dividing by $M^nw_T^Q$ gives
\[
 \frac{\mathcal I_F(A,W)}{M^nw_T^Q}
 \ge\begin{cases}
 \dfrac{a_0\theta_0}{4Q}\,2^{-(Q+\xi)/\delta},
     &\theta\ge\theta_0/2,\\[5pt]
 -a_1(1/Q+1/\xi)-C_1, &\theta<\theta_0/2 .
 \end{cases}
\]
The bracket in \eqref{psignF} is at most $3$. For $\theta\ge\theta_0/2$ take
$3c\le(a_0\theta_0/(4Q))\,2^{-(Q+\xi)/\delta}$. For $\theta<\theta_0/2$ use
$(\theta_0-\theta)_+\ge\theta_0/2$ and take
$C\theta_0/2\ge3c+a_1(1/Q+1/\xi)+C_1$.

Now let $q\ge\underline q$. Since $(\log P)'=q_z$ decreases and $P(0)=1$, the
tangent at zero gives
\[
 \log P(z)\le qz\quad(z\in\R),\qquad
 H\le \int_{-\infty}^0 e^{qz}\dd z=\frac1q\le\frac1{\underline{q}}.
\]
If $\theta<0$, \eqref{roughF} now yields $\mathcal J\ge-a_1/\underline q-C_1$.
Since $F(M)\le w_T^Q$ and $(\theta_0-\theta)_+\ge\theta_0$, it suffices to
take $C\theta_0\ge3c+a_1/\underline q+C_1$ in \eqref{psignF}.

\noindent\emph{The common cutoff.}
Let $q\ge\underline q$ and $\theta\ge0$. We apply
Proposition~\ref{prop:comparison} to each truncation. To recover the weight
$P(z)$ in the single integral for $z\ge0$, choose $L\ge0$ at random so that
\[
 P(z)=\mathbb E\big[e^{qz}\one_{\{z\le L\}}\big]
     =e^{qz}\mathbb P(L\ge z)\qquad(z\ge0).
\]
At the fixed spatial point we use the same realization of $L$ at all levels.
In the mixed term for odd $n\ge5$, $z<u$ implies $\{u\le L\}\subset\{z\le
L\}$. Consequently
\[
 \mathbb P(z\le L,\ u\le L)=\mathbb P(u\le L).
\]
Thus for $z<u$ the mixed weight changes from $P(z)$ in \eqref{Pform} to
$e^{qz}\mathbb P(L\ge u)$ after averaging. Lemma~\ref{c5:freezing} bounds the
resulting error.

Put $\pi(z)=P(z)e^{-qz}$. The tangent line bound gives $0<\pi\le1$, with
$\pi(0)=1$. Moreover,
\[
 (\log\pi)'(z)=q_z-q\le0\quad(z\ge0),\qquad
 \lim_{z\to\infty}(\log\pi)'(z)=-\xi-q<0 .
\]
Thus $\pi$ decreases from $1$ to $0$ on $[0,\infty)$. We take this restriction
of $\pi$ as the survival function of $L$. Its density is
$-\pi'(\ell)=(q-q_\ell)\pi(\ell)$ on $(0,\infty)$. Since $\mathbb P(L\ge z)=1$
for $z\le0$, we have
\[
 \mathbb P(L\ge z)=\int_{z_+}^\infty -\pi'(\ell)\dd\ell=\pi(z_+)
 \qquad(z\in\R).
\]
Thus $L$ is finite almost surely. Put
\[
 R_z^L=R_z\one_{\{z\le L\}},\qquad B_z^L=X-R_z^L.
\]
For $0\le L<\infty$ we have $B_z^L=B_z$ for $z\le L$ and $B_z^L=X$ for $z>L$.
In the latter range $R_z^L=0$ and $|B_z^L|=|X|\le1\le e^{kz}$. Thus the family
is admissible for $A'$. Denote its homogeneous energy by $\mathcal J_q^L$ and
put $\varepsilon=Q-q=\eta(M)$. Applying \eqref{allpt} with exponent $q$ and
using the identity
\[
 \theta-\frac q{n+q}
 =(\theta-\theta_0)_+-(\theta_0-\theta)_+
   +\frac{n\varepsilon}{(n+Q)(n+q)}
\]
we obtain for each $0\le L<\infty$
\[
 \mathcal J_q^L\ge b_n(q)\left[
 (\theta-\theta_0)_+-(\theta_0-\theta)_+
 +\frac{n\varepsilon}{(n+Q)(n+q)}\right]+c_{n,q} D(A).
\]
Here $D(A')=D(A)$ and $n/[(n+Q)(n+q)]\ge n/(n+Q)^2$. By the positivity and
continuity of $b_n$ and the bound for $c_{n,q}$ in
Proposition~\ref{prop:comparison}, we may take a common positive lower bound
$c_2$ for $b_n(q)$, $n b_n(q)/(n+Q)^2$ and $c_{n,q}$ on $[\underline q,Q]$.
Set $C_2=\max_{[\underline q,Q]}b_n$. Since $\theta\ge0$, we have
$(\theta_0-\theta)_+\le\theta_0$ and hence $\mathcal J_q^L\ge-C_2\theta_0$ for
every finite $L$. Thus $\mathbb E\mathcal J_q^L$ is well defined, possibly
equal to $+\infty$. Lemma~\ref{c5:freezing} will give finiteness. Taking
expectations yields
\begin{equation}\label{expec}
 \mathbb E\mathcal J_q^L
 \ge c_2\big[\varepsilon+(\theta-\theta_0)_++D(A)\big]-C_2(\theta_0-\theta)_+ .
\end{equation}

At a critical radial matrix $\theta=\theta_0$ and $D(A)=0$, so the right-hand
side of \eqref{expec} is $c_2\varepsilon$. For fixed $\delta>0$,
\[
 \varepsilon=(Q+\xi)\frac{(M/T)^\delta}{1+(M/T)^\delta}
 \longrightarrow0\qquad\text{as }M/T\longrightarrow0.
\]
Even if $\mathcal E$ is bounded, an error of order $\delta$ need not be small
compared with $c_2\varepsilon$ as $M/T\to0$. We therefore keep a factor
$\varepsilon$ in the error and use \eqref{roughF} below to control $\mathcal
E$.

\begin{lemma}\label{c5:freezing}
If $q\ge\underline{q}$ and $\theta\ge0$, then $\mathcal J_q^L$ is integrable with
respect to the law of $L$ and
\begin{equation}\label{frozen}
 |\mathcal J-\mathbb E\mathcal J_q^L|\le C_3\delta\varepsilon(1+\mathcal E),
\end{equation}
where $C_3$ depends only on $n,Q,\underline{q}$.
\end{lemma}
\begin{proof}
For $z>L$ the integrand in the single integral vanishes since $R_z^L=0$. In
the mixed term the residuals contribute $\one_{\{z\le L\}}\one_{\{u\le
L\}}=\one_{\{u\le L\}}$ for $z<u$. Hence
\[
 \mathbb E[\one_{\{z\le L\}}\one_{\{u\le L\}}]
 =\mathbb P(L\ge u)=\pi(u_+).
\]
Tonelli's theorem applied to absolute values gives the weights
$e^{qz}\pi(z_+)$ and, in the mixed term for odd $n\ge5$, $e^{qz}\pi(u_+)$.
Both are at most $e^{\underline q z}$ for $z\le0$. Since $G_q,R_z$ are bounded
there and $\int_0^\infty c(v)\dd v=1$, the integrals over $z\le0$ and
$z<u\le0$ are at most $C/\underline q$. On $z<0<u$,
\[
 \iint_{z<0<u} e^{qz}\pi(u)c(u-z)|R_z||R_u|\dd z\dd u
 \le \frac C{1+\underline{q}}\int_0^\infty e^{-(k+2-\xi)u}E(u)\dd u .
\]
For $z>0$, $e^{qz}\pi(z)=P(z)$ and, for $u>z$, $e^{qz}\pi(u)\le P(z)$ by
monotonicity. The proof of Lemma~\ref{c5:rough} bounds both absolute integrals
by $C\mathcal E<\infty$. Thus $\mathbb E|\mathcal J_q^L|<\infty$. Fubini's
theorem gives
\begin{align}
 \mathbb E\mathcal J_q^L
 &=\int_\R e^{qz}\pi(z_+)G_q(z)\dd z-\iint_{z<u}e^{qz}\pi(u_+)c(u-z)R_z:T_{A'}R_u\dd z\dd u.\label{c5:expectation}
\end{align}

In the single integrals of \eqref{Pform} and \eqref{c5:expectation} the
coefficient error is controlled by $|(q_z)_+-q|$. The weight changes from
$P(z)$ to $e^{qz}$ only for $z<0$. For odd $n\ge5$ the mixed weights differ by
$P(z)-e^{qz}\pi(u_+)=e^{qz}[\pi(z)-\pi(u_+)]$. For $n=3$ there is no mixed
term and $G_v$ is independent of $v$, so only the weight on $z<0$ changes.

By \eqref{c5:der}, $0\le\mathrm d\log\eta(Me^v)/\mathrm dv\le\delta$, so
$\eta(Me^v)\le\eta(M)e^{\delta v_+}=\varepsilon e^{\delta v_+}$. Hence
$|q'_v|\le\delta\eta(Me^v)\le\delta\varepsilon e^{\delta v_+}$. Integrate this
bound between $0$ and $z$ to estimate $|q_z-q|$, then integrate
$(\log\pi)'(v)=q_v-q$ to estimate $-\log\pi(z)$. We obtain
\begin{align}
 |(q_z)_+-q|&\le |q_z-q|\le\delta\varepsilon |z|e^{\delta z_+},\notag\\
 0\le1-\pi(z)&\le-\log\pi(z)
 =\int_0^z(q-q_v)\dd v
 \le\tfrac12\delta\varepsilon z^2e^{\delta z_+}.\label{pib}
\end{align}
The first inequality follows from $|a_+-b_+|\le|a-b|$ with $a=q_z$ and
$b=q>0$, even if $q_z<0$. For $z<0$ we write $-\log\pi(z)=\int_z^0(q_v-q)\dd
v$ and use $v_+=0$ on $[z,0]$.

For $z\le0$ and odd $n\ge5$, $|R_z|\le2$ and the bounded derivatives of $m,d$
on $[0,Q]$ give $|G_v(z)-G_q(z)|\le C|v-q|$ for $0\le v\le Q$. For $n=3$ we
have $G_v=G_q$. Using $P(z)=e^{qz}\pi(z)$ and \eqref{pib}, we obtain
\begin{align*}
 \int_{-\infty}^0 |P(z)G_{(q_z)_+}(z)-e^{qz}G_q(z)|\dd z&\le C\int_{-\infty}^0 e^{qz}\big(|(q_z)_+-q|+1-\pi(z)\big)\dd z\\
 &\le C\delta\varepsilon\int_{-\infty}^0 e^{\underline{q}z}(|z|+z^2)\dd z
 = C\delta\varepsilon(\underline{q}^{-2}+2\underline{q}^{-3}).
\end{align*}
For $z>0$ the weights agree. For odd $n\ge5$ the term $-e^zR_z:B_z$ cancels in
$G_{(q_z)_+}-G_q$, and the Lipschitz bounds for $m,d$ give
$|G_{(q_z)_+}-G_q|\le C|(q_z)_+-q|e^{2kz}I_z$. Since $2k=n-1$, we have
$P(z)e^{2kz}I_z=e^{-z}E(z)$. Thus the error is at most
\begin{align*}
 C\int_0^\infty P(z)|(q_z)_+-q|e^{2kz} I_z\dd z
 &\le C\delta\varepsilon\int_0^\infty z e^{-(1-\delta)z}E(z)\dd z\le C\delta\varepsilon\mathcal E .
\end{align*}
In dimension three $G_v$ is independent of $v$, so the single integrals
on the positive half-line agree.

For $n=2k+1\ge5$ the number of positive levels determines which residuals we
estimate using $E$. We compare the mixed weights on $z<u\le0$, $z<0<u$ and
$0<z<u$ in turn.

On $z<u\le0$, $\pi(u_+)=1$, so \eqref{pib} gives
$e^{qz}(1-\pi(z))\le\delta\varepsilon z^2 e^{\underline q z}/2$ for the
absolute weight difference. Both residuals are bounded by $2$. Integrating
first in $u$ and using $\int_z^0c(u-z)\dd u\le1$ gives $C\delta\varepsilon$.

For $z<0<u$, applying \eqref{pib} to $|\pi(z)-\pi(u)|\le(1-\pi(z))+(1-\pi(u))$
gives
\[
 |P(z)-e^{qz}\pi(u)|\le
 \tfrac12\delta\varepsilon e^{\underline{q}z}\big(z^2+u^2e^{\delta u}\big).
\]
Using $c(u-z)|R_z||R_u|\le Ce^{z+(k-1)u}I_u$, integrate first in $z$. Since
$P(u)\ge e^{-\xi u}$ and $n=2k+1$, we have $e^{(k-1)u}I_u\le
e^{-(k+2-\xi)u}E(u)$. This contribution is at most
\[
 C\delta\varepsilon\int_0^\infty
 (1+u^2)e^{-(k+2-\xi-\delta)u}E(u)\dd u
 \le C\delta\varepsilon\mathcal E .
\]

For $0<z<u$ we factor out $P(z)$ to apply \eqref{pair} to $P(z)|R_z||R_u|$.
Since $0<\pi(u)\le\pi(z)\le1$,
\begin{align*}
 0\le P(z)-e^{qz}\pi(u)
 &=P(z)\left(1-\frac{\pi(u)}{\pi(z)}\right)\le P(z)(1-\pi(u))
 \le\tfrac12\delta\varepsilon P(z)u^2e^{\delta u}.
\end{align*}
Multiply by $c(u-z)|R_z||R_u|$, apply \eqref{pair} and use $c(u-z)\le C$.
Since $(1+\xi)/2\ge1/2$ and $(1-\xi)/2-\delta\ge1/8$, the error is at most
\[
 C\delta\varepsilon\iint_{0<z<u}
 e^{-z/2}u^2e^{-u/8}\big(E(z)+E(u)\big)\dd z\dd u
 \le C\delta\varepsilon\mathcal E .
\]
For $E(z)$, integrate first in $u$. The substitution $v=u/8$ and two
integrations by parts give
\[
 \int_z^\infty u^2 e^{-u/8}\dd u
 \le 8^3\int_0^\infty v^2 e^{-v}\dd v
 =2\cdot 8^3\int_0^\infty e^{-v}\dd v=1024 .
\]
For the term containing $E(u)$, integrate first in $z$ and use $\int_0^u
e^{-z/2}\dd z\le2$. Since
\[
 \frac{\mathrm d}{\mathrm du}\big(u^2e^{-u/8}\big)
 =\tfrac18u(16-u)e^{-u/8},
 \qquad \sup_{u>0} u^2e^{-u/8}=256e^{-2},
\]
we have
\[
 \iint_{0<z<u}e^{-z/2}u^2e^{-u/8}\big(E(z)+E(u)\big)\dd z\dd u
 \le (1024+512e^{-2})\mathcal E .
\]
The three bounds for the mixed term and the estimates for the single integral
prove \eqref{frozen}.
\end{proof}

\Needspace{8\baselineskip}
\begin{proof}[Proof of Proposition~\ref{c5:periodic} in odd dimensions]
Suppose $q\ge\underline q$ and $\theta\ge0$. Since $\mathfrak a\ge a_0>0$, the
first term on the right of \eqref{roughF} is nonnegative. Hence
\[
 \theta\ge0\quad\Longrightarrow\quad
 \mathcal E\le 2(\mathcal J+C_1).
\]
Substituting this bound in \eqref{frozen} gives
\[
 \mathcal J\ge\mathbb E\mathcal J_q^L
 -C_3\delta\varepsilon(1+2\mathcal J+2C_1).
\]
Moving $2C_3\delta\varepsilon\mathcal J$ to the left and applying
\eqref{expec}, we obtain
\begin{align*}
 (1+2C_3\delta\varepsilon)\mathcal J
 &\ge c_2\big[\varepsilon+(\theta-\theta_0)_++D(A)\big]-C_2(\theta_0-\theta)_+-C_3(1+2C_1)\delta\varepsilon .
\end{align*}
The three cases cover all points for each $\delta$ satisfying
\eqref{c5:small}. Though $q=b(M)$ may depend on $\delta$, the constants
$c_2,C_1,C_2,C_3$ do not. For all points and all $T$ choose
\[
 0<\delta\le\min\left\{\frac14,\frac{4\underline{q}^2}{Q+\xi},
         \frac{c_2}{2C_3(1+2C_1)},\frac1{2C_3Q}\right\}.
\]
The first two restrictions ensure \eqref{c5:small}. By the third,
$C_3(1+2C_1)\delta\varepsilon\le c_2\varepsilon/2$. Since $\varepsilon\le Q$,
the fourth gives $1\le1+2C_3\delta\varepsilon\le2$. After division by this
factor, the positive coefficients are at least $c_2/4$ and the negative term
is bounded below by $-C_2(\theta_0-\theta)_+$. Thus
\[
 \mathcal J\ge \tfrac14 c_2\big[\varepsilon+(\theta-\theta_0)_++D(A)\big]
                 -C_2(\theta_0-\theta)_+ .
\]
Since $q\ge\underline q$, we have $H\le1/\underline q$. Thus \eqref{wmass}
gives
\[
 w_T^Q\ge F(M)\ge \underline{q}F(M)H=\underline{q}\int_0^M F(t)\dd\log t
 \ge \frac{\underline{q}}{Q}2^{-(Q+\xi)/\delta}w_T^Q .
\]
On $\{M\ge T\}$, $(M/T)^\delta\ge1$ gives $\varepsilon=\eta(M)\ge(Q+\xi)/2$.
Multiply the lower bound for $\mathcal J$ by $M^nF(M)$, using the lower bound
for $F(M)$ in the positive terms and the upper bound in the negative term. We
obtain \eqref{psignF} with
\[
 c=\frac{c_2 \underline{q}}{4Q}\,2^{-(Q+\xi)/\delta}
       \min\left\{1,\frac{Q+\xi}{2}\right\},\qquad C=C_2 .
\]

After absorbing the error of order $\delta\varepsilon$ we retain a fixed
fraction of $c_2\varepsilon$ in \eqref{expec}. Since $w_T=T$ on $\{M\ge T\}$,
we obtain
\[
 M^n F(M)\varepsilon\ge c_{n,Q} T^Q M^n\one_{\{M\ge T\}} .
\]
In this last case $Q-q$ thus controls the tail just as $(1-s^k)^2$ does in
even dimensions.

Take the smallest $c$ and largest $C$ in the three cases. Then \eqref{psignF}
holds uniformly in the point and $T$. Integrating in space and using
\eqref{signF} and $w_T=T$ on $\{M\ge T\}$ gives \eqref{master} with
$C_{n,Q}=C/c$.

For \eqref{extra} we need $C_{n,Q}$ uniform in
$Q\in[Q_1,Q_2]\Subset(0,\infty)$. Then $\theta_0\ge Q_1/(n+Q_1)$. Fix
$a_0,a_1$ for $0\le v\le Q_2$ and take $C_1$ from Lemma~\ref{c5:rough} with
the same upper endpoint. Choose
\[
 0<\underline{q}<\min\{1,Q_1/2\},\qquad
 C_1\underline{q}e^2\le\frac{a_0Q_1}{4(n+Q_1)}\le\frac{a_0\theta_0}{4}.
\]
On $[\underline q,Q_2]$ take $c_2>0$ bounding $b_n(q)$, $n b_n(q)/(n+Q_2)^2$
and $c_{n,q}$ from below, and set $C_2=\max_{[\underline q,Q_2]}b_n$. Using
$Q_2$ to bound the slopes in the proof of Lemma~\ref{c5:freezing} gives a
common $C_3$. Choose $\delta$ with $Q_2$ in place of $Q$.
This works throughout the interval. Indeed,
$2^{-(Q+\xi)/\delta}/Q\ge2^{-(Q_2+\xi)/\delta}/Q_2$ and
$\min\{1,(Q+\xi)/2\}\ge\min\{1,(Q_1+\xi)/2\}$. Together with $\theta_0\ge
Q_1/(n+Q_1)$ and $1/Q\le1/Q_1$ in the direct estimates, these bounds give
\eqref{master} uniformly.
\end{proof}

\Needspace{12\baselineskip}
\section{Endpoint integrability and concentration of singular values}\label{sec:local}

\Needspace{6\baselineskip}
\subsection{Localization and truncated tail estimates}\label{c6:localization}

We begin with the inhomogeneous inequality \eqref{inhyp}. Throughout this
section $p$ denotes the endpoint exponent $p_*$. We use the notation
\[
 \theta_0=1/K,\qquad Q=\frac n{K-1},\qquad p=p_*=n+Q,\qquad M=\|Df\|.
\]
Fix $B=B(x_0,r)$ with $2B\Subset\Omega$. Choose $\chi\in C_c^\infty(2B)$ such that
$0\le\chi\le1$, $\chi=1$ on $B$ and $|\nabla\chi|\le C_n/r$. Denote the mean of
$f$ over $2B$ by $a$. Extend $u=\chi(f-a)$ by zero to an open cube
$y_0+(0,\ell)^n$ containing $\overline{2B}$. Since $u$ vanishes near the boundary
of the cube, its periodic extension belongs to $W^{1,n}_{\loc}(\R^n;\R^n)$. Set
\[
 u_\ell(y)=\ell^{-1}u(y_0+\ell y),\qquad
 Du_\ell(y)=Du(y_0+\ell y),\qquad y\in(0,1)^n .
\]
Then $u_\ell\in W^{1,n}(\T^n;\R^n)$. Apply \eqref{master} to $u_\ell$ and
put $x=y_0+\ell y$. The normalization by $\ell^{-1}$ leaves the gradient and the
truncation level $T$ unchanged under this change of variables. The common factor
$\ell^{-n}$ cancels from \eqref{master}. Thus the estimate holds on the cube with
a constant independent of $\ell$.
Write
\[
 N=\|Du\|,\quad e=|f-a|\,|\nabla\chi|,\quad m=|2B|,\quad
 A_e=m^{1/(2p)}\|e\|_{L^{2p}(2B)} .
\]
Extend $g$ and $e$ by zero outside $2B$ in the cube. In this section all integrals
without a specified domain are over the cube. Besides $g$, we must estimate the
cutoff error $e$. We treat it separately because it belongs to every finite $L^s$
space. The Sobolev--Poincaré inequality \cite{EG} gives
\begin{equation}\label{cutbound}
 A_e\le C_{n,K}r^{n/p-1}\|Df\|_{L^n(2B)} .
\end{equation}
In fact, for $d=2np/(n+2p)$ we have $1<d<n$ and $nd/(n-d)=2p$. Hence
\[
 \|f-a\|_{L^{2p}(2B)}\le C_{n,p}\|Df\|_{L^d(2B)}
 \le C_{n,p}m^{1/(2p)}\|Df\|_{L^n(2B)} .
\]
Since $|\nabla\chi|\le C_n/r$ and $m^{1/p}=|B_1|^{1/p}(2r)^{n/p}$,
\[
 A_e\le \frac{C_n}r m^{1/(2p)}\|f-a\|_{L^{2p}(2B)}
 \le \frac{C_{n,p}}r m^{1/p}\|Df\|_{L^n(2B)} .
\]
This proves \eqref{cutbound}. The same argument with $s$ in place of $2p$ and
$d=ns/(n+s)\in(1,n)$ gives $e\in L^s$ whenever $s>n/(n-1)$. Since $e$ is supported
in $2B$, Hölder's inequality gives the remaining exponents $1\le s\le n/(n-1)$.

On $2B$ put $E=(f-a)\otimes\nabla\chi$. Then $Du=\chi Df+E$ and $\|E\|=e$.
Extend $E$ by zero to the rest of the cube. At almost every point of $2B$ consider
the segment $A(s)=Du-sE$, $0\le s\le1$. Since $\|A(s)\|\le N+e$ and
$|\|A(s)\|-\|A(t)\||\le\|A(s)-A(t)\|\le e|s-t|$, the function $s\mapsto\|A(s)\|^n$
is absolutely continuous. Differentiating the determinant by columns and applying
the chain rule to the power of the norm, we get
\begin{align*}
 \left|\frac{\mathrm d}{\mathrm ds}\det A(s)\right|
 &\le\sum_{j=1}^n\|E\|\|A(s)\|^{n-1}\le ne(N+e)^{n-1},\\
 \left|\frac{\mathrm d}{\mathrm ds}\|A(s)\|^n\right|
 &\le n\|A(s)\|^{n-1}e\le ne(N+e)^{n-1}
 \quad\text{for almost every }s .
\end{align*}
Since $A(1)=\chi Df$, \eqref{inhyp} gives
$\theta_0\|A(1)\|^n-\det A(1)\le\theta_0\chi^ng^n$. Integrating in $s$ yields
\begin{align}
 N^n(\theta_0-\theta(Du))_+
 &=(\theta_0N^n-\det Du)_+\notag\\
 &\le\chi^n(\theta_0 M^n-\det Df)_++C_n e(N+e)^{n-1}\notag\\
 &\le C_n\big(g^n+e^n+eN^{n-1}\big).\label{c6:defect}
\end{align}
Outside $2B$ the fields $Du,E,g$ vanish, so \eqref{c6:defect} holds almost everywhere on the cube.

The mixed term in \eqref{c6:defect} explains why we retain the
integral over the upper level set in \eqref{master}. Applying
Young's inequality directly to $eN^{n-1}$ at level $L$ would
introduce the term
\[
 \varepsilon\int \min(N,L)^Q N^n\dd x .
\]
Even for fixed $\varepsilon>0$ this term can grow without bound
as $L\to\infty$. For example, take the radial stretch $f_0$ and
center $B$ at the origin. Then $N=M$ on $B$ and
$\int_B M^p\dd x=\infty$ by \eqref{model}. The weighted tail $l^Q\int_{\{N\ge
l\}}N^n\dd x$ controls $l^p|\{N\ge l\}|$. Taking $l=L$ also gives a bound for
$\int_{\{N\ge L\}}N^n\dd x$ after division by $L^Q$. We need this integral to
estimate the mixed term by Hölder's inequality. The distribution of $\min(N,L)$
gives the measure of $\{N\ge L\}$ but contains
no information about the size of $N$ above $L$.

We restrict the supremum of the weighted tail integrals to $0<l\le L$ and truncate
$N$ at $L$. This allows us to absorb the cutoff error before we know that $N$
belongs to weak $L^p$. For $L>0$ put
\[
 S_L=\sup_{0<l\le L}l^Q\int_{\{N\ge l\}}N^n\dd x,\qquad w=\min(N,L).
\]
The quantity $S_L$ is finite since $S_L\le L^Q\int N^n$. We write $w^*$ for the
decreasing rearrangement of $w$. Unless a domain is indicated, rearrangements are
taken on $2B$. Unspecified spatial integrals are still taken over the cube. For
$0<l\le L$,
\[
 l^p|\{w\ge l\}|=l^p|\{N\ge l\}|
 \le l^Q\int_{\{N\ge l\}}N^n\dd x\le S_L .
\]
Thus $w^*(v)\le S_L^{1/p}v^{-1/p}$ for $0<v<m$. Taking $T=l\le L$ in
\eqref{master} and using $\min(N,l)\le w$ and \eqref{c6:defect}, we obtain
\begin{align*}
 l^Q\int_{\{N\ge l\}}N^n\dd x
 &\le C\int w^QN^n(\theta_0-\theta(Du))_+\dd x\\
 &\le C\int w^Q(g^n+e^n+eN^{n-1})\dd x .
\end{align*}
We take the supremum over $0<l\le L$ only in the tail estimate. For the
remainder in \eqref{master} we take $T=L$ and add the two bounds. This gives
\begin{align}
 &S_L+\int w^Q N^n\big[(\theta(Du)-\theta_0)_++D(Du)\big]\dd x\le C\int w^Q\big(g^n+e^n+eN^{n-1}\big)\dd x .\label{finite}
\end{align}

We leave the term involving $g$ unchanged and estimate the two cutoff terms by
sublinear powers of $S_L$.
\begin{lemma}\label{c6:errors}
The right-hand side of \eqref{finite} is bounded by
\begin{equation}\label{err2}
 C_{n,K}\left[\int g^n w^Q\dd x+A_e^nS_L^{Q/p}+A_e S_L^{(p-1)/p}\right].
\end{equation}
\end{lemma}
\begin{proof}
For $j=1,n$ the Hardy--Littlewood rearrangement inequality and Hölder's inequality give
\begin{align}
 \int e^j w^{p-j}\dd x
 &\le S_L^{(p-j)/p}\int_0^m e^*(v)^j v^{-(p-j)/p}\dd v\notag\\
 &\le S_L^{(p-j)/p}\|e\|_{L^{2p}}^j
  \left(\int_0^m v^{-2(p-j)/(2p-j)}\dd v\right)^{(2p-j)/(2p)}\notag\\
 &\le C_{n,p} A_e^j S_L^{(p-j)/p} .\label{err1}
\end{align}
Here we used
\[
 \left(\int_0^m v^{-2(p-j)/(2p-j)}\dd v\right)^{(2p-j)/(2p)}
 =\left(\frac{2p-j}{j}\right)^{(2p-j)/(2p)}m^{j/(2p)} .
\]
With $j=n$ this controls the term containing $e^n$. With $j=1$ it
controls the mixed term on $\{N\le L\}$, since there
$eN^{n-1}w^Q=ew^{p-1}$. On $\{N>L\}$ we have $w=L$, but the mixed term still
contains $N^{n-1}$. We first apply Hölder's inequality on $\{N>L\}$ and then
use $L^Q\int_{\{N>L\}}N^n\dd x\le S_L$ to bound the first factor by
$S_L^{(n-1)/n}$. Thus
\begin{align*}
 L^Q\int_{\{N>L\}}eN^{n-1}\dd x
 &\le\left(L^Q\int_{\{N>L\}} N^n\dd x\right)^{(n-1)/n}
     \left(L^Q\int_{\{N>L\}} e^n\dd x\right)^{1/n}\\
 &\le S_L^{(n-1)/n}\left(\int e^nw^Q\dd x\right)^{1/n}\le C A_e S_L^{(n-1)/n+Q/(np)}=C A_e S_L^{(p-1)/p},
\end{align*}
where the last step follows from \eqref{err1} with $j=n$ and
\[
 \frac{n-1}n+\frac{Q}{np}
 =\frac{(n-1)p+p-n}{np}=\frac{p-1}p .
\]
\end{proof}

\Needspace{4\baselineskip}
\subsection{The inhomogeneous endpoint and logarithmic loss}\label{c6:lorentz}
\begin{proof}[Proof of Theorem~\ref{thm:nonhom}]
We choose the truncation level to match the measure $t$ in
\eqref{rearr}. Fix $0<t<|B|$ and let $L=M_B^*(t)$.
Since $M\in L^n(B)$, we have $L<\infty$. If $L=0$, the estimate
is immediate. For $L>0$ recall that
\[
 M_B^*(t)=\inf\{a\ge0:|B\cap\{M>a\}|\le t\}.
\]
We use $\{M\ge L\}$ at the limiting level, since the distribution function may
have a jump there. Indeed, for every $0<a<L$ we have $|B\cap\{M>a\}|>t$. Since
$N=M$ on $B$, continuity of measure from above gives
\[
 |\{N\ge L\}|\ge |B\cap\{M\ge L\}|=\lim_{a\uparrow L}|B\cap\{M>a\}|\ge t .
\]
It follows that $S_L\ge L^Q\int_{\{N\ge L\}}N^n\dd x\ge L^{Q+n}t=L^pt$, and hence
\[
 w^*(v)\le\min\{L,S_L^{1/p}v^{-1/p}\}
          \le S_L^{1/p}\max(t,v)^{-1/p}.
\]
Another application of the rearrangement inequality gives
\[
 \int g^nw^Q\dd x\le S_L^{Q/p}G_t,\qquad
 G_t=\int_0^m\frac{g^*(v)^n}{\max(t,v)^{Q/p}}\dd v .
\]
Since $g\in L^n(2B)$, $G_t\le t^{-Q/p}\|g\|_{L^n(2B)}^n<\infty$.
By \eqref{finite} and \eqref{err2},
\[
 S_L\le C\left[(G_t+A_e^n)S_L^{Q/p}+A_eS_L^{(p-1)/p}\right].
\]
Divide by $S_L^{Q/p}>0$ and put $Y=S_L^{1/p}$. Since $p-Q=n$, Young's inequality gives
\[
 Y^n\le C(G_t+A_e^n+A_eY^{n-1})\le C'(G_t+A_e^n)+\tfrac12Y^n.
\]
Subtracting $Y^n/2$ and using $t^{1/p}L\le Y$ and \eqref{cutbound} gives \eqref{rearr}.

Splitting $G_t$ at $v=t$ isolates the logarithmic factor in the integral over
$(t,m)$. In fact, setting
$h(v)=v^{1/p}g^*(v)$ and using $p=n+Q$, we obtain
\[
 G_t=\int_0^t h(v)^n(v/t)^{Q/p}\frac{\dd v}{v}
     +\int_t^m h(v)^n\frac{\dd v}{v}.
\]
For $s=n$ the right-hand side is bounded by $\|g\|_{L^{p,n}(2B)}^n$. For $n<s<\infty$,
\[
 \int_0^t(v/t)^{Qs/[p(s-n)]}\frac{\dd v}v
 =\int_0^1 u^{Qs/[p(s-n)]-1}\dd u=\frac{p(s-n)}{Qs},
 \qquad \int_t^m\frac{\dd v}v=\log(m/t).
\]
Hölder's inequality with exponents $s/n$ and $s/(s-n)$ gives
\[
 G_t\le\|g\|_{L^{p,s}(2B)}^n
 \left[\left(\frac{p(s-n)}{Qs}\right)^{1-n/s}
       +\big(\log(m/t)\big)^{1-n/s}\right].
\]
For $s=\infty$, the integral $\int_0^t(v/t)^{Q/p}\dd v/v=p/Q$ gives the factor
$p/Q+\log(m/t)$. Inserting these bounds in \eqref{rearr} and taking the $n$th
root proves \eqref{logloss}. For $s=n$ a finite cover of each compact set by
such balls gives $Df\in L^{p,\infty}_{\loc}$.

\emph{Sharpness for $n<s\le\infty$.}
On the unit ball write $r=|x|$ and $L=A+\log(1/r)$, with $A$ sufficiently
large. We modify the radial stretch so that the ratio $(M^n-KJ_f)/M^n$ is
proportional to $1/L$. Here and in the examples below we set $f(0)=0$. For
$0<\eta<1/n-1/s$, put
\begin{equation}\label{c6:logexample}
 f(x)=r^{\theta_0-1}L^\eta x,\qquad
 g(x)^n=K\eta\, r^{-n^2/p}L^{n\eta-1}.
\end{equation}
When $s=\infty$ we also allow $\eta=1/n$. The ratio of the radial to the
tangential derivative is $\theta_0-\eta/L$, which lies in $(0,1)$ for $A>K\eta$.
Thus $f$ is an orientation-preserving homeomorphism onto its image and
\[
 M=r^{-n/p}L^\eta,\qquad
 M^n-K\det Df=(K\eta/L)M^n=g^n.
\]
Since $n-1-n^2/p=n\theta_0-1>-1$, both $M$ and $g$ belong to $L^n$. Integration by
parts off a ball of radius $\rho$ gives an inner boundary term bounded by
$C\rho^{n-1+\theta_0}(A+\log(1/\rho))^\eta$, which tends to zero. The computed
derivatives are therefore weak derivatives on the entire ball.

For $r$ small, both $M$ and $g$ decrease with $r$. Indeed, the derivative of $\log
g$ with respect to $\log r$ is $-n/p+(1/n-\eta)/L<0$ for $A$ large. Fix a
sufficiently small ball $B$ centered at the origin with $2B\Subset B_1$. In the
formulas below we take the rearrangement of $M$ on $B$ and that of $g$ on $2B$.
Substituting $v=|B_1|r^n$ gives, as $v\downarrow0$,
\[
 v^{1/p}M_B^*(v)\asymp(\log(1/v))^\eta,\qquad
 v^{1/p}g_{2B}^*(v)\asymp(\log(1/v))^{\eta-1/n}.
\]
Thus $g\in L^{p,s}$, since $s(\eta-1/n)<-1$ for finite $s$ and $\eta-1/n\le0$ for
$s=\infty$. Since $\eta>0$, we have $M\notin L^{p,\infty}$.

To prove sharpness of the logarithmic exponent as well, fix $\alpha<1/n-1/s$
and choose $\max\{0,\alpha\}<\eta<1/n-1/s$.
Setting $t=v$ in \eqref{logloss} and replacing the logarithmic exponent by $\alpha$ would
give a right-hand side of order
\[
 O\big(1+(\log(1/v))^\alpha\big)=o\big((\log(1/v))^\eta\big),
\]
as $v\downarrow0$, contradicting the asymptotic formula for $M_B^*$.

\emph{Sharpness for $s=n$.}
The preceding homeomorphisms cover $s>n$. For $s=n$ the exponent in
\eqref{logloss} is zero. To rule out every negative exponent, we use a family of
smooth maps supported on shrinking balls. Take
$B=B_1$, $\Omega=B_3$ and choose $\phi\in C_c^\infty(B_1;\R^n)$ equal to the
identity on $B_{1/2}$. Extend $\phi$ by zero. For $0<\rho<1$ put
\[
 f_\rho(x)=\rho^{\theta_0}\phi(x/\rho),\quad
 M_\rho=\|Df_\rho\|,\quad g_\rho=(1+K)^{1/n}M_\rho .
\]
These data satisfy \eqref{inhyp} because $|\det Df_\rho|\le M_\rho^n$. As
$M_\rho=\rho^{-n/p}\|D\phi(x/\rho)\|$, scaling gives
\[
 \int_{2B}M_\rho^n\dd x=\rho^{n\theta_0}\int_{B_1}\|D\phi\|^n\dd x,\qquad
 \|g_\rho\|_{L^{p,n}(2B)}=(1+K)^{1/n}\|D\phi\|_{L^{p,n}(B_1)} .
\]
Indeed, for $0<v<\rho^n|B_1|$,
\[
 (g_\rho)_{2B}^*(v)
 =(1+K)^{1/n}\rho^{-n/p}(\|D\phi\|)^*_{B_1}(v/\rho^n).
\]
The rearrangement vanishes for $v\ge\rho^n|B_1|$. Substituting $v=\rho^nu$ in the
Lorentz quasi-norm gives the second identity, since $v^{1/p}\rho^{-n/p}=u^{1/p}$ and $\dd v/v=\dd u/u$.
On $B_{\rho/2}$ we have $M_\rho=\rho^{-n/p}$. Thus for $t=|B_{\rho/2}|/2$,
\[
 t^{1/p}(M_\rho)^*_B(t)\ge t^{1/p}\rho^{-n/p}
 =\big(2^{-n-1}|B_1|\big)^{1/p}>0 .
\]
For any $\alpha<0$, replacing the logarithmic exponent in \eqref{logloss}
by $\alpha$ would give the upper bound
\[
 O\big(\rho^{\theta_0}+(1+\log(1/\rho))^\alpha\big)\longrightarrow0
 \qquad(\rho\downarrow0),
\]
contrary to the positive lower bound above.
\end{proof}

\smallskip
\noindent\emph{An estimate uniform in the truncation level.}
We return to the notation of Section~\ref{c6:localization}. For
Theorem~\ref{thm:local} we keep both terms in \eqref{finite} and let $L$ vary
independently of $t$. In proving \eqref{rearr} we chose $L=M_B^*(t)$
and kept only $S_L$ on the left of \eqref{finite}. The resulting bound on
$M_B^*(t)$ gives no estimate for the discarded integral, even when $g=0$.

Assume $g\in L^{p,n}(2B)$ and let $L>0$ be arbitrary. Since $g^*(v)^nv^{-Q/p}$
is integrable down to $v=0$, we can first bound $S_L$ independently of $L$ and
then use \eqref{err2} before passing to the limit.
The bound $w^*(v)\le S_L^{1/p}v^{-1/p}$ yields
\[
 \int g^nw^Q\dd x\le S_L^{Q/p}\int_0^m g^*(v)^nv^{-Q/p}\dd v
 =S_L^{Q/p}\|g\|_{L^{p,n}(2B)}^n .
\]
When $S_L>0$, division of the estimate from \eqref{finite} and \eqref{err2} by
$S_L^{Q/p}$ gives
\[
 S_L^{n/p}\le C\left[\|g\|_{L^{p,n}(2B)}^n+A_e^n+A_eS_L^{(n-1)/p}\right]
 \le C'\left[\|g\|_{L^{p,n}(2B)}^n+A_e^n\right]+\tfrac12 S_L^{n/p}.
\]
Thus $S_L^{1/p}\le C(A_e+\|g\|_{L^{p,n}(2B)})$ for every $L>0$, including the case
$S_L=0$. Substitution in \eqref{err2} bounds the right-hand side of \eqref{finite}
by $C(A_e+\|g\|_{L^{p,n}(2B)})^p$, since $n+Q=1+(p-1)=p$. Letting $L\uparrow\infty$
and applying monotone convergence and \eqref{cutbound}, we obtain
\begin{align}
 &\sup_{l>0} l^Q\int_{\{N\ge l\}}N^n\dd x
 +\int N^p\big[(\theta(Du)-\theta_0)_++D(Du)\big]\dd x\notag\\
 &\hspace{20mm}\qquad\le C_{n,K}\left[r^{n/p-1}\|Df\|_{L^n(2B)}
                   +\|g\|_{L^{p,n}(2B)}\right]^p .\label{boundN}
\end{align}

\Needspace{11\baselineskip}
\subsection{Concentration of singular values and higher integrability}\label{c6:concentration}

\begin{proof}[Proof of Theorem~\ref{thm:local}]
Set $g=0$ in \eqref{boundN}. Its first term gives the weak estimate
on $B$, where $Du=Df$. To interpret the second term we need a
pointwise calculation. At a point where $M>0$ and $M^n\le KJ_f$
we have $\theta=\theta(Df)\ge\theta_0>0$. We claim that
\begin{equation}\label{distance}
 d_K(Df)=\max\{1-s_{n-1},s_n-\theta_0\}
 \asymp_{n,K}(\theta-\theta_0)+D(Df).
\end{equation}
Since $0\le s_i\le 1$, we have $s_n\ge\prod_i s_i=\theta\ge\theta_0$. For
arbitrary matrices $A,C$ the min--max formula \cite{HJ} and the triangle
inequality give
\begin{align*}
 \sigma_j(A)
 &=\min_{\dim E=n-j+1}\ \max_{v\in E,\,|v|=1}|Av|\\
 &\qquad\le\min_{\dim E=n-j+1}\ \max_{v\in E,\,|v|=1}(|Cv|+\|A-C\|)
 =\sigma_j(C)+\|A-C\|.
\end{align*}
Interchanging $A,C$ gives $|\sigma_j(A)-\sigma_j(C)|\le\|A-C\|$. Taking $A=Df/M$
and $C\in\mathcal R_K$ with $j=n-1,n$ gives
$d_K(Df)\ge\max\{1-s_{n-1},s_n-\theta_0\}$. For the reverse inequality, since
$\det A>0$, choose $U,V\in SO(n)$ so that
$A=U\operatorname{diag}(s_1,\ldots,s_n)V^{\mathsf T}$. Then
\[
 \|A-U A_{\theta_0}V^{\mathsf T}\|
 =\max\big\{\max_{i<n}(1-s_i),s_n-\theta_0\big\}
 =\max\{1-s_{n-1},s_n-\theta_0\}.
\]

To prove comparability, note first that $\theta-\theta_0\le s_n-\theta_0$ and
$D(Df)\le1-s_{n-1}$. Conversely,
\[
 s_n-\theta_0=\theta-\theta_0+s_n\left(1-\prod_{i<n}s_i\right)
 \le\theta-\theta_0+(n-1)(1-s_{n-1}).
\]
To control $1-s_{n-1}$ we distinguish two cases.
If $\theta\ge(1+\theta_0)/2$, then $d_K\le1\le 2(\theta-\theta_0)/(1-\theta_0)$. Otherwise
\[
 \tfrac12(1-\theta_0)<1-\theta\le\sum_i(1-s_i)\le n(1-s_n),
 \qquad 1-s_{n-1}\le\frac{2n}{1-\theta_0}D(Df).
\]
This proves \eqref{distance}.

Both terms in this comparison are needed when $n\ge3$. To see this,
consider the identity matrix and
\[
 A=\operatorname{diag}(1,\ldots,1,\sqrt{\theta_0},\sqrt{\theta_0}).
\]
Here $\theta(A)=\theta_0$, $d_K(A)=1-\sqrt{\theta_0}>0$
and $D(A)=(1-\sqrt{\theta_0})^2$. At the identity we have
$D(I)=0$ and $d_K(I)=\theta(I)-\theta_0=1-\theta_0$.

Since $M=N$ on $B$, we also have
\[
 l^p|B\cap\{M>l\}|\le l^Q\int_{\{N\ge l\}}N^n\dd x .
\]
Combining this inequality with \eqref{distance} on $B\cap\{M>0\}$
in \eqref{boundN} proves \eqref{mainlocal}. In particular,
$\int_{B\cap\{d_K(Df)\ge h\}}M^{p_*}\dd x<\infty$ for every $h>0$.

Put $\Lambda=\sup_{\lambda>0}\lambda^{p_*}|B\cap\{M>\lambda\}|$. For $n<b<p_*$ and
$L>0$ the layer-cake formula gives
\begin{align}
 \int_B M^b\dd x
 = b\int_0^\infty \lambda^{b-1}|B\cap\{M>\lambda\}|\dd\lambda&\le b|B|\int_0^L\lambda^{b-1}\dd\lambda
       +b\Lambda\int_L^\infty\lambda^{b-1-p_*}\dd\lambda\notag\\
 &= |B|L^b+\frac{b\Lambda}{p_*-b}L^{b-p_*}<\infty .
 \label{c6:layer-cake}
\end{align}
The Sobolev--Poincaré inequality also gives $f\in L^b(B)$. Hence $f\in W^{1,b}_{\loc}(\Omega)$.

The weighted estimate gives a concentration statement on upper level sets of
$M$. In particular, for every fixed $h>0$,
\[
 l^{p_*}|B\cap\{M>l,\ d_K(Df)\ge h\}|
 \le h^{-1}\int_{B\cap\{M>l\}}M^{p_*}d_K(Df)\dd x
 \longrightarrow0\quad(l\to\infty).
\]
Indeed, the integrand on the right is integrable on $B$ and the sets decrease to a
null set. If $l_j\uparrow\infty$ and $l_j^{p_*}|B\cap\{M>l_j\}|\ge c>0$ for all
$j$, then
\[
 \frac{\displaystyle\int_{B\cap\{M>l_j\}} d_K(Df)\dd x}{|B\cap\{M>l_j\}|}
 \le c^{-1}\int_{B\cap\{M>l_j\}}M^{p_*}d_K(Df)\dd x
 \longrightarrow0.
\]
Along every such sequence, the mean distance of $Df/M$ from $\mathcal R_K$ on
$B\cap\{M>l_j\}$ tends to zero. The two rotations may depend on the point.

\emph{Integrability beyond $p_*$.}
Suppose $d_K(Df)\ge h$ almost everywhere on $\{M>0\}$, where
$0<h\le1$. By \eqref{mainlocal}, $h\int_B M^{p_*}\dd x<\infty$. To go beyond $p_*$
we apply the periodic estimate with exponent $p_*+\varepsilon$. We shall absorb
the resulting change in the threshold by using the following lower bound from
\eqref{distance},
\[
 (\theta(Df)-\theta_0)_++D(Df)\ge ch
 \qquad\text{on }\{M>0\}.
\]
Both positive parts in \eqref{master} are Lipschitz in the threshold, so the
change in each is $O(\varepsilon)$. Uniformity in Proposition~\ref{c5:periodic}
allows us to take $\varepsilon$ proportional to $h$ and retain
$ch-C\varepsilon\ge ch/2$ after separating the cutoff error.

Keep $u,N,e$ as in Section~\ref{c6:localization}. For
$0<\varepsilon\le1/2$ put $p_\varepsilon=p_*+\varepsilon$,
$Q_\varepsilon=p_\varepsilon-n$ and
$\theta_\varepsilon=Q_\varepsilon/p_\varepsilon$. Then
\[
 0<\theta_\varepsilon-\theta_0=\frac{n\varepsilon}{p_*p_\varepsilon}\le \varepsilon/n .
\]
Apply Proposition~\ref{c5:periodic} with $Q_\varepsilon$ in place of $Q$, set
$w=\min(N,T)$
and drop the nonnegative tail term. We use
\[
 (\theta(Du)-\theta_\varepsilon)_+\ge(\theta(Du)-\theta_0)_+-(\theta_\varepsilon-\theta_0),\qquad
 (\theta_\varepsilon-\theta(Du))_+\le(\theta_0-\theta(Du))_++\theta_\varepsilon-\theta_0 .
\]
By \eqref{c6:defect} with $g=0$ and the uniformity for
$Q_\varepsilon\in[Q,Q+1/2]$, we obtain
\begin{align}
 &\int w^{Q_\varepsilon} N^n\big[(\theta(Du)-\theta_0)_++D(Du)\big]\dd x\notag\\
 &\hspace{20mm}\qquad\le C\varepsilon\int w^{Q_\varepsilon}N^n\dd x
 +C\int w^{Q_\varepsilon}(e^n+eN^{n-1})\dd x .\label{incr}
\end{align}
Here and below $C$ depends only on $n,K$.

The lower bound for $d_K$ concerns $Df$, whereas \eqref{incr} involves $Du$. On
the support of $\nabla\chi$, $Du$ need not satisfy $\|Du\|^n\le K\det Du$, even
when $\det Du$ is positive. We therefore compare $Du/N$ with $Df/M$ on
$\{e<N/2\}$. A loss of order $e/N$ in the bracket on the left of \eqref{incr} is
admissible, since multiplication by $w^{Q_\varepsilon}N^n$ gives precisely the
mixed error $w^{Q_\varepsilon}eN^{n-1}$ already present on the right.

On $\{N>0,\ e<N/2\}$ put $A=\chi Df$. Since $\|A\|\ge N-e>N/2$, we have $\chi>0$, $M>0$ and
\[
 \left\|\frac{Du}{N}-\frac{Df}{M}\right\|
 =\left\|\frac{Du}{N}-\frac{A}{\|A\|}\right\|
 \le \frac{\|Du-A\|+|N-\|A\||}{N}\le\frac{2e}{N}.
\]
If $\|U\|=\|V\|=1$, subtracting one column at a time and using the singular value bounds gives
\begin{align*}
 |\det U-\det V|&\le n\|U-V\|,\\
 |D(U)-D(V)|&\le|\sigma_{n-1}(U)-\sigma_{n-1}(V)|+
 |\sigma_n(U)-\sigma_n(V)|\le2\|U-V\|.
\end{align*}
Take $U=Du/N$ and $V=Df/M$. Since $|a_+-b_+|\le |a-b|$, \eqref{distance} gives
\[
 (\theta(Du)-\theta_0)_++D(Du)
 \ge c\,d_K(Df)-C e/N\ge ch-C e/N.
\]
If $e\ge N/2>0$, choosing $C\ge2c$ gives $ch-Ce/N\le0$ since $h\le1$.
In particular, $N=e$ whenever $N>0$ and $\chi Df=0$. Thus the lower bound
holds on $\{N>0\}$.

Multiply by $w^{Q_\varepsilon}N^n$, integrate and use \eqref{incr} to get
\[
 (ch-C\varepsilon)\int w^{Q_\varepsilon}N^n\dd x
 \le C\int w^{Q_\varepsilon}(e^n+eN^{n-1})\dd x.
\]
Take $\varepsilon=c'_{n,K}h$ with $0<c'_{n,K}\le\min\{1/2,c/(2C)\}$.
Then $ch-C\varepsilon\ge ch/2$, so $w\le N$ and $n+Q_\varepsilon=p_\varepsilon$
give
\[
 h\int w^{Q_\varepsilon}N^n\dd x
 \le C\int w^{Q_\varepsilon}(e^n+eN^{n-1})\dd x
 \le C\int e(e+N)^{p_\varepsilon-1}\dd x.
\]
The right-hand side involves $N$ only to the power $p_\varepsilon-1<p_*$, since
$\varepsilon\le1/2$. Choose $p_\varepsilon-1<s<p_*$. As $e$ belongs to every
finite $L^q$ space by Section~\ref{c6:localization}, it suffices to show that
$N\in L^s$. Using $N=0$ off $2B$ and the weak $L^{p_*}$ estimate in
\eqref{boundN}, we obtain
\[
 \int N^s\dd x
 \le m+s\left(\sup_{l>0}l^Q\int_{\{N\ge l\}}N^n\dd x\right)
 \int_1^\infty l^{s-p_*-1}\dd l<\infty .
\]
The integrability of $e$ and Hölder's inequality now yield
\[
 \int e(e+N)^{p_\varepsilon-1}\dd x
 \le\|e\|_{L^{s/(s-p_\varepsilon+1)}}\|e+N\|_{L^s}^{p_\varepsilon-1}<\infty .
\]
This bound is independent of $T$. Letting $T\uparrow\infty$ and using monotone
convergence gives $h\int_B M^{p_\varepsilon}\dd x\le h\int N^{p_\varepsilon}\dd
x<\infty$, proving \eqref{extra}.

\emph{Sharpness of the gain and of the weight.}
To bound the gain from above, vary the exponent of the radial stretch.
For $0<h<(1-\theta_0)/2$, consider $f_h(x)=|x|^{\theta_0+h-1}x$ on $B_1$. Its
normalized singular values are $1,\ldots,1,\theta_0+h$. Hence $\|Df_h\|^n\le K\det
Df_h$ and $d_K(Df_h)=h$ almost everywhere. For $b>0$,
\[
 \int_{B_1}\|Df_h\|^b\dd x
 =|\mathbb S^{n-1}|\int_0^1r^{n-1-b(1-\theta_0-h)}\dd r<\infty
 \quad\Longleftrightarrow\quad b(1-\theta_0-h)<n .
\]
Thus the critical exponent for strong integrability of $Df_h$ is
\[
 \frac n{1-\theta_0-h}
 =p_*+\frac{nh}{(1-\theta_0)(1-\theta_0-h)} .
\]
Consequently no uniform gain can exceed $C_{n,K}h$ as $h\downarrow0$.

To test the power of $d_K$ in \eqref{mainlocal}, we let the
normalized radial derivative approach $\theta_0$ logarithmically
at the origin. We take $a^0=1$ for all $a\ge0$.
Fix $0\le b<1$ and choose $0<\eta<(1-b)/p_*$. Write $r=|x|$ and
$L=A+\log(1/r)$
on $0<r<1$. Set
\[
 f(x)=r^{\theta_0-1}L^{-\eta}x.
\]
For $A$ sufficiently large the ratio of the radial to the tangential derivative is
$\gamma=\theta_0+\eta/L<1$. The radial profile increases strictly. The map is a
homeomorphism onto its image, with $M=r^{\theta_0-1}L^{-\eta}$,
$\theta=\gamma\ge\theta_0$ and $d_K(Df)=\eta/L$. Since $p_*(1-\theta_0)=n$, for
every $0<r_0<1$,
\[
 \int_{B_{r_0}} M^{p_*}d_K(Df)^b\dd x
 =|\mathbb S^{n-1}|\eta^b
 \int_{A+\log(1/r_0)}^\infty L^{-\eta p_*-b}\dd L=\infty .
\]
The map is in $W^{1,n}$ by the same integration by parts as for
\eqref{c6:logexample}. Hence the first power of $d_K$ in \eqref{mainlocal} cannot
be decreased.
\end{proof}

\smallskip
\noindent\textit{The penultimate singular value.}
In the preceding example $s_{n-1}=1$ everywhere off the origin.
By \eqref{mainlocal} and \eqref{distance}, $M^{p_*}(1-s_{n-1})$ is locally
integrable, with the product set equal to zero where $M=0$. For $n\ge3$ we show
that the power of $1-s_{n-1}$ cannot be decreased. For the preceding radial map the normalized
derivative acts as the identity on every tangent plane to a centered sphere. To
reduce $s_{n-1}$, we compress in the $e_1$ direction, which is tangent to the
centered spheres along the equator $x_1=0$. Keep $b,\eta,r,L,\gamma$ as above and
put
\[
 \varepsilon=\eta/4,\qquad P=e_1e_1^{\mathsf T},\qquad
 \beta=\varepsilon/L,\qquad B=I-\beta P,\qquad
 f(x)=r^{\theta_0-1}L^{-\eta}Bx .
\]

The difference $\gamma-\theta_0=\eta/L$
leaves room for a compression of size $\beta=\eta/(4L)$.
The variation of this compression with $r$ contributes at most
$\beta/L=\eta/(4L^2)$ to the derivative after the common radial
factor has been removed.

We write $B=B(r)$ to emphasize its dependence on $r$. Each sphere is mapped to a
concentric ellipsoid with semiaxes $r^{\theta_0}L^{-\eta}(1-\beta)$ and
$r^{\theta_0}L^{-\eta}$. The derivatives of the logarithms of the two semiaxes
with respect to $\log r$ are $\gamma-\beta/[L(1-\beta)]$ and $\gamma$,
respectively. Both are positive for $A$
large, so the ellipsoids are strictly nested. The map is continuous and injective
on the closed ball and hence a homeomorphism onto its image.

Let $\omega=x/r$. Since $\mathrm d\beta/\mathrm d\log r=\beta/L$, differentiation gives
\[
 U=\frac{Df}{r^{\theta_0-1} L^{-\eta}}
   =B[I+(\gamma-1)\omega\omega^{\mathsf T}]
      -\frac{\beta}{L}P\omega\omega^{\mathsf T}.
\]
Factor out $B$ on the left. Since $B^{-1}P=P/(1-\beta)$,
$\det(I+uv^{\mathsf T})=1+v^{\mathsf T}u$ and $L\ge1$, we get
\begin{align*}
 \det U&=(1-\beta)\left(1+(\gamma-1)|\omega|^2
                   -\frac{\beta}{L(1-\beta)}\omega_1^2\right)\\
 &=(1-\beta)\gamma-\frac{\beta}{L}\omega_1^2
 \ge \theta_0+\frac{\eta}L-2\beta=\theta_0+\frac{\eta}{2L}.
\end{align*}
The matrix $U$ fixes $\operatorname{span}\{\omega,e_1\}^\perp$ pointwise, and
both factors of its first term have norm one. Hence $1\le\|U\|\le1+\beta/L$.
Choose $A$ large enough that $\beta/L\le1$ and $L\ge(2^n-1)/2$. Then
\[
 \theta_0\|U\|^n\le\theta_0(1+\beta/L)^n
 \le \theta_0+(2^n-1)\frac{\eta}{4L^2}
 \le\theta_0+\frac{\eta}{2L}\le\det U .
\]
The derivative belongs to $L^n$, and the boundary term at the origin
vanishes as in \eqref{c6:logexample}.

To see the effect on the singular values, first take $\omega=e_2$.
Then $P\omega=0$ and
\[
 U=\operatorname{diag}(1-\beta,\gamma,1,\ldots,1).
\]
For $A$ large we have $\gamma<1-\beta<1$. Since $n\ge3$, at
least one singular value is still equal to one, so $\|U\|=1$
and $1-s_{n-1}=\beta$. A single direction does not suffice for the integral
estimate. We next prove $1-s_{n-1}\ge\beta/16$ on the fixed cone
$|\omega_1|\le1/2$. We estimate the two singular values on the plane spanned by
$\omega$ and $e_1$.

On the cone $|\omega_1|\le1/2$, let
$\tau=(e_1-\omega_1\omega)/\sqrt{1-\omega_1^2}$. For a unit vector
$v=c\omega+d\tau$ in the invariant plane $\operatorname{span}\{\omega,e_1\}$,
write $U_0=B[I+(\gamma-1)\omega\omega^{\mathsf T}]$. Then
\[
 1-|U_0v|^2=(1-\gamma^2)c^2
 +(2\beta-\beta^2)\big(\gamma\omega_1c+\sqrt{1-\omega_1^2}\,d\big)^2.
\]
Increase $A$ so that $1-\gamma^2\ge\beta$ and $L\ge16$. If $|c|\ge1/2$, the first
term is at least $\beta/4$. Otherwise $|d|>\sqrt3/2$ and the modulus inside the
square is at least $3/4-1/4=1/2$, giving the same bound for the second term. Thus
\[
 |Uv|\le\sqrt{1-\beta/4}+\beta/L\le1-\beta/16 .
\]
The orthogonal complement is fixed pointwise. Thus $\|U\|=1$ on the cone and
$1-s_{n-1}\ge\beta/16$. The cone has positive angular measure, so
\[
 \int_{B_{r_0}}M^{p_*}(1-s_{n-1})^b\dd x
 \ge c_{n,b,\eta}\int_{A+\log(1/r_0)}^\infty L^{-\eta p_*-b}\dd L
 =\infty .
\]
For the first power, local integrability follows from $1-s_{n-1}\le d_K$ and
\eqref{mainlocal}.

\Needspace{11\baselineskip}
\hypertarget{proofconj}{}%
\begin{proof}[Proof of the conjecture in the introduction]
Let $n\ge3$, $K>1$ and let $f\colon\Omega\to\Omega'$ be
quasiconformal with $K_O(f)\le K$. We first obtain a reverse
Hölder inequality on balls. Fix $n<b<p_*$ and $2B\Subset\Omega$. To choose the
splitting level $L$ in terms of the weak endpoint bound of
Theorem~\ref{thm:local}, recall the layer-cake estimate \eqref{c6:layer-cake}.
We have
\[
 \Lambda=\sup_{\lambda>0}\lambda^{p_*}|B\cap\{M>\lambda\}|<\infty,\qquad
 \int_B M^b\dd x\le |B|L^b+\frac{b\Lambda}{p_*-b}L^{b-p_*}
 \quad(L>0).
\]
If $\Lambda=0$, then $M=0$ almost everywhere on $B$. Otherwise take
$L=(\Lambda/|B|)^{1/p_*}$. Since $\Lambda=|B|L^{p_*}$,
\[
 \frac1{|B|}\int_B M^b\dd x\le
 \left(1+\frac b{p_*-b}\right)L^b
 =\frac{p_*}{p_*-b}\left(\frac{\Lambda}{|B|}\right)^{b/p_*}.
\]
Using \eqref{mainlocal} and $|2B|=2^n|B|=2^n|B_1|r^n$, we obtain
\[
 \left(\frac1{|B|}\int_B M^b\dd x\right)^{1/b}
 \le C_{n,K}\left(\frac{p_*}{p_*-b}\right)^{1/b}
 \left(\frac1{|2B|}\int_{2B} M^n\dd x\right)^{1/n}.
\]

Let $P$ be a cube of side length $\ell$ whose concentric
double $2P$ satisfies $2P\Subset\Omega$. Put $N_0=\lceil4\sqrt n\rceil$
and divide $P$ into $N_0^n$ congruent subcubes. At the center of each
subcube draw a ball $\mathcal B_j$ of radius $\ell/6$. Since the distance from
the center to a vertex is $\sqrt n\,\ell/(2N_0)\le\ell/8<\ell/6$,
these balls cover $P$. Also $2\mathcal B_j\subset 2P$ since $\ell/3<\ell/2$.
Using
\[
 \frac{|\mathcal B_j|}{|P|}=\frac{|B(0,1)|}{6^n},\qquad
 \frac{|2P|}{|2\mathcal B_j|}=\frac{6^n}{|B(0,1)|},
\]
and the reverse Hölder inequality on each ball, we obtain
\begin{align*}
 \left(\frac1{|P|}\int_P M^b\dd x\right)^{1/b}
 &\le \left(\sum_{j=1}^{N_0^n}\frac{|\mathcal B_j|}{|P|}\right)^{1/b}
 \max_j\left(\frac1{|\mathcal B_j|}\int_{\mathcal B_j}M^b\dd x\right)^{1/b}\\
 &\le C_{n,K}\left(\frac{p_*}{p_*-b}\right)^{1/b}
 \left(\frac1{|2P|}\int_{2P}M^n\dd x\right)^{1/n}.
\end{align*}
Here $C_{n,K}$ is independent of $b$ since $b>n$ and the sum in the first
line depends only on $n$.

The estimate on cubes requires only $2P\Subset\Omega$. The first geometric
condition in the introduction implies this inclusion, since each point of
$\overline{2P}$ lies within $\operatorname{diam}P/2$ of $P$. In particular, the
estimate holds for all cubes satisfying both conditions in \cite[(1.2)]{CGT}.
Since $n<b<p_*$ was arbitrary, $p_O^{\mathrm{RH}}(n,K)\ge p_*$.

To pass from the reverse Hölder inequality in the definition of
$p_O^{\mathrm{RH}}$ to local Sobolev integrability, we cover compact subsets by
cubes satisfying both geometric conditions. Fix
$x\in\Omega$ and let cubes $P$ centered at $x$ shrink to $x$.
By continuity of $f$, both $\operatorname{diam}P$ and $\operatorname{diam}f(2P)$
tend to zero, whereas the distances from $P$ and $f(2P)$ to the respective
boundaries stay bounded away from zero. Thus finitely many cubes satisfying
both conditions cover any given compact subset of $\Omega$. Applying the
reverse Hölder inequality on each cube and using local boundedness of $f$ gives
local Sobolev integrability with the same exponent. Hence
$p_O^{\mathrm{RH}}(n,K)\le p_O^{\mathrm{Sob}}(n,K)$.

The radial stretch $f_0$ in the introduction is a
quasiconformal self-map of $B_1$ with $K_O(f_0)=K$. For $b\ge p_*$ and
$0<\epsilon<1$ we have
\[
 \int_{B(0,\epsilon)}\|Df_0\|^b\dd x
 =n|B(0,1)|\int_0^\epsilon r^{n-1-nb/p_*}\dd r=\infty .
\]
Consequently,
\[
 p_*\le p_O^{\mathrm{RH}}(n,K)\le p_O^{\mathrm{Sob}}(n,K)\le p_*.
\]
If $K_O(f)\le1$, then for every finite $b>n$ we can take $K'=1+n/b$.
We have $K_O(f)\le K'$ and $nK'/(K'-1)=b+n>b$. Hence both suprema
are infinite for $K=1$.
\end{proof}

\Needspace{12\baselineskip}

\section{Burkholder integrals and extremal distributions}\label{sec:extremal}
The affine boundary values determine the means of the minors and hence the mixed
integrals in \eqref{nullmulti}. We compare the spatial mean of $\mathcal I_q(A,W)$
with its value for the affine map. By \eqref{meanvar}, subtracting this mean from
the affine value gives the integral of a nonnegative function of $t$ against
$t^q\dd\log t$. On the right-hand side of \eqref{meanvar}, the only factor that depends on
$p=n+q$ is $t^q$. This yields one of the
two equality conditions needed for Theorem~\ref{thm:mom}.
\Needspace{6\baselineskip}
\subsection{Affine data of radial type}\label{c7:affine}
The affine map attains equality in the pointwise comparison \eqref{allpt} for the
radial family $W^0$ of Section~\ref{sec:reduction}. For a periodic perturbation
we preserve the mean of the reference family by
prescribing $W_t$ up to level one and using the projection above that level.
Lemma~\ref{c2:mixed-lemma} then determines the mixed integrals.

Fix $q>0$ and set $p=n+q$. For $0\le a\le1$ write
$A_{\rm b}=A_a=\operatorname{diag}(1,\ldots,1,a)$. The reference family for
these affine boundary data is
\[
 W_t^0=\begin{cases}
 t^k I,&0<t\le1,\\
 X(A_{\rm b}),&t>1.
 \end{cases}
 \qquad R_t^0=X(A_{\rm b})-W_t^0 .
\]
Since $\|A_{\rm b}\|=1$ and $D(A_{\rm b})=0$, the right-hand side
of \eqref{allpt} reduces to $b_n(q)(a-q/p)$. We first check that
$W^0$ attains this value,
\begin{equation}\label{c7:reference}
 \mathcal I_q(A_{\rm b},W^0)=b_n(q)(a-q/p)
   =\frac np b_n(q)\mathcal B_p(A_{\rm b}).
\end{equation}
For $n=2k+1\ge5$, \eqref{c7:reference} follows from \eqref{reference} with
$\theta=a$. For even $n$ and for $n=3$ we recall the calculation of the affine value for
$a\in[0,1]$. In the formula for $H_t$ in Section~\ref{sub:single} we write
$\ell$ for the exponent to distinguish it from the boundary parameter $a$. Thus
$\ell=k$ for even $n$ and $\ell=2$ for $n=3$. We first verify that
$a-P_t(A_{\rm b},W_t^0)=H_t(A_{\rm b})$. For $t>1$ we have $P_t(A_{\rm b},W_t^0)=a$. If
$n=2k$, exactly one of each pair of complementary index sets
contains the last index, so $X(A_{\rm b})+Y(A_{\rm b})=(1+a)I$. In dimension three
$\cof(tI)=t^2I$ and $\tr A_{\rm b}=2+a$. Thus for $0<t\le1$,
\[
 P_t(A_{\rm b},W_t^0)=
 \begin{cases}
 t^k(1+a)-t^{2k},&n=2k,\\
 \tfrac12\big[t^2(2+a)-t^3+t^2(2+a-3t)\big]
     =t^2(2+a)-2t^3,&n=3 .
 \end{cases}
\]
In particular $P_1(A_{\rm b},I)=a$. In either case $a-P_t(A_{\rm b},W_t^0)=H_t(A_{\rm b})$.
Integrating, we obtain
\[
 \int_0^1 H_t(A_{\rm b})t^{q-1}\dd t
 =a\left(\frac1q-\frac1{q+\ell}\right)
 -\frac\ell{n-\ell}\left(\frac1{q+\ell}-\frac1{q+n}\right)
 =\frac\ell{q(q+\ell)}\left(a-\frac qp\right),
\]
which proves \eqref{c7:reference}.

The transition at $t=\|A_{\rm b}\|=1$ is dictated by the prescribed mean. When
$a<1$, the projection is already available at some levels below one. Indeed,
counting the $k$-element index sets containing the last index gives
\[
 |X(A_{\rm b})|^2
 =\frac{\binom{n-1}{k}+a^2\binom{n-1}{k-1}}{\binom nk}
 =\frac{n-k+ka^2}{n}.
\]
Thus for $a<1$ and $|X(A_{\rm b})|^{1/k}<t<1$, the projection with background
$X(A_{\rm b})$ would have mean $X(A_{\rm b})$, whereas the prescribed mean is
$t^k I$.

Consider now a periodic perturbation $A=A_{\rm b}+Du$, where
$u\in W^{1,p}(\T^n;\R^n)$, and write $M=\|A\|$, $J=\det A$.
We choose the truncations so that $\langle W_t\rangle=W_t^0$
at every level. For $0<t\le1$ simply take $W_t=W_t^0=t^kI$.
For $t>1$ the constant $C=X(A_{\rm b})$ satisfies $|C|\le1<t^k$,
so we can take the projected field $W_t=C+\mathrm dw_t$ of
Section~\ref{sec:minors}. Write $R_t=X(A)-W_t$.
For $0<t\le1$ we use the constant value of $W_t$ and \eqref{c2:means}. For
$t>1$ we use \eqref{psign}. Together these give
\begin{equation}\label{c7:mean-residual}
 \langle W_t\rangle=W_t^0,\qquad
 \langle R_t\rangle=R_t^0,\qquad
 \langle W_t:R_t\rangle=
 \begin{cases}
 W_t^0:R_t^0,&0<t\le1,\\
 S(t),&t>1.
 \end{cases}
\end{equation}
Here $S(t)=\langle W_t:R_t\rangle\ge0$ for $t>1$, with the normalized
inner product. For a fixed perturbation $u$, the same $W_t$ and $S(t)$ serve for
every $p>n$ for which $u\in W^{1,p}$.

\begin{lemma}\label{c7:average}
The integrands defining $\mathcal I_q(A,W)$ are absolutely integrable in
space and scale, and
\begin{equation}\label{meanvar}
 \mathcal I_q(A_{\rm b},W^0)-\langle\mathcal I_q(A,W)\rangle
 =\int_1^\infty t^q\omega_n(t)S(t)\dd\log t ,
 \qquad
 \omega_n(t)=
 \begin{cases}
 1,&n=2k,\\
 3t/2,&n=3,\\
 t,&n=2k+1\ge5 .
 \end{cases}
\end{equation}

The identity \eqref{meanvar} requires no sign condition on $J$. If $n$ is even,
or if $n$ is odd and $J\ge0$ almost everywhere, the family $W$ also satisfies
the pointwise inequality \eqref{allpt} almost everywhere.
\end{lemma}

\begin{proof}
We first prove \eqref{meanvar} with a finite upper cutoff, then pass to the
limit and establish the pointwise comparison.

For $T>1$ put
\[
 R_t^{(T)}=R_t\one_{\{t<T\}},\qquad W_t^{(T)}=X(A)-R_t^{(T)},\qquad
 S_T(t)=S(t)\one_{\{1<t<T\}}\quad(t>1).
\]
For the spatial average we use one value of $T$ on the whole torus. The pairing
identities remain valid even though $W_t^{(T)}=X(A)$ for $t\ge T$ may violate
$|W_t^{(T)}|\le t^k$ where $M>T$. For the pointwise comparison we first fix $x$
and then take $T>\max\{1,M(x)\}$ to ensure admissibility at that point.

For $t\ge T$ we have $\langle W_t^{(T)}\rangle=\langle X(A)\rangle=C=W_t^0$
and $R_t^{(T)}=R_t^0=0$. Thus \eqref{c7:mean-residual} holds for the truncated
family with $S_T$ in place of $S$. For $t<T$ we have $|W_t|\le T^k$ and
$|R_t|\le M^k+T^k$. For fixed $T$, each single-scale integrand, apart from the factor $t^q$, is
bounded by $C_{n,q}(M^n+T^n)$. If $n=2k+1\ge5$ and $0<t<s<T$, then
\[
 |R_t:T_A R_s|\le M(M^k+T^k)^2\le C_n(M^n+T^n),
 \qquad
 \int_t^T c(\log(s/t))\dd\log s\le1 .
\]
Since $\int_0^Tt^q\dd\log t=T^q/q$ and $M\in L^n$, Fubini's theorem applies.
For $0<t,s<T$, \eqref{nullmulti} and \eqref{c7:mean-residual} give
\[
 \langle R_t:Y(A)\rangle=R_t^0:Y(A_{\rm b}).
\]
In odd dimensions we also have
\[
 \langle R_t:T_A R_s\rangle=R_t^0:T_{A_{\rm b}}R_s^0.
\]
For $n=2k+1\ge5$, the second identity with $s=t$ accounts for the term with
coefficient $d(q)/2$, while $t<s$ gives the mixed term with kernel $c$. The
first identity accounts for the term with coefficient $m(q)$. Thus these three
terms agree after averaging with their affine values. The remaining term is
$-tR_t:W_t$, and \eqref{c7:mean-residual} gives
\[
 -tR_t^0:W_t^0+t\langle R_t:W_t\rangle
 =\begin{cases}0,&0<t\le1,\\ tS(t),&1<t<T.\end{cases}
\]
In even dimensions $J-P_t=R_t:Y(A)-W_t:R_t$. The difference
between the reference value and the spatial mean is therefore zero
for $0<t\le1$ and $S(t)$ for $1<t<T$.

In dimension three we polarize the determinant as in Lemma~\ref{c3:lemma}, now
retaining the constant part $W_t^0$. We write $B:_{\F}C=\tr(B^{\mathsf
T}C)=3(B:C)$. For $0<t<T$ we have
$W_t=W_t^0+Dw_t$, with $w_t=0$ for $0<t\le1$. Since $w_t\in H^1(\T^3)$,
Sobolev embedding gives $w_t\in L^3$, and the bound on $Dw_t$ gives $w_t\in W^{1,3}$.
Apply \eqref{c2:means} to $W_t+sA=W_t^0+sA_{\rm b}+D(w_t+su)$ for $s\in\R$ to obtain
\[
 \langle\det(W_t+sA)\rangle=\det(W_t^0+sA_{\rm b}).
\]
Expanding by columns gives $A:_{\F}\cof W_t$ as the coefficient of $s$ in
$\det(W_t+sA)$. Comparing the constant and linear coefficients yields
\[
 \langle\det W_t\rangle=\det W_t^0,\qquad
 \langle A:_{\F}\cof W_t\rangle=A_{\rm b}:_{\F}\cof W_t^0.
\]
The coefficient $t/2$ in \eqref{c3:poly} becomes $3t/2$ when we return to the
normalized product, since $W_t:_{\F}R_t=3(W_t:R_t)$. Using $\langle
J\rangle=\det A_{\rm b}$, we obtain for $0<t<T$
\begin{align*}
 \det A_{\rm b}-P_t(A_{\rm b},W_t^0)-\langle J-P_t(A,W_t)\rangle
 &=\frac{3t}{2}\big(\langle W_t:R_t\rangle-W_t^0:R_t^0\big)\\
 &=\begin{cases}0,&0<t\le1,\\ 3tS(t)/2,&1<t<T.\end{cases}
\end{align*}
In all three cases integration against $t^q\dd\log t$ gives the truncated form
of \eqref{meanvar}.
\[
 \mathcal I_q(A_{\rm b},W^0)-\langle\mathcal I_q(A,W^{(T)})\rangle
 =\int_1^T t^q\omega_n(t)S(t)\dd\log t .
\]

We next justify passage to the limit as $T\to\infty$.
For the untruncated family let $I_t=\one_{\{R_t\ne0\}}$. The argument leading
to \eqref{c5:mass} bounds $t^n\int I_t\dd x$ by the full
$n$th moment. To integrate against $t^q\dd\log t$ at infinity we need a bound
by the tail $\int_{\{M\ge t/2\}}M^n\dd x$ instead. The projection is
subject to a global differential constraint, so $M(x)<t/2$ need not imply
$R_t(x)=0$. Where $M<t/2$ and $R_t\ne0$, we have $|W_t|=t^k$ and
$|X(A)|\le(t/2)^k$. Thus $W_t:R_t$ is negative there, while its spatial mean is
nonnegative for $t>1$. The integral over $\{M\ge t/2\}$ must compensate for this
contribution.

For $t>1$ on the set where $M<t/2$ and $I_t=1$, \eqref{contact} gives
\[
 -W_t:R_t=|W_t|^2-W_t:X(A)\ge (1-2^{-k})t^{2k}.
\]
On $M\ge t/2$ use $W_t:R_t\le t^k M^k$. Since $S(t)\ge0$,
\[
 (1-2^{-k})\int_{\{M<t/2\}}t^{2k}I_t\dd x
 \le\int_{\{M\ge t/2\}}W_t:R_t\dd x
 \le\int_{\{M\ge t/2\}}t^kM^k\dd x .
\]
Multiplying by $t^{n-2k}$ and using $t\le2M$ on the right gives
\begin{align*}
 (1-2^{-k})\int_{\{M<t/2\}} t^n I_t\dd x
 &\le \int_{\{M\ge t/2\}}t^{n-k}M^k\dd x
 \le 2^{n-k}\int_{\{M\ge t/2\}}M^n\dd x .
\end{align*}
Since $t^n I_t\le2^nM^n$ on $M\ge t/2$,
\[
 \int_{\T^n}t^nI_t\dd x\le
 \left(2^n+\frac{2^{n-k}}{1-2^{-k}}\right)\int_{\{M\ge t/2\}}M^n\dd x .
\]
After multiplying by $t^q$ and integrating over $t>1$, we apply Tonelli's
theorem. The inner integral is over $1<t\le2M$. Enlarging this interval and using
$\int_0^{2M}t^q\dd\log t=(2M)^q/q$, we obtain
\begin{equation}\label{c7:tail}
 \int_{\T^n}\int_1^\infty t^{n+q}I_t\dd\log t\dd x
 \le C_n\int_{\T^n} M^n\int_0^{2M} t^q\dd\log t\dd x
 \le C_{n,q}\int_{\T^n}M^{n+q}\dd x<\infty.
\end{equation}

Let $U_t=(M^n+t^n)I_t$. For $0<t\le\max\{1,M\}$ we use the bound
\[
 \int_0^{\max(1,M)} t^q U_t\dd\log t\le C_{n,q}(1+M^{n+q}).
\]
At all other scales $U_t\le2t^n I_t$, so \eqref{c7:tail} gives integrability of
$t^qU_t$ with respect to $\dd x\,\dd\log t$. The single integrands without $t^q$
are bounded by $C_{n,q}U_t$. For even $n$ and for $n=3$ we estimate $J-P_t$ as
a single expression, using
its vanishing when $R_t=0$. This gives the factor $I_t$ in $U_t$. In higher odd
dimensions,
\[
 |R_t:T_A R_s|
 \le \tfrac M2(|R_t|^2+|R_s|^2)
 \le C_n(U_t+U_s).
\]
Indeed, $M|R_t|^2\le 2M(M^{2k}+t^{2k})I_t$ and $2k+1=n$. On $0<t<s$ we integrate
first in $s$ for the term containing $U_t$ and first in $t$ for the term
containing $U_s$. This gives
\begin{align*}
 \int_t^\infty c(\log(s/t))\dd\log s&=1,\\
 \int_0^s t^q c(\log(s/t))\dd\log t
 &=s^q\int_0^\infty e^{-qv}c(v)\dd v\le s^q .
\end{align*}
Truncation multiplies the single integrands by $\one_{\{t<T\}}$ and the mixed
integrand by $\one_{\{s<T\}}$, since $t<s$. The preceding integrable bounds are
independent of $T$. In the truncated form of \eqref{meanvar}, dominated
convergence in space and scale applies to $\langle\mathcal
I_q(A,W^{(T)})\rangle$. Since $S(t)\ge0$, monotone convergence gives the full
integral of $t^q\omega_n(t)S(t)$ on the right. This proves \eqref{meanvar}.

It remains to justify the pointwise comparison for $W$. By Fubini's
theorem, at almost every point the majorants are integrable in the
scale variables and \eqref{contact} holds at almost every scale.
Fix such a point, requiring also $J\ge0$ when $n$ is odd. Dominated convergence
in the scale variables gives
\[
 \lim_{T\to\infty}\mathcal I_q(A,W^{(T)})=\mathcal I_q(A,W).
\]
For $T>\max(1,M)$ and $t\ge T$ we have $W_t^{(T)}=X(A)$ and
$|X(A)|\le M^k\le t^k$. Thus $W^{(T)}$ is admissible at this point. Apply
\eqref{allpt} and let $T\uparrow\infty$.
\end{proof}

\begin{proof}[Proof of Theorem~\ref{thm:burk}]
First consider $A=A_{\rm b}+Du$ on the torus, assuming $\det A\ge0$
almost everywhere in odd dimensions. Since
$M^p(\theta(A)-q/p)=(n/p)\mathcal B_p(A)$, the pointwise comparison
in Lemma~\ref{c7:average}, followed by \eqref{meanvar}
and \eqref{c7:reference}, gives
\begin{align}
 \frac np b_n(q)\langle\mathcal B_p(A)\rangle+c_{n,q}\langle M^pD(A)\rangle
 &\le \langle\mathcal I_q(A,W)\rangle\le \frac np b_n(q)\mathcal B_p(A_{\rm b}).\label{c7:chain}
\end{align}
After multiplication by $p/(nb_n(q))$, the coefficient of $\langle
M^pD(A)\rangle$ is $pc_{n,q}/(nb_n(q))$. We use this coefficient as the
constant in \eqref{qb}. By Proposition~\ref{prop:comparison} and the continuity
and positivity of $b_n$, this coefficient is bounded away from zero as $p=n+q$
ranges over any compact subinterval of $(n,\infty)$.

Take an open cube $y_0+(0,r)^n$ containing $\overline\Omega$ and extend $f-A_{\rm
b}x$ by zero
into the cube. By the definition of $W^{1,p}_0$ there are smooth approximants
compactly supported in $\Omega$. Their zero extensions preserve the $W^{1,p}$
norm, so the extension belongs to $W^{1,p}$, with gradient zero almost everywhere
off $\Omega$. It vanishes near the boundary of the cube and can be periodized to
give $u$. As in Section~\ref{c6:localization}, put $u_r(y)=r^{-1}u(y_0+ry)$.
Then $A_{\rm b}+Du_r(y)=A(y_0+ry)$, so the averages in \eqref{c7:chain} on the
unit torus equal the corresponding averages over the cube. In odd dimensions
$\det A\ge0$ almost everywhere on the cube. Indeed, $\det A=J_f$ in $\Omega$
and $\det A=\det A_{\rm b}=a\ge0$ outside $\Omega$, up to null sets.
In the cube outside $\Omega$ we have $A=A_{\rm b}$ and $D(A_{\rm b})=0$.
Multiplying the averages in \eqref{c7:chain} by the volume of the cube and
canceling the constant terms outside $\Omega$ proves \eqref{qb}. Affine maps
attain equality.

For data $\ell U A_aV^{\mathsf T}x+b$, with $\ell>0$ and $U,V\in SO(n)$, apply the
result to $\ell^{-1}U^{\mathsf T}(f(Vy)-b)$ on $V^{\mathsf T}\Omega$. Rotations
preserve singular values, determinants and volume. Returning to $f$ multiplies the
integral by $\ell^p$, since $\mathcal B_p$ is homogeneous of degree $p$ and $D$ is
invariant under positive rescaling.
\end{proof}

\Needspace{11\baselineskip}
\subsection{Sharp moments and extremal distributions for identity data}\label{c7:moments}

\begin{proof}[Proof of Theorem~\ref{thm:mom}]
We first prove \eqref{mom}. To apply \eqref{c7:chain} for $n<p<p_*$, we extend
$f$ by the identity and use Theorem~\ref{thm:local} to obtain $W^{1,p}$
regularity on a larger cube. This requires no regularity of $\partial\Omega$.
Let $K>1$, $\theta_0=1/K$ and $p_*=n/(1-\theta_0)$.
Extend $f-\mathrm{id}\in W^{1,n}_0(\Omega;\R^n)$ by zero to $\R^n$
and call the extension $u$.
Approximation by compactly supported smooth maps gives $u\in W^{1,n}(\R^n;\R^n)$
and $Du=0$ almost everywhere in $\R^n\setminus\Omega$. Thus $F=\mathrm{id}+u$
satisfies
\[
 F\in W^{1,n}_{\loc}(\R^n;\R^n),\qquad
 \|DF\|^n\le K\det DF\quad\text{a.e. in }\R^n .
\]
Choose an open cube $Q_0$ containing $\overline\Omega$. Apply
Theorem~\ref{thm:local} on a ball containing $\overline{Q_0}$ to obtain $DF\in
L^{p_*,\infty}(Q_0)$. If $n<p<p_*$, then
\[
 \int_{Q_0}\|DF\|^p\dd x
 \le |Q_0|+Cp\int_1^\infty l^{p-p_*-1}\dd l<\infty .
\]
Since $Du=DF-I$, we have $Du\in L^p(Q_0)$. The Sobolev embedding on the cube
gives $u\in L^p(Q_0)$. As $u$ vanishes near the boundary of $Q_0$, its periodic
extension belongs to
$W^{1,p}$ on the torus. After rescaling as in the proof of
Theorem~\ref{thm:burk}, we may apply \eqref{c7:chain}. In the rest of the proof
$\langle\cdot\rangle$ denotes the average over $Q_0$.

Set $A_{\rm b}=I$ in \eqref{c7:chain}, use $\mathcal B_p(I)=1$ and cancel the
constant terms on $Q_0\setminus\Omega$. Write $M=\|Df\|$ on $\Omega$. Since
$1/p_*=(1-\theta_0)/n$,
\[
 \mathcal B_p(Df)=M^p\left(1-\frac p{p_*}+\frac pn(\theta(Df)-\theta_0)\right).
\]
Consequently
\begin{align}
 \left(1-\frac p{p_*}\right)\int_\Omega M^p\dd x
 +\int_\Omega M^p\left[\frac pn(\theta(Df)-\theta_0)+c_{n,p}D(Df)\right]\dd x
 \le|\Omega| .\label{sharpm}
\end{align}
The products vanish at $M=0$, and both remainder terms are nonnegative at $M>0$.
Omitting the second integral gives \eqref{mom}. Retaining the second integral
and using \eqref{distance}, we obtain
\[
 |\Omega|-\left(1-\frac p{p_*}\right)\int_\Omega M^p\dd x
 \ge c_{n,K,p}\int_\Omega M^p d_K(Df)\dd x .
\]

As a further consequence, we obtain a global weighted estimate at $p_*$.
Since $[(n+p_*)/2,p_*]\Subset(n,\infty)$, we can use a common lower bound
$c_{n,K}>0$ for $c_{n,p}$ when $(n+p_*)/2\le p<p_*$. Dropping the first
term in \eqref{sharpm} and applying Fatou's lemma as $p\uparrow p_*$ gives
\[
 \int_\Omega M^{p_*}\left[\frac{p_*}{n}(\theta(Df)-\theta_0)+c_{n,K}D(Df)\right]\dd x
 \le |\Omega| .
\]

\emph{Equality at one exponent.}
Suppose \eqref{mom} holds with equality for $p_0\in(n,p_*)$ and
put $q_0=p_0-n$. First, both nonnegative terms in the remainder
in \eqref{sharpm} must vanish. Hence almost everywhere on
$\Omega\cap\{M>0\}$,
\begin{equation}\label{c7:singular}
 \theta(Df)=\theta_0,\qquad D(Df)=0,\qquad
 \sigma_1(Df)=\cdots=\sigma_{n-1}(Df)=K\sigma_n(Df).
\end{equation}
Indeed, $D=0$ forces equality of the first $n-1$ singular values, and
$\theta=\theta_0$ determines the last one. On $Q_0$ write $A=I+Du$ and
$M=\|A\|$. Then $M=\|Df\|$ in $\Omega$, while $A=I$ and $M=1$ almost everywhere
in $Q_0\setminus\Omega$. Thus $D(A)=0$ almost everywhere on $Q_0$. On $\{M>0\}$
the value of $\theta(A)$ is $\theta_0$ in $\Omega$ and $1$ in
$Q_0\setminus\Omega$, up to null sets. It follows that
\[
 \int_{Q_0}\mathcal B_{p_0}(A)\dd x
 =|Q_0\setminus\Omega|+\left(1-\frac{p_0}{p_*}\right)\int_\Omega M^{p_0}\dd x
 =|Q_0|.
\]

The ratios in \eqref{c7:singular} leave the size of $M$ undetermined. To show
that equality persists as $p$ varies, we separate the two deficits in
\eqref{c7:chain}. For $n<p<p_*$ and $q=p-n$ we add and subtract
$\langle\mathcal I_q(A,W)\rangle$. By \eqref{c7:reference} and \eqref{meanvar}
with $A_{\rm b}=I$, we obtain
\begin{align}
 &\frac np b_n(q)\big(1-\langle\mathcal B_p(A)\rangle\big)=\left\langle\mathcal I_q(A,W)
             -\frac np b_n(q)\mathcal B_p(A)\right\rangle
       +\int_1^\infty t^q\omega_n(t)S(t)\dd\log t .
 \label{c7:deficit}
\end{align}
By \eqref{allpt} the expression inside the average is at least
$c_{n,q}M^pD(A)\ge0$ almost everywhere. The scale integral is
nonnegative by \eqref{psign}. At $p=p_0$ the left-hand side of \eqref{c7:deficit}
vanishes. Hence both terms on the right vanish and both inequalities in
\eqref{c7:chain} are equalities. Keeping $W$ fixed, we first treat the scale
integral in \eqref{c7:deficit} and
then the spatial average of the pointwise difference.

\emph{Vanishing of the scale integral.}
At $q=q_0$ the second term on the right of \eqref{c7:deficit} gives
\[
 \int_1^\infty t^{q_0}\omega_n(t)S(t)\dd\log t=0 .
\]
The weight is strictly positive and $S\ge0$, so $S(t)=0$ for almost every
$t>1$. The function $S$ depends on the fixed family $W$ and is independent of
$p$. Since $u\in W^{1,p}(Q_0)$ for every $n<p<p_*$, Lemma~\ref{c7:average}
gives
\begin{equation}\label{c7:average-equality}
 \langle\mathcal I_{p-n}(A,W)\rangle=\mathcal I_{p-n}(I,W^0).
\end{equation}

The identity $S(t)=0$ concerns a spatial average. We still need equality in the
comparison at almost every spatial point.

\emph{Equality in the pointwise comparison.}
At $q=q_0$ the integrand in the first term on the right of \eqref{c7:deficit}
is nonnegative and has mean zero. It therefore vanishes almost everywhere,
giving equality in \eqref{allpt}. Since $D(A)=0$ almost everywhere, we obtain
\begin{equation}\label{c7:point-equality}
 \mathcal I_{q_0}(A,W)=b_n(q_0)M^{n+q_0}
              \left(\theta(A)-\frac{q_0}{n+q_0}\right).
\end{equation}
In even dimensions and in dimension three we can recover equality
at individual scales directly. Indeed, by the definition of $H_t$
and the calculation leading to \eqref{c7:reference}, for every $q>0$,
\[
 \int_0^\infty H_t(A)t^q\dd\log t
 =b_n(q)M^{n+q}\left(\theta(A)-\frac q{n+q}\right).
\]
For $M>0$ substitute $r=t/M$. For $M=0$ both sides vanish.
By \eqref{pointpoly}, the difference $J-P_t(A,W_t)-H_t(A)$ is nonnegative and
independent of $q$. Its integral against $t^{q_0}\dd\log t$ vanishes by
\eqref{c7:point-equality}.
Since $t^{q_0}>0$, at almost every spatial point this difference vanishes at
almost every scale. Integration against $t^q\dd\log t$ gives
\eqref{c7:point-equality} with $q_0$ replaced by any $q>0$.

In odd dimensions $n=2k+1\ge5$, the coefficients $m(q)$ and $d(q)$ in
\eqref{physical} vary
with $q$. Their contributions cancel in the spatial mean, but the cancellation
need not hold at a fixed point. We therefore use Lemma~\ref{c4:radial-equality} to
identify $W$ at $q_0$ before varying the exponent.

At a point where \eqref{c7:point-equality} holds, $M=0$ is impossible. Indeed,
if $M=0$ then $X=Y=T_A=0$, while $W_t=t^kI$ on $0<t<1$. Thus
\[
 \mathcal I_{q_0}(A,W)
 =\int_0^\infty t^{q_0+1}|W_t|^2\dd\log t
 \ge\int_0^1t^{q_0+n}\dd\log t=\frac1{q_0+n}>0.
\]
This contradicts the zero right-hand side of \eqref{c7:point-equality}, so
$\{M=0\}$ has measure zero.

Fix a point of $Q_0$ where $M>0$ and \eqref{c7:point-equality} holds. By
Lemma~\ref{c7:average} and Fubini's theorem, we may assume that $t\mapsto W_t$
is measurable and satisfies \eqref{contact} almost everywhere, and that the
scale integrals at $q_0$ converge absolutely. By \eqref{c7:tail} we may also
assume $\int_1^\infty t^{n+q_0}I_t\dd\log t<\infty$. We further require
\eqref{c7:singular} in $\Omega$ and $A=I$ outside $\Omega$. All these
conditions hold on a single set of full measure in $Q_0$. At the chosen point
we may therefore take $U,V\in SO(n)$ such that
\[
 A/M=U A_{\theta(A)}V^{\mathsf T},\qquad
 \theta(A)\in\{\theta_0,1\}.
\]
In these frames set
\[
 B_z=M^{-k}(\textstyle\bigwedge^k U)^{\mathsf T}
            W_{Me^z}(\textstyle\bigwedge^k V),\qquad z\in\R .
\]
The change of scale $t=Me^z$ places the transition $t=M$
at $z=0$. Since
\[
 X(A)=M^k(\textstyle\bigwedge^k U)\,X(A_{\theta(A)})
                 (\textstyle\bigwedge^k V)^{\mathsf T},
\]
we have $|B_z|=M^{-k}|W_{Me^z}|$, and $B_z\ne X(A_{\theta(A)})$
if and only if $R_{Me^z}\ne0$. Thus $I_t$ for $t>M$ records
exactly the exceptional scales in \eqref{c4:tail}.
The change of variables $t=Me^z$ and the orthogonal changes of frame preserve
measurability and give the first two conditions of \eqref{admissible} almost
everywhere. It remains to check \eqref{c4:tail} at $q_0$. For $M\ge1$ the
required integral over $t>M$ is bounded by the tail integral over $t>1$. For
$0<M<1$ we also use $I_t\le1$ on $(M,1)$ to obtain $\int_M^1
t^{n+q_0}I_t\dd\log t\le(1-M^{n+q_0})/(n+q_0)$. Thus in either case
\begin{align*}
 \int_0^\infty e^{(n+q_0)z}
       \one_{\{B_z\ne X(A_{\theta(A)})\}}\dd z
 &=M^{-n-q_0}\int_M^\infty t^{n+q_0}I_t\dd\log t<\infty .
\end{align*}

The change of frames preserves the normalized inner product. By absolute
convergence at the fixed point, the changes of variables in \eqref{c3:scale}
and \eqref{func} remain valid for this family. By covariance
(Section~\ref{sec:minors}), they give
\[
 \mathcal I_{q_0}(A,W)
 =M^{n+q_0}\mathcal J_{q_0}(A_{\theta(A)},B).
\]
Dividing \eqref{c7:point-equality} by $M^{n+q_0}$ and using
\eqref{reference}, we obtain
\[
 \mathcal J_{q_0}(A_{\theta(A)},B)
 =b_n(q_0)\left(\theta(A)-\frac{q_0}{n+q_0}\right)
 =\mathcal J_{q_0}(A_{\theta(A)},B_*).
\]
Lemma~\ref{c4:radial-equality} gives
\[
 B_z=e^{kz}I\quad(z<0),\qquad B_z=X(A_{\theta(A)})\quad(z>0)
\]
for almost every $z$. At this fixed point the reference family is independent of
$q$. By \eqref{c7:reference} and rescaling, \eqref{c7:point-equality} therefore
holds for every $q>0$ in place of $q_0$.

In the original coordinates, $M^ke^{kz}=t^k$, so for almost every $t$
\[
 W_t=
 \begin{cases}
  t^k\bigwedge^k(UV^{\mathsf T}),&0<t<M,\\
  X(A),&t>M .
 \end{cases}
\]

In all dimensions we have obtained the pointwise identity for every $q>0$
outside a single null set. To average it over $Q_0$, we restrict to $q=p-n$
with $n<p<p_*$, so that $M^p$ is integrable. Lemma~\ref{c7:average} justifies
integration of the pointwise identity. Using \eqref{c7:average-equality} for
the resulting mean and \eqref{c7:reference} for the affine value, we obtain
\[
 \frac np b_n(q)\langle\mathcal B_p(A)\rangle
 =\langle\mathcal I_q(A,W)\rangle
 =\mathcal I_q(I,W^0)=\frac np b_n(q).
\]
Divide by $nb_n(q)/p>0$, cancel the integrals over $Q_0\setminus\Omega$
and use \eqref{c7:singular} to obtain
\[
 \left(1-\frac p{p_*}\right)\int_\Omega M^p\dd x
 =\int_\Omega\mathcal B_p(Df)\dd x=|\Omega| .
\]
This proves \textup{(i)}$\Rightarrow$\textup{(ii)}.

\emph{From equality of moments to the distribution law.}
We prove that \textup{(ii)} implies \textup{(iii)} by uniqueness of the Mellin
transform.
Let $\mu$ be the law of $M$ on $(\Omega,\dd x/|\Omega|)$.
By \eqref{model}, the law of $\|Df_0\|$ on the unit ball with
normalized Lebesgue measure is
\[
 \dd\nu(y)=p_*y^{-p_*-1}\one_{\{y\ge1\}}\dd y .
\]
We first compare the restrictions of these two probability measures to
$(0,\infty)$, since positive moments do not detect an atom at zero. If equality
holds for every $n<p<p_*$, then
\[
 \int_{(0,\infty)}y^p\dd\mu(y)=\frac{p_*}{p_*-p}
 =p_*\int_1^\infty y^{p-p_*-1}\dd y
 =\int_{(0,\infty)}y^p\dd\nu(y).
\]
For $y>0$ put $y^\zeta=\exp(\zeta\log y)$. On each compact subset of the strip
$n<\operatorname{Re}\zeta<p_*$ choose $r,s$ and $\delta>0$ such that
$n<r<r+\delta\le\operatorname{Re}\zeta\le s-\delta<s<p_*$.
Using $y^\delta|\log y|\le1/(e\delta)$ for $0<y\le1$ and
$y^{-\delta}\log y\le1/(e\delta)$ for $y\ge1$, we obtain
\[
 |y^\zeta|+|y^\zeta\log y|\le C(y^r+y^s)\qquad(y>0).
\]
The bound permits differentiation under both Mellin integrals.
The two holomorphic functions agree on the real interval $(n,p_*)$. The
identity theorem therefore gives equality throughout the strip.
Fix $n<p_1<p_*$ and restrict to the line $\zeta=p_1+i\tau$.
Let $\widetilde\mu=(\log)_{\#}(y^{p_1}\mu)$, where $\mu$ is restricted to
$(0,\infty)$.
For $\tau\in\R$ we have
\[
 \int_{(0,\infty)}y^{p_1+i\tau}\dd\mu(y)
 =\int_{(0,\infty)}e^{i\tau\log y}y^{p_1}\dd\mu(y)
 =\int_{\R}e^{i\tau x}\dd\widetilde\mu(x).
\]
The same formula holds for $\nu$.
Under $y\mapsto\log y$, the measures $y^{p_1}\dd\mu$ and
$y^{p_1}\dd\nu$ on $(0,\infty)$ become finite measures on $\R$
with the same Fourier transform. By uniqueness \cite{Rudin} they
coincide. Mapping back by the exponential and multiplying by
$y^{-p_1}$ on each interval $[1/j,j]$ gives $\mu=\nu$ on
$(0,\infty)$. Since $\nu((0,\infty))=1$, we have $\mu(\{0\})=0$. Thus
$\mu=\nu$. Evaluating the common tail on $(\lambda,\infty)$ gives
\[
 |\{x\in\Omega:M(x)>\lambda\}|=|\Omega|\lambda^{-p_*}
 \qquad(\lambda\ge1).
\]
This proves \textup{(iii)}.

Conversely, assume \textup{(iii)}. Taking $\lambda=1$ in \eqref{law} gives
$M>1$
almost everywhere. Thus for $n<p<p_*$ the layer-cake formula gives
\[
 \frac1{|\Omega|}\int_\Omega M^p\dd x
 =p\int_0^1\lambda^{p-1}\dd\lambda
 +p\int_1^\infty\lambda^{p-1-p_*}\dd\lambda
 =1+\frac p{p_*-p}=\frac{p_*}{p_*-p}.
\]
This proves the equivalences in Theorem~\ref{thm:mom}.

\emph{Extremal homeomorphisms.}
We insert rescaled copies of the radial stretch in pairwise disjoint balls
covering $\Omega$ up to a null set, and leave every other point fixed. Apply
the Vitali covering theorem \cite{EG} to the
fine cover of $\Omega$ by balls with closure in $\Omega$. We obtain
an at most countable disjoint family $B_j=B(c_j,r_j)\Subset\Omega$
such that
\[
 \left|\Omega\setminus\bigcup_j B_j\right|=0,\qquad
 |B(0,1)|\sum_j r_j^n=|\Omega|.
\]
Let $G$ be the continuous extension to the closed unit ball of $f_0$ from
Section~\ref{sec:intro}. Since $r\mapsto r^{\theta_0}$ is strictly increasing on
$[0,1]$, $G$ is a homeomorphism fixing the boundary sphere. The calculation in
Section~\ref{sec:intro} gives $G\in W^{1,n}(B_1;\R^n)$ and $\|DG\|^n=K\det DG$.
Put $w=G-\mathrm{id}$ and choose a smooth cutoff $0\le\eta_\epsilon\le1$
equal to one on $B_{1-2\epsilon}$, supported in $B_{1-\epsilon}$ and satisfying
$|\nabla\eta_\epsilon|\le C/\epsilon$. On $S_\epsilon=B_1\setminus
B_{1-2\epsilon}$ we have $|w|\le C\epsilon$ and $\|Dw\|\le C$. Thus
\begin{align*}
 \|w-\eta_\epsilon w\|_{W^{1,n}(B_1)}^n
 &\le C\int_{S_\epsilon}\big(|w|^n+\|Dw\|^n+\epsilon^{-n}|w|^n\big)\dd y\\
 &\le C(1+\epsilon^n)|B_1|\big[1-(1-2\epsilon)^n\big]\longrightarrow0 .
\end{align*}
Mollifying $\eta_\epsilon w$ in the interior proves $w\in W_0^{1,n}(B_1;\R^n)$.

On $\R^n$ define
\[
 f(x)=
 \begin{cases}
 c_j+r_jG((x-c_j)/r_j),&x\in B_j,\\
 x,&x\notin\bigcup_j B_j .
 \end{cases}
\]
Let $v_j$ be the zero extension of $(f-\mathrm{id})|_{B_j}$ off the ball. The
approximation above and scaling give $v_j\in W^{1,n}_0(\Omega;\R^n)$ and
\begin{align*}
 \int_\Omega |v_j|^n\dd x
 &=r_j^{2n}\int_{B(0,1)}|G(y)-y|^n\dd y,\\
 \int_\Omega \|Dv_j\|^n\dd x
 &=r_j^n\int_{B(0,1)}\|DG(y)-I\|^n\dd y .
\end{align*}
Since the radii are bounded and $\sum_jr_j^n<\infty$, both series of integrals
converge. Up to null sets, $v_j$ and its gradient vanish off $B_j$. As the balls
are disjoint, the partial sums are Cauchy in $W^{1,n}_0(\Omega;\R^n)$ and converge
to
$f-\mathrm{id}$. The derivative formula for $G$ on each ball gives the outer
distortion inequality.

Each ball maps homeomorphically onto itself and the complement of their union
is fixed pointwise. Thus $f$ is bijective. To prove continuity of $f$ and
$f^{-1}$, retain the stretches on the first $m$ balls only. This gives a
homeomorphism $f_m$ whose inverse uses the corresponding rescaled copies of
$G^{-1}$.
If there are infinitely many balls, then $r_j\to0$ and
\[
 \max\{\|f-f_m\|_\infty,\|f^{-1}-f_m^{-1}\|_\infty\}
 \le 2\sup_{j>m}r_j\longrightarrow0 .
\]
Both $f$ and its inverse are therefore continuous. For $\lambda\ge1$ the
inequality $\|Df\|>\lambda$ in $B_j$ amounts to
$|x-c_j|<r_j\lambda^{-1/(1-\theta_0)}$, except at the center. Hence
\[
 |\{x\in\Omega:\|Df(x)\|>\lambda\}|
 =\sum_j|B_j|\lambda^{-n/(1-\theta_0)}
 =|\Omega|\lambda^{-p_*}.
\]
This is exactly \eqref{law}. The same homeomorphism therefore attains equality for
every $n<p<p_*$. Thus the distribution in \eqref{law} is independent of the choice of Vitali
covering.
\end{proof}

\Needspace{6\baselineskip}

\begingroup
\Needspace{10\baselineskip}
\linespread{1}
\endgroup

\end{document}